\documentclass[a4paper,reqno]{amsart}

\usepackage[utf8]{inputenc}
\usepackage{amssymb}
\usepackage{enumitem}
\usepackage{mathrsfs}
\usepackage{mathtools}
\setlist[enumerate]{label=\textnormal{(\roman*)}}

\usepackage{hyperref}
\usepackage{amsthm}
\usepackage{cleveref}

\usepackage{xcolor}

\newtheorem{theorem}{Theorem}[section]
\newtheorem{corollary}[theorem]{Corollary}
\newtheorem{lemma}[theorem]{Lemma}
\newtheorem{proposition}[theorem]{Proposition}

\theoremstyle{definition}
\newtheorem{definition}[theorem]{Definition}
\newtheorem{remark}[theorem]{Remark}

\numberwithin{equation}{section}
\newcommand\RR{\mathbb{R}}

\allowdisplaybreaks[2]
\hypersetup{bookmarksdepth=2}

\title[The two dimensional Navier-Stokes-Schr\"odinger map system]
{Decay and asymptotic behavior for~the~two~dimensional Navier-Stokes-Schr\"odinger map~system}

\author[J.~Huang]{Jiaxi Huang}
\address{School of Mathematics and Statistics,
Beijing Institute of Technology, Beijing 100081, China}
\email{jiaxih@bit.edu.cn}

\author[X.~Sun]{Xiaotong Sun}
\address{School of Mathematical Sciences,
University of Science and Technology of China, Hefei 230026, Anhui, China}
\email{sunxt@mail.ustc.edu.cn}

\author[L.~Zhao]{Lifeng Zhao}
\address{School of Mathematical Sciences,
University of Science and Technology of China, Hefei 230026, Anhui, China}
\email{zhaolf@ustc.edu.cn}

\thanks{}



\hypersetup{pdftitle={Decay and asymptotic behavior for the two dimensional Navier-Stokes-Schr\"odinger map system}}

\begin{document}

\begin{abstract}
The Navier-Stokes-Schr\"odinger map system describes the interaction between a viscous incompressible fluid and a unit magnetization field through transport and magnetic stress. We study the long time behavior of spin waves and the induced fluid motion in two dimensions. For small, spatially localized perturbations of a constant equilibrium, we prove global well-posedness and scattering of the magnetization perturbation. We establish sharp decay and uniform pointwise asymptotics for both the magnetization perturbation and the velocity, and show that the momentum of the scattering state determines the limiting velocity profile on the diffusive scale.

We work in the caloric gauge and use the estimates of Li, Sun and Zhao \cite{LSZ} for the pure Schr\"odinger map equation. The quadratic coupling between the dispersive and dissipative flows presents two new difficulties. On the one hand, since the Galilean vector field does not commute with the heat operator, we exploit exact commutator identities for the transport term in the Schr\"odinger equation to control the first two spatial moments of the Schr\"odinger profile using only one spatial weight on the velocity. On the other hand, we exploit two novel structures to overcome the lack of time integrability associated with the quadratic nonlinearities in the fluid equation. For the early time contribution, we use the curvature identity to introduce the corrected velocity $u+\mathbb{P}A$ in a calculation of normal form type, which yields better control of the quadratic term at low frequencies. For the late time contribution, we use the Galilean vector field to exploit the null structure of $\nabla(\psi\otimes\overline\psi)$ and gain an additional factor of $t^{-1}$.
\end{abstract}

\maketitle

\tableofcontents

\section{Introduction}\label{sec:introduction}

In an isotropic ferromagnet, small perturbations of a uniform magnetization propagate as dispersive spin waves under the exchange interaction \cite{SP}. The fluid transports the magnetization, while spatial variations of the magnetization exert an exchange stress on the fluid. In two space dimensions, we consider the Cauchy problem
\begin{equation}\label{eq:system}
\left\{
\begin{aligned}
&\partial_tu+u\cdot\nabla u+\nabla P=\Delta u-\nabla\cdot(\nabla\phi\odot\nabla\phi),\\
&\nabla\cdot u=0,\\
&\partial_t\phi+u\cdot\nabla\phi=\phi\times\Delta\phi,\\
&(u,\phi)|_{t=0}=(u_0,\phi_0),
\end{aligned}\right. \qquad (t,x)\in[0,\infty)\times\mathbb R^2,
\end{equation}
where $u\in\mathbb R^2$ is the fluid velocity, $P$ is the pressure and $\phi$ is the direction of the magnetization, taking values in $\mathbb S^2\subset\mathbb R^3$. The tensor $\nabla\phi\odot\nabla\phi$ is the $2\times2$ matrix with entries $(\nabla\phi\odot\nabla\phi)_{ij}=\partial_i\phi\cdot\partial_j\phi=\sum_{l=1}^3\partial_i\phi_l\partial_j\phi_l$, $i,j=1,2$.

The system \eqref{eq:system} arises in magnetoelasticity, which describes the interaction between mechanical deformation and magnetization. We refer to Bene\v{s}ov\'a, Forster, Liu and Schl\"omerkemper \cite[Section~2]{BFLS} and Jiang, Liu and Luo \cite[(1.1)]{JLL} for incompressible models. Guo, Jiang, Liu, Luo and Zhang \cite[Sections~1.1 and~2]{GJLLZ} derived a compressible model by an energetic variational approach. In these models the magnetization is attached to the material particles, so that its rate of change along a particle trajectory is $\partial_t\phi+u\cdot\nabla\phi$. In \eqref{eq:system} we consider a viscous incompressible medium of constant density and neglect elasticity, external magnetic fields and Gilbert damping. With only the exchange interaction, the undamped Landau-Lifshitz equation reduces to the Schr\"odinger map equation into $\mathbb S^2$ with transport by $u$. We therefore refer to \eqref{eq:system} as the Navier-Stokes-Schr\"odinger map system. We adopt the sign convention for the precession term in \cite[(1.1)]{HZ}. Replacing $\phi$ by $-\phi$ reverses this sign and leaves the exchange stress unchanged.

Smooth solutions to \eqref{eq:system} satisfy the energy dissipation identity
\begin{equation}\label{eq:energy}
\frac{1}{2}\frac{\mathrm{d}}{\mathrm{d}t}\bigl(\|u(t)\|_{L_x^2}^2+\|\nabla\phi(t)\|_{L_x^2}^2\bigr)+\|\nabla u(t)\|_{L_x^2}^2=0.
\end{equation}
The system is energy critical in two dimensions. Its scaling preserves both $\|u\|_{L_x^2}$ and $\|\nabla\phi\|_{L_x^2}$, while the dissipation in \eqref{eq:energy} acts only on the velocity. For $Q\in\mathbb S^2$ and $\phi_0-Q\in L_x^2$, incompressibility and the map equation also yield the conservation of mass
\begin{equation*}
\|\phi(t)-Q\|_{L_x^2}^2=\|\phi_0-Q\|_{L_x^2}^2.
\end{equation*}

For the two dimensional Schr\"odinger map equation without transport, Li, Sun and Zhao \cite{LSZ} established scattering, optimal decay and pointwise asymptotics for small, spatially localized perturbations of $Q$. For the coupled system \eqref{eq:system}, however, much less is known about the long time interaction between the fluid velocity and the magnetization. Indeed, even with the expected decay $\|u(t)\|_{L_x^\infty}\lesssim t^{-1}$, estimating $\nabla\phi$ in $L_x^2$ gives only a $t^{-1}$ bound for the transport term $u\cdot\nabla\phi$ in $L_x^2$, which is not integrable in time. Does the magnetization perturbation still scatter to a free Schr\"odinger wave? Do the optimal decay and pointwise asymptotics persist under transport by the fluid? Conversely, how does the propagation of a localized spin wave affect the long time behavior of the fluid? In particular, how is the asymptotic velocity profile related to the scattering state of the spin wave?

In this paper, we address these questions by studying the long time behavior of solutions to the coupled system \eqref{eq:system} for small, spatially localized perturbations of $(0,Q)$.

\subsection{Historical background}

We begin with a brief historical overview of the pure Schr\"odinger map equation, which arises from the magnetization equation in \eqref{eq:system} in the absence of transport. For early results on local well-posedness, see Sulem, Sulem and Bardos \cite{SSB}, Ding and Wang \cite{DW}, and McGahagan \cite{M}. Chang, Shatah and Uhlenbeck \cite{CSU} used a moving frame to prove global existence for small energy equivariant maps in two dimensions. At critical regularity, Ionescu and Kenig \cite{IK} and, independently, Bejenaru \cite{B} proved global well-posedness for maps into $\mathbb S^2$ with small data in the critical Besov space $\dot B^{\frac{d}{2}}_{2,1}$ in dimensions $d\geq3$. For $d\geq4$, Bejenaru, Ionescu and Kenig \cite{BIK} used the Coulomb gauge to prove global regularity for smooth data small in $\dot H^{\frac{d}{2}}$. Using the caloric gauge introduced by Tao \cite{T} for wave maps, Bejenaru, Ionescu, Kenig and Tataru \cite{BIKT} extended this result to all $d\geq2$. In the energy critical case $d=2$, Li \cite[Theorem~1.1]{L} treated general compact K\"ahler targets and proved both scattering in the energy topology and uniform convergence to $Q$ for smooth data of small energy. For maps into $\mathbb S^2$, Li, Sun and Zhao \cite[Theorem~1.1(ii)-(iii)]{LSZ} established optimal decay and pointwise asymptotics for small, spatially localized perturbations of $Q$. Assuming only $H^{0^+}$ regularity for $\nabla\phi_0$, they proved that both $\phi-Q$ and $\nabla\phi$ decay at the sharp rate $t^{-1}$ in $L_x^\infty$. They further showed that a free Schr\"odinger evolution in $T_Q\mathbb S^2$ describes the leading magnetization waveform with an error of $o(t^{-1})$ uniformly in space.

The Schr\"odinger map equation with transport also arises in the hydrodynamic model of ferromagnetic Bose-Einstein condensates derived by Lamacraft \cite[(2a)-(2b)]{La} and in the incompressible Schr\"odinger flow of Chern, Kn\"oppel, Pinkall, Schr\"oder and Wei\ss mann \cite[Theorems~1 and~2]{CKPSW}. In both models the spin field determines the fluid vorticity through a relation of Mermin-Ho type \cite{MH}. In \eqref{eq:system}, the initial velocity $u_0$ can be prescribed independently of $\phi_0$. Huang \cite{H} proved local existence and uniqueness for this system. In three dimensions, Huang and Zhao \cite[Theorem~1.1]{HZ} proved global well-posedness for $(u_0,\phi_0-Q)$ small in $H^3\times H^4$ and in the corresponding weighted norms. They showed that $u$ and $\phi-Q$ tend to zero in $L_x^\infty$ and that $\nabla\phi$ scatters in $H^1$ to a free Schr\"odinger evolution in $T_Q\mathbb S^2$.

\subsection{Main results}

For small localized perturbations of $(0,Q)$, we prove global well-posedness and establish quantitative scattering in $H^1$ for $\phi-Q$. We obtain the optimal $t^{-1}$ decay of both $\phi-Q$ and $\nabla\phi$ in $L_x^\infty$, as well as sharp decay rates for the velocity and its spatial derivatives. We further establish uniform pointwise asymptotics for both the magnetization perturbation and the velocity. The scattering state $g_+$ determines the leading waveform of the magnetization perturbation, and its momentum determines the limiting velocity profile on the diffusive scale.

The main result is as follows.

\begin{theorem}\label{thm:main}
Fix an integer $N\geq9$, a point $Q\in\mathbb S^2$ and a positively oriented orthonormal basis $(v_\infty,w_\infty)$ of $T_Q\mathbb S^2$, with $w_\infty=Q\times v_\infty$. Let $u_0:\mathbb R^2\to\mathbb R^2$ and $\phi_0:\mathbb R^2\to\mathbb S^2$ be given with $\nabla\cdot u_0=0$. Assume that $\epsilon_0>0$ is sufficiently small and the initial data satisfy
\begin{equation}
\label{eq:initsmall} \|u_0\|_{H^N}+\|u_0\|_{L_x^1}+\|xu_0\|_{H^3} +\|\phi_0-Q\|_{H^{N+1}} +\|\langle x\rangle^2\langle\nabla\rangle(\phi_0-Q)\|_{L_x^2} \leq\epsilon_0.
\end{equation}
Then \eqref{eq:system} has a unique global solution with
\begin{equation*}
(u,\phi-Q)\in C([0,\infty);H^N\times H^{N+1}),\quad \nabla u\in L_t^2([0,\infty);H^N),\quad |\phi(t,x)|=1.
\end{equation*}
Moreover,
\begin{equation}\label{eq:main0}
\sup_{t\geq0}\bigl(\|u(t)\|_{H^N}+\|\phi(t)-Q\|_{H^{N+1}}\bigr) +\left(\int_0^\infty\|\nabla u(t)\|_{H^N}^2\,\mathrm{d}t\right)^{\frac{1}{2}} \lesssim\epsilon_0.
\end{equation}
For every $t\geq0$, the map and the velocity satisfy
\begin{equation}\label{eq:main2}
\|\nabla\phi(t)\|_{L_x^\infty}\lesssim\epsilon_0\langle t\rangle^{-1},\qquad \|\phi(t)-Q\|_{L_x^\infty}\lesssim\epsilon_0\langle t\rangle^{-1}.
\end{equation}
\begin{equation}\label{eq:main1}
\begin{aligned}
&\langle t\rangle^{\frac{1}{2}}\|u\|_{H^N}+\langle t\rangle\bigl(\|\nabla u\|_{L_x^2}+\|u\|_{L_x^\infty}\bigr)\\
&\quad+\langle t\rangle^{\frac{3}{2}}\bigl(\|\nabla^2u\|_{L_x^2}+\|\nabla u\|_{L_x^\infty}\bigr)+\langle t\rangle^2\bigl(\|\nabla^3u\|_{L_x^2}+\|\nabla^2u\|_{L_x^\infty}\bigr)\lesssim\epsilon_0.
\end{aligned}
\end{equation}
There is a unique $g_+\in L_x^1\cap H^{N+1}(\mathbb R^2;\mathbb C)$ such that, for every $t\geq0$,
\begin{equation}\label{eq:main3}
\|\phi(t)-Q-v_\infty\operatorname{Re}(e^{it\Delta}g_+)-w_\infty\operatorname{Im}(e^{it\Delta}g_+)\|_{H^1}\lesssim\epsilon_0^2\langle t\rangle^{-1}\log(2+t).
\end{equation}
The scattering state satisfies
\begin{equation}\label{eq:main4}
\|g_+\|_{L_x^1}+\|g_+\|_{H^{N+1}}\lesssim\epsilon_0,\qquad \|g_+\|_{L_x^2}=\|\phi_0-Q\|_{L_x^2}.
\end{equation}
Uniformly in $x$, for every $t\geq0$,
\begin{equation}\label{eq:main5}
\phi(t)=Q+v_\infty\operatorname{Re}(e^{it\Delta}g_+)+w_\infty\operatorname{Im}(e^{it\Delta}g_+)+O_{L_x^\infty}\left(\epsilon_0^2\langle t\rangle^{-\frac{3}{2}}\log^{\frac{3}{2}}(2+t)\right),
\end{equation}
\begin{equation}\label{eq:main6}
u(t)=e^{t\Delta}u_0-\frac{1}{2}e^{t\Delta}\mathbb P\operatorname{Im}(\overline{g_+}\nabla g_+)+O_{L_x^\infty}\left(\epsilon_0^2\langle t\rangle^{-\frac{3}{2}}\log(2+t)\right).
\end{equation}
\end{theorem}

The leading radiation in \eqref{eq:main5} takes values in $T_Q\mathbb S^2$. The following corollary identifies the quadratic correction in the normal direction and gives the explicit stationary phase expansions of the map and its normal component.
\begin{corollary}\label{thm:main1}
Let $\phi$ and $g_+$ be as in Theorem~\ref{thm:main}. For every $t\geq1$,
\begin{equation}\label{eq:main7}
\left\|Q\cdot\phi(t)-1+\frac{1}{2}|e^{it\Delta}g_+|^2\right\|_{L_x^\infty}\lesssim\epsilon_0^3t^{-\frac{5}{2}}\log^{\frac{3}{2}}\langle t\rangle.
\end{equation}
The stationary phase expansion of the map is
\begin{equation}\label{eq:main8}
\begin{aligned}
\phi(t,x)={}&Q+v_\infty\operatorname{Re}\left[\frac{1}{2it}e^{i\frac{|x|^2}{4t}}\widehat g_+\left(\frac{x}{2t}\right)\right]+w_\infty\operatorname{Im}\left[\frac{1}{2it}e^{i\frac{|x|^2}{4t}}\widehat g_+\left(\frac{x}{2t}\right)\right]\\
&+O_{L_x^\infty}\left(\epsilon_0t^{-\frac{3}{2}}\log^{2}\langle t\rangle\right),
\end{aligned}
\end{equation}
and the corresponding expansion of its normal component is
\begin{equation}\label{eq:main9}
\left\|Q\cdot\phi(t)-1+\frac{1}{8t^2}\left|\widehat g_+\left(\frac{x}{2t}\right)\right|^2\right\|_{L_x^\infty}\lesssim\epsilon_0^2t^{-\frac{5}{2}}\log^2\langle t\rangle.
\end{equation}
\end{corollary}

The waveform in \eqref{eq:main8} depends on the full Fourier transform of $g_+$. The next corollary shows that the momentum of $g_+$ alone determines the limiting velocity on the diffusive scale and whether the first spatial moment of $u$ stays bounded.
\begin{corollary}\label{thm:main2}
Let $u$ and $g_+$ be as in Theorem~\ref{thm:main}. On the diffusive scale,
\begin{equation}\label{eq:main10}
t u(t,\sqrt{t}\,x)\longrightarrow-\frac{1}{8\pi^2}\left(\int_{\mathbb R^2}e^{ix\cdot\xi-|\xi|^2}\mathbb P(\xi)\,\mathrm{d}\xi\right)\int_{\mathbb R^2}\operatorname{Im}(\overline{g_+}\nabla g_+)(y)\,\mathrm{d}y
\end{equation}
in $L_x^2\cap L_x^\infty$ as $t\to\infty$. In particular,
\begin{align*}
\lim_{t\to\infty}t u(t,0)&=-\frac{1}{16\pi}\int_{\mathbb R^2}\operatorname{Im}(\overline{g_+}\nabla g_+)\,\mathrm{d}x,\\
\lim_{t\to\infty}t\|u(t)\|_{L_x^\infty}&=\frac{1}{16\pi}\left|\int_{\mathbb R^2}\operatorname{Im}(\overline{g_+}\nabla g_+)\,\mathrm{d}x\right|,\\
\lim_{t\to\infty}t^{\frac{1}{2}}\|u(t)\|_{L_x^2}&=\frac{1}{8\sqrt{\pi}}\left|\int_{\mathbb R^2}\operatorname{Im}(\overline{g_+}\nabla g_+)\,\mathrm{d}x\right|.
\end{align*}
If the momentum of $g_+$ is nonzero, all the decay rates in \eqref{eq:main1} are sharp. There are arbitrarily small data with $u_0=0$ for which the momentum is nonzero.

For every $t\geq2$, the first spatial moment of $u$ satisfies
\begin{equation}\label{eq:main11}
\left|\|xu(t)\|_{L_x^2}-\frac{\sqrt{\log t}}{4\sqrt{\pi}}\left|\int_{\mathbb R^2}\operatorname{Im}(\overline{g_+}\nabla g_+)\,\mathrm{d}x\right|\right|\lesssim\epsilon_0.
\end{equation}
Thus $\|xu(t)\|_{L_x^2}$ is uniformly bounded in time if and only if the momentum of $g_+$ vanishes.
\end{corollary}

\begin{remark}[Regularity and spatial localization]
We take $N\geq 9$ for convenience in the estimates, without attempting to optimize the regularity threshold. We require only one spatial weight on the initial velocity $u_0$.
\end{remark}

\begin{remark}[Sharp decay and uniform asymptotics of the magnetization]
As in \cite[Remarks~1.6-1.7]{LSZ}, the decay rates in \eqref{eq:main2} are sharp. Indeed, \eqref{eq:main8}, \eqref{eq:psisca3} and $|\nabla\phi|=|\psi|$ give
\begin{equation*}
\lim_{t\to\infty}t\|\phi(t)-Q\|_{L_x^\infty}=\frac{1}{2}\|\widehat g_+\|_{L_\xi^\infty},\qquad \lim_{t\to\infty}t\|\nabla\phi(t)\|_{L_x^\infty}=\frac{1}{2}\|\widehat{\nabla g_+}\|_{L_\xi^\infty}.
\end{equation*}
Both limits are positive whenever $\phi_0\not\equiv Q$ by \eqref{eq:main4}. Despite the transport term, \eqref{eq:main5} shows that a free Schr\"odinger wave in $T_Q\mathbb S^2$ still gives the leading term of $\phi-Q$ uniformly in $x$, with an error of $O(\epsilon_0^2t^{-\frac{3}{2}}\log^{\frac{3}{2}}(2+t))=o(t^{-1})$ as $t\to\infty$. For the pure Schr\"odinger map equation, \cite[Remark~1.5]{LSZ} gives an error of $O(\epsilon_0^2t^{-2})$ at this regularity.
\end{remark}

\begin{remark}[Spin wave intensity and momentum]
By \eqref{eq:main9}, the longitudinal magnetization determines the intensity of the outgoing wave along each ray $x=2t\xi$,
\begin{equation*}
\lim_{t\to\infty}8t^2\bigl(1-Q\cdot\phi(t,2t\xi)\bigr)=|\widehat g_+(\xi)|^2\qquad\text{uniformly in }\xi.
\end{equation*}
By the Plancherel identity,
\begin{equation*}
\int_{\mathbb R^2}\operatorname{Im}(\overline{g_+}\nabla g_+)\,\mathrm{d}x=\int_{\mathbb R^2}\xi|\widehat g_+(\xi)|^2\,\mathrm{d}\xi.
\end{equation*}
The intensity $|\widehat g_+|^2$ is independent of the choice of $(v_\infty,w_\infty)$ since rotating the basis changes $g_+$ only by a constant phase. Its first moment in frequency is precisely the momentum of $g_+$ and determines the limiting velocity profile on the diffusive scale by \eqref{eq:main10}.
\end{remark}

\begin{remark}[Sharp decay and uniform asymptotics of the velocity]
By \eqref{eq:main6}, the heat evolution of $u_0-\frac{1}{2}\mathbb P\operatorname{Im}(\overline{g_+}\nabla g_+)$ gives the leading term of $u$ uniformly in $x$, with an error of $O(\epsilon_0^2t^{-\frac{3}{2}}\log t)=o(t^{-1})$ as $t\to\infty$. On the diffusive scale, the limiting velocity profile is determined solely by the momentum of $g_+$.

By Corollary~\ref{thm:main2}, if the momentum of $g_+$ is nonzero, all the decay rates of $u$ and its spatial derivatives in \eqref{eq:main1} are sharp. If the momentum vanishes, then $\|u(t)\|_{L_x^2}=o(t^{-\frac{1}{2}})$ and $\|u(t)\|_{L_x^\infty}=o(t^{-1})$.

Moreover, \eqref{eq:main11} shows that the first spatial moment $\|xu(t)\|_{L_x^2}$ grows like $\sqrt{\log t}$ if the momentum of $g_+$ is nonzero and remains uniformly bounded otherwise.
\end{remark}

\begin{remark}[The logarithmic correction from convection]\label{rem:logcorr}
Under the assumptions of Theorem~\ref{thm:main}, the convection term $\nabla\cdot(u\otimes u)$ in the velocity equation determines the logarithmic correction to \eqref{eq:main6}. More precisely, as $t\to\infty$,
\begin{equation}\label{eq:main12}
\begin{aligned}
&u(t)-e^{t\Delta}u_0+\frac{1}{2}e^{t\Delta}\mathbb P\operatorname{Im}(\overline{g_+}\nabla g_+)\\
&\quad=-\frac{\log t}{128\pi}\left(\int_{\mathbb R^2}\operatorname{Im}(\overline{g_+}\partial_j g_+)\,\mathrm{d}x\right)\partial_j e^{t\Delta}\mathbb P\operatorname{Im}(\overline{g_+}\nabla g_+)+o_{L_x^\infty}(t^{-\frac{3}{2}}\log t).
\end{aligned}
\end{equation}
In particular, if the momentum of $g_+$ is nonzero, the remainder in \eqref{eq:main6} has exact order $t^{-\frac{3}{2}}\log t$ in $L_x^\infty$, see Subsection~\ref{sec:uasymp}.
\end{remark}

\begin{remark}[Additional localization of the initial velocity]\label{rem:xu0l1}
Under the assumptions of Theorem~\ref{thm:main}, suppose in addition that $\|xu_0\|_{L_x^1}\lesssim\epsilon_0$. For $p=2,\infty$, we have
\begin{equation*}
\left\|u(t)+\frac{1}{2}e^{t\Delta}\mathbb P\operatorname{Im}(\overline{g_+}\nabla g_+)\right\|_{L_x^p}\lesssim\epsilon_0\langle t\rangle^{-\frac{3}{2}+\frac{1}{p}}\log(2+t).
\end{equation*}
The conclusions of Corollary~\ref{thm:main2} remain valid. Moreover, \eqref{eq:main12} holds with $e^{t\Delta}u_0$ omitted. The momentum of $g_+$ vanishes if and only if
\begin{equation*}
\langle t\rangle\|u(t)\|_{L_x^2}+\langle t\rangle^{\frac{3}{2}}\|u(t)\|_{L_x^\infty}\lesssim\epsilon_0.
\end{equation*}
See Subsection~\ref{sec:uasymp}.
\end{remark}

\begin{remark}[Exchange energy and viscous dissipation]
By \eqref{eq:main1}, \eqref{eq:main3} and unitarity, $\|u(t)\|_{L_x^2}\to0$ and $\|\nabla\phi(t)\|_{L_x^2}\to\|\nabla g_+\|_{L_x^2}$ as $t\to\infty$. Integrating \eqref{eq:energy} in time gives
\begin{equation*}
\frac{1}{2}\|\nabla g_+\|_{L_x^2}^2+\int_0^\infty\|\nabla u(t)\|_{L_x^2}^2\,\mathrm{d}t=\frac{1}{2}\|u_0\|_{L_x^2}^2+\frac{1}{2}\|\nabla\phi_0\|_{L_x^2}^2.
\end{equation*}
Both terms on the left can be strictly positive even when $u_0=0$. Indeed, take $u_0=0$ and define $\phi_0$ by \eqref{eq:mainproof12} with $2z(0,x)=ae^{ix_1-|x|^2}$ for $a>0$ sufficiently small. These data satisfy \eqref{eq:initsmall} with $\epsilon_0=Ca$. By \eqref{eq:mainproof11} at $t=0$, we have $\|g_+-ae^{ix_1-|x|^2}\|_{H^1}\lesssim a^2$, and hence
\begin{equation*}
\left|\int_{\mathbb R^2}\operatorname{Im}(\overline{g_+}\nabla g_+)\,\mathrm{d}x-\frac{\pi a^2}{2}(1,0)\right|\lesssim a\|g_+-ae^{ix_1-|x|^2}\|_{H^1}\lesssim a^3.
\end{equation*}
Thus arbitrarily small perturbations $\phi_0-Q$ can yield nonzero momentum of $g_+$ even when $u_0=0$.

Whenever $u_0=0$ and the momentum of $g_+$ is nonzero, Corollary~\ref{thm:main2} implies that $u\not\equiv0$. Since $u(t),g_+\in L_x^2$, the energy identity above gives $0<\|\nabla g_+\|_{L_x^2}<\|\nabla\phi_0\|_{L_x^2}$. Thus part of the initial exchange energy is dissipated by fluid viscosity even in the absence of magnetic damping.
\end{remark}

\begin{remark}[The corrected velocity $u+\mathbb PA$ as a geometric normal form]\label{rem:velcor}
The corrected velocity $u+\mathbb PA$ used to control $\|\widehat u(t)\|_{L_\xi^\infty}$ satisfies a modified Kelvin circulation law for the coupled system. Let $(v,w)$ be the caloric frame along $\phi$ at $s=0$, with $w=\phi\times v$, and let $A=(A_1,A_2)$ be the spatial connection given by $A_j=w\cdot\partial_jv$. Denoting the fluid vorticity by $\omega=\partial_1u_2-\partial_2u_1$ and using the curvature identity, we obtain
\begin{align*}
\operatorname{curl}(u+\mathbb PA)&=\omega+\operatorname{curl}A=\omega+\partial_1w\cdot\partial_2v-\partial_2w\cdot\partial_1v\\
&=\omega-\phi\cdot(\partial_1\phi\times\partial_2\phi).
\end{align*}
The Leray projection removes the gradient added to $A$ by a rotation of the frame, so $\mathbb PA$ is independent of the choice of frame. By the Helmholtz decomposition, $\mathbb PA$ is the unique divergence free $L_x^2$ vector field with curl $-\phi\cdot(\partial_1\phi\times\partial_2\phi)$ and is determined solely by $\phi$ through
\begin{equation*}
\mathbb PA=A-\nabla\Delta^{-1}\nabla\cdot A=(\partial_2,-\partial_1)\Delta^{-1}\bigl(\phi\cdot(\partial_1\phi\times\partial_2\phi)\bigr).
\end{equation*}
Moreover, although we mainly work in the caloric gauge below, the Leray projection naturally yields the Coulomb connection $\mathbb PA$. The Dirichlet energy of an oriented orthonormal frame $(v,w)$ along $\phi$ is given by $\frac{1}{2}\int_{\mathbb R^2}(|\nabla v|^2+|\nabla w|^2)\,\mathrm{d}x$. By the identity $|\nabla v|^2+|\nabla w|^2=|\nabla\phi|^2+2|A|^2$ and the orthogonality of the Helmholtz decomposition, a frame with connection $\mathbb PA$ minimizes this energy among all such frames.

Since $(\partial_t+u\cdot\nabla)\phi=\phi\times\Delta\phi$ and $\nabla\cdot u=0$, a direct computation gives
\begin{equation*}
(\partial_t+u\cdot\nabla)\bigl(\phi\cdot(\partial_1\phi\times\partial_2\phi)\bigr)=-\operatorname{curl}\partial_j(\partial_j\phi\cdot\nabla\phi).
\end{equation*}
The right hand side is precisely the contribution of the magnetic stress to the vorticity equation. Taking the curl of the fluid equation, we obtain
\begin{equation*}
(\partial_t+u\cdot\nabla)\operatorname{curl}(u+\mathbb PA)=(\partial_t+u\cdot\nabla)\bigl(\omega-\phi\cdot(\partial_1\phi\times\partial_2\phi)\bigr)=\Delta\omega.
\end{equation*}
Thus the coupling terms cancel, and the material derivative of the difference between the fluid vorticity and the topological density of the magnetization is determined entirely by fluid viscosity through the term $\Delta\omega$. For a smooth bounded region $\Omega_t$ transported by $u$, Stokes theorem and the transport formula give
\begin{align*}
\oint_{\partial\Omega_t}(u+\mathbb PA)\cdot\mathrm{d}x&=\oint_{\partial\Omega_t}u\cdot\mathrm{d}x-\int_{\Omega_t}\phi\cdot(\partial_1\phi\times\partial_2\phi)\,\mathrm{d}x,\\
\frac{\mathrm{d}}{\mathrm{d}t}\oint_{\partial\Omega_t}(u+\mathbb PA)\cdot\mathrm{d}x&=\int_{\Omega_t}\Delta\omega\,\mathrm{d}x=\oint_{\partial\Omega_t}\Delta u\cdot\mathrm{d}x.
\end{align*}
The first identity expresses the corrected circulation as the fluid circulation minus the signed area of $\phi(\Omega_t)$ on $\mathbb S^2$, counted with multiplicity. The second identity gives a modified Kelvin circulation law. The rate of change of the corrected circulation equals the circulation of the viscous force and is therefore determined entirely by viscous diffusion of fluid vorticity across the moving boundary. In the inviscid case the corrected circulation is conserved. In the projected fluid equation, $\partial_t\mathbb PA$ cancels the quadratic magnetic stress term $-\mathbb P\partial_j(\partial_j\phi\cdot\nabla\phi)=-\mathbb P\partial_j\operatorname{Re}(\psi_j\overline\psi)$, which carries only one derivative on the product. Since viscosity acts on $u$ alone, writing $\Delta u=\Delta(u+\mathbb PA)-\Delta\mathbb PA$ yields the term $-\Delta\mathbb PA$ in \eqref{eq:velcor2}, whose two derivatives give the low frequency gain in the proof of \eqref{eq:hatu}. See Subsection~\ref{sec:stress}.

For the stereographic coordinate $z$ in \eqref{eq:mainproof2}, \eqref{eq:zP} gives
\begin{equation*}
-\mathbb PA=\mathbb P\left(\frac{2\operatorname{Im}(\bar z\nabla z)}{1+|z|^2}\right).
\end{equation*}
Thus $-\mathbb PA$ is the divergence free part of the stereographic momentum density of the magnetization. With our normalization, this density agrees with the canonical linear momentum density in the gauge regular at $Q$, cf.\ \cite[(30)]{DT}. Wherever $z\ne0$, it is the phase gradient weighted by the longitudinal magnetization deficit,
\begin{equation*}
\frac{2\operatorname{Im}(\bar z\nabla z)}{1+|z|^2}=\frac{2|z|^2}{1+|z|^2}\nabla\arg z=(1-Q\cdot\phi)\nabla\arg z.
\end{equation*}
In Subsection~\ref{sec:uasymp}, we identify a cubic correction to this momentum density and use the conserved spatial integral of the corrected density to derive the asymptotic expansion of $u$ in \eqref{eq:main6}.

The correction $u+\mathbb PA$ also has a natural physical interpretation in light of related cancellations involving spin vorticity in quantum plasmas \cite{MA} and ferromagnetic spin-$1$ Bose-Einstein condensates \cite{And}. A related momentum correction yields a modified Kelvin circulation law in nematic liquid crystal flows \cite{GT}. We believe that analogous velocity corrections may also be useful in the analysis of other systems coupling fluid dynamics with dispersive equations, such as the inviscid magnetoelastic system \cite{HHJZ} and the simplified hyperbolic Ericksen-Leslie system \cite{HJZ}.
\end{remark}

\begin{remark}[Comparison with the three dimensional case]
In three dimensions, Huang and Zhao \cite{HZ} combined the Coulomb gauge with weighted energy estimates based on scaling and rotation vector fields. In two dimensions, the estimates for the connection coefficients in the Coulomb gauge are insufficient for our purposes. We therefore work in the caloric gauge, see \cite[Section~1.3]{LSZ}. Moreover, the slower decay in two dimensions leads to nonintegrable bounds for the quadratic coupling terms under direct estimates. The vector field estimates in \cite{HZ} do not directly provide the low frequency control of the Schr\"odinger profile needed to establish optimal decay and pointwise asymptotics.
\end{remark}

\begin{remark}[Asymptotic stability of nonconstant equilibria]
Theorem~\ref{thm:main} concerns small perturbations of the constant equilibrium $(0,Q)$. Any nonconstant harmonic map $\phi:\mathbb R^2\to\mathbb S^2$ of finite energy also gives rise to a stationary solution $(0,\phi)$ of \eqref{eq:system}. For the pure Schr\"odinger map equation, Gustafson, Nakanishi and Tsai \cite{GNT} established the asymptotic stability of harmonic maps in the $m$-equivariant class for $m\geq3$. It would be interesting to determine whether this asymptotic stability persists under coupling to the fluid.
\end{remark}

\subsection{Outline of the proof}

The main novelty of our proof lies in the estimates of the quadratic nonlinearities arising from the coupling between the dispersive and dissipative flows in \eqref{eq:system}, for which direct estimates do not yield sufficient decay in time. For the transport term in the Schr\"odinger equation, since the Galilean vector field $J=x+2it\nabla$ does not commute with the heat operator, we exploit exact commutator identities to control the first two spatial moments of the Schr\"odinger profile using only one spatial weight on the velocity. The decay of the velocity derivatives compensates for the loss of $t^{\frac{1}{2}}$ from commuting this weight through the heat flow. For the quadratic term $\nabla\cdot\operatorname{Re}(\psi\otimes\overline\psi)$ in the fluid equation, we exploit two structures of the magnetic stress. For the early time contribution, we use the curvature identity to introduce the corrected velocity $u+\mathbb PA$ in a calculation of normal form type. The two spatial derivatives in the remaining quadratic term $-\Delta\mathbb PA$, together with a uniform Fourier $L^\infty$ bound for $A$, yield better control at low frequencies. For the late time contribution, we use the Galilean vector field to exploit the null structure of $\nabla(\psi\otimes\overline\psi)$ and gain an additional factor of $t^{-1}$.

We now describe the proof in four steps.

\noindent\underline{\textit{1. The caloric gauge and the pure Schr\"odinger map estimate.}} We work in the caloric gauge. At each fixed physical time $t$, the harmonic map heat flow extending $\phi(t)$ satisfies the same equation as in \cite{LSZ}. We can therefore apply the frequency envelope estimates of \cite{LSZ} to obtain \eqref{eq:schmap1}-\eqref{eq:schmap4} for $\psi$ and \eqref{eq:schmap5}-\eqref{eq:schmap11} for $A$. Splitting the temporal connection as in \eqref{eq:A3u0}, we also retain \eqref{eq:schmap12} and \eqref{eq:schmap13} for $\left.A_3\right|_{u=0}$. For the pure Schr\"odinger map terms in \eqref{eq:schmapduhamel}, we follow \cite[Sections~5-8]{LSZ} to obtain the energy and profile bounds in \eqref{eq:schmappro1}-\eqref{eq:schmappro4} of Proposition~\ref{prop:pureschprofile}. For the two moments, the higher regularity allows us to estimate even the time integrals of the weighted $L_x^2$ norms of $\partial_t f_{\mathrm{map}}^D$.

It remains to treat the coupling terms in both the dispersive and the fluid equations. A direct calculation in Section~\ref{sec:energy} yields the joint energy estimate \eqref{eq:energyest1}.

\noindent\underline{\textit{2. Transport and the moments of the Schr\"odinger profile.}} Following \cite[Proposition~2.11, (2.24)]{LSZ}, we estimate $\|\widehat f\|_{L_\xi^\infty}$, $\|xf\|_{L_x^2}$ and $\|x^2f\|_{L_x^2}$ for $f(t)=e^{-it\Delta}\psi(t)$. Since $J=x+2it\nabla$ commutes with $i\partial_t+\Delta$ but not with $\partial_t-\Delta$ (see \cite[Section~1.2]{HZ}), we use $J$ in the Schr\"odinger equation and $x$ in the velocity equation. The key identity is \eqref{eq:Jcom1},
\begin{equation*}
2it\,u_l\partial_l\psi=u_lJ_l\psi-(x\cdot u)\psi.
\end{equation*}
The advantage of \eqref{eq:Jcom1} is that it allows us to trade a factor of $t$ arising from commuting $J$ with the transport term for a spatial weight on $u$. Since $[x,e^{t\Delta}]=-2t\nabla e^{t\Delta}$, it follows from the heat kernel decay estimate \eqref{eq:heatdec} that commuting this weight through the heat flow costs only a factor of $t^{\frac{1}{2}}$, and the additional decay of $\nabla u$ cancels this loss.

For the Fourier bound, \eqref{eq:Jcom1} amounts to an integration by parts in the velocity frequency, yielding a factor of $t^{-1}$ in \eqref{eq:profilehat1}. For the first moment, \eqref{eq:Jcom2} gives $\|[J_j,u_l\partial_l]\psi\|_{L_x^2}\lesssim\epsilon_1^2t^{-\frac{3}{2}+\delta}$. For the second moment, the key step in deriving \eqref{eq:Jcom3} is to apply \eqref{eq:Jcom1} with $\partial_i\partial_j u$ in place of $u$. This gives
\begin{equation*}
[J_i,[J_j,u_l\partial_l]]=-4t^2(\partial_i\partial_j u_l)\partial_l-2it(\partial_i u_j+\partial_j u_i)=2it(\partial_i\partial_j u_l)J_l-2it\partial_i\partial_j(x\cdot u).
\end{equation*}
The second commutation differentiates $\partial_j(x\cdot u)$ without introducing $x^2u$. Thus even for the second moment of the Schr\"odinger profile, we need only one spatial weight on the velocity.

For $t\geq1$, the direct estimate $t^2\|\nabla^2u\|_{L_x^2}\|\nabla\psi\|_{L_x^\infty}\lesssim\epsilon_1^2t^{-\frac{1}{2}+\frac{\beta}{N}}$ by \eqref{eq:Zu} and \eqref{eq:bootcor1} is insufficient to close the estimate. By the double commutator identity above, we obtain
\begin{equation*}
\|[J_i,[J_j,u_l\partial_l]]\psi\|_{L_x^2}\lesssim t\|\nabla^2u\|_{L_x^\infty}\|J\psi\|_{L_x^2}+t\|\nabla^2(x\cdot u)\|_{L_x^2}\|\psi\|_{L_x^\infty}\lesssim\epsilon_1^2t^{-1+\delta},
\end{equation*}
which suffices for the second moment bound in \eqref{eq:Zpsi}.

Finally, using \eqref{eq:Jcom1} again for the transport term, we obtain $\|\partial_t f(t)\|_{L_x^2}\lesssim\epsilon_1^2t^{-2+\delta}$. We apply \eqref{eq:prohigh3} to the time increments of $f$ and sum over dyadic intervals to obtain \eqref{eq:prohigh1}, which gives the uniform $H^3$ bound for $J\psi$ and the $t^{-1}$ decay of $\psi$ in $W^{3,\infty}$ needed to estimate the magnetic stress.

\noindent\underline{\textit{3. The projected magnetic stress in the velocity equation.}} We first prove the uniform bound $\|\widehat u(t)\|_{L_\xi^\infty}\lesssim\epsilon_1^2$ in \eqref{eq:hatu} to control $e^{\frac{t}{2}\Delta}u(\frac{t}{2})$ in \eqref{eq:udul2} for $t\geq2$. At $|\xi|\simeq t^{-\frac{1}{2}}$, the direct bound $\|\psi\otimes\overline\psi\|_{L_x^1}\lesssim\epsilon_1^2$ in \eqref{eq:uduh1} gives only $\epsilon_1^2t|\xi|\simeq\epsilon_1^2t^{\frac{1}{2}}$ for the stress contribution.

To avoid this loss, we use the compatibility and curvature identities at $s=0$, which give \eqref{eq:velcor1} after $\mathbb P$ removes $\nabla(\frac{1}{2}|\psi|^2-A_3)$,
\begin{equation*}
\mathbb P\partial_j\operatorname{Re}(\psi_j\overline\psi)=\partial_t\mathbb PA+\mathbb P\bigl(u_j\operatorname{Im}(\psi_j\overline\psi)\bigr).
\end{equation*}
Absorbing $\partial_t\mathbb PA$ into the time derivative in \eqref{eq:couplemain2} yields \eqref{eq:velcor2},
\begin{equation*}
(\partial_t-\Delta)(u+\mathbb PA)=-\mathbb P\nabla\cdot(u\otimes u)-\Delta\mathbb PA-\mathbb P\bigl(u_j\operatorname{Im}(\psi_j\overline\psi)\bigr).
\end{equation*}
We apply the Duhamel formula to the corrected velocity $u+\mathbb PA$ in \eqref{eq:velcor2}. This calculation of normal form type is equivalent to integrating the term involving $\partial_\tau\mathbb PA$ in \eqref{eq:uduh1} by parts in time. The new quadratic term $-\Delta\mathbb PA$ gains a factor of $|\xi|$ at low frequencies. Propagating the $\dot H^{-\frac{1}{2}}$ frequency envelope of $\psi$ along the heat flow as in \cite[Propositions~3.13, 3.14 and~4.3, (4.5)]{LSZ} gives $\|\widehat A(0,\tau)\|_{L_\xi^\infty}\lesssim\epsilon_1^2$ in \eqref{eq:schmap5}. This controls both boundary terms and yields
\begin{equation*}
\left|\int_1^t|\xi|^2e^{-(t-\tau)|\xi|^2}\mathbb P(\xi)\widehat{A(0,\tau)}(\xi)\,\mathrm{d}\tau\right|\lesssim\epsilon_1^2\bigl(1-e^{-(t-1)|\xi|^2}\bigr)\leq\epsilon_1^2.
\end{equation*}
The additional cubic term is integrable in time since $\|u_j\operatorname{Im}(\psi_j\overline\psi)\|_{L_x^1}\lesssim\epsilon_1^3\tau^{-\frac{3}{2}}$. Combining these estimates with the bounds for $u(1)$ and the convection term gives \eqref{eq:hatu}. Applying it at $\frac{t}{2}$ yields the Gaussian bound \eqref{eq:ut2hat}.

We also explain how this normal form calculation recovers the quadratic part of $\mathbb PA$ in the stereographic coordinates of Section~\ref{sec:proof}. By \eqref{eq:mainproof12}, the quadratic part of the projected stress divergence is $\mathbb P\partial_j\operatorname{Re}(\partial_j(2z)\overline{\nabla(2z)})$. For $\widehat{2z}(\xi+\eta)\overline{\widehat{2z}(\eta)}$ with $\xi\ne0$, we use $\mathbb P(\xi)\xi=0$ to write the symmetrized multiplier, up to Fourier normalization, as
\begin{equation*}
\frac{i}{2}\mathbb P(\xi)\bigl((\xi\cdot(\xi+\eta))\eta+(\xi\cdot\eta)(\xi+\eta)\bigr)=-\frac{i}{2}\bigl(|\eta|^2-|\xi+\eta|^2\bigr)\mathbb P(\xi)\eta.
\end{equation*}
Thus the multiplier vanishes when the two input frequencies have the same length. For free Schr\"odinger waves, $i(|\eta|^2-|\xi+\eta|^2)e^{i\tau(|\eta|^2-|\xi+\eta|^2)}=\partial_\tau e^{i\tau(|\eta|^2-|\xi+\eta|^2)}$. The remaining multiplier $-\frac{1}{2}\mathbb P(\xi)\eta$ is precisely that of $-\frac{1}{2}\mathbb P\operatorname{Im}(\overline{2z}\nabla(2z))$, the quadratic part of $\mathbb PA$ by \eqref{eq:zP}.

On $[\frac{t}{2},t]$, the derivative estimates for the heat semigroup become singular as $\tau\to t$. We exploit the cancellation of the two terms containing $x_l$ in \eqref{eq:psinull1},
\begin{equation*}
2i\tau\partial_l(\psi_j\overline{\psi_k})=(J_l\psi_j)\overline{\psi_k}-\psi_j\overline{J_l\psi_k}.
\end{equation*}
In the leading stationary phase term, the factors $e^{i\frac{|x|^2}{4\tau}}$ and $e^{-i\frac{|x|^2}{4\tau}}$ cancel, so differentiating the amplitude at $\frac{x}{2\tau}$ gains $\tau^{-1}$. In Fourier space, this null structure comes from the gradient of the same phase that yields the velocity correction,
\begin{equation*}
\nabla_\eta\bigl(|\eta|^2-|\xi+\eta|^2\bigr)=-2\xi,\qquad i\xi_l e^{i\tau(|\eta|^2-|\xi+\eta|^2)}=-\frac{1}{2\tau}\partial_{\eta_l}e^{i\tau(|\eta|^2-|\xi+\eta|^2)}.
\end{equation*}
Thus the output frequency vanishes on the space resonant set, and integration by parts in $\eta$ introduces no singular multiplier (see also \cite[(2.4)]{HPS}).

The direct product estimate gives only $\epsilon_1^2\tau^{-1}$ for the stress divergence in $H^2$. By \eqref{eq:psinull1} and \eqref{eq:prohigh1}, we obtain \eqref{eq:psinull2},
\begin{equation*}
\|\nabla\cdot(\psi\otimes\overline\psi)\|_{H^2}\lesssim\tau^{-1}\|J\psi\|_{H^2}\|\psi\|_{W^{2,\infty}}\lesssim\epsilon_1^2\tau^{-2}.
\end{equation*}
For the low frequency sum in \eqref{eq:Zu}, this cancellation improves the bound for the contribution of the magnetic stress on $[\frac{t}{2},t]$ from $\epsilon_1^2t^{-\frac{1}{2}}$ to $\epsilon_1^2t^{-\frac{3}{2}}$. The $H^2$ estimate near $\tau=t$ also yields the $t^{-2}$ decay in \eqref{eq:Zubound3}.

For the weighted bound \eqref{eq:psinull3}, we use \eqref{eq:psinull1} on $[1,t]$ and place $x$ on the factor without $J_l$ before writing $x\psi=J\psi-2i\tau\nabla\psi$. Since $\xi_m\partial_{\xi_l}\mathbb P(\xi)$ is bounded, we obtain the weighted estimates \eqref{eq:Zubound9} and \eqref{eq:Zubound11} with at most a logarithmic loss.

We also remark that the same null structure is exploited in Lemma~\ref{lem:upsipsi}. There we use \eqref{eq:psilpsim} to recover a spatial derivative by writing
\begin{equation*}
\operatorname{Im}(\psi_j\overline{\psi_m})=\partial_m\left(\frac{2\operatorname{Im}(\bar z\partial_jz)}{1+|z|^2}\right)-\partial_j\left(\frac{2\operatorname{Im}(\bar z\partial_mz)}{1+|z|^2}\right).
\end{equation*}
Applying \eqref{eq:psinull1} to $\bar z\partial_mz$ and $|z|^2$ then yields an additional factor of $t^{-1}$ in \eqref{eq:psibarpsi2}.

\noindent\underline{\textit{4. Decay and asymptotics of the map and the velocity.}} The bootstrap bounds and Proposition~\ref{prop:locexi} yield global well-posedness. Following \cite[Section~9]{LSZ}, we introduce the complex stereographic coordinate $z=\frac{(v_\infty+iw_\infty)\cdot(\phi-Q)}{1+Q\cdot\phi}$. We use \eqref{eq:Jcom1} and \eqref{eq:Jcom3} to treat the additional transport term $u_j\partial_jz$ in \eqref{eq:mainproof3}. The limit $g_+=\lim_{t\to\infty}2e^{-it\Delta}z(t)$ determines the scattering states of $\phi-Q$ and $\psi$. The $W^{1,1}$ estimate \eqref{eq:mainproof13}, dispersion and stationary phase then give sharp decay and uniform pointwise asymptotics for both.

To identify the leading term of $u$, we consider the momentum density before applying the Leray projection. We absorb the cubic term in \eqref{eq:velcor1} by adding $\int_t^\infty(u_j\operatorname{Im}(\psi_j\overline\psi))(\tau)\,\mathrm{d}\tau$ to the stereographic momentum density as in \eqref{eq:hdef}. By \eqref{eq:hesti1} and \eqref{eq:hesti3}, the corrected density $h$ satisfies
\begin{equation*}
\partial_t\mathbb Ph=-\mathbb P\partial_j\operatorname{Re}(\psi_j\overline\psi),\qquad \int_{\mathbb R^2}h(t,x)\,\mathrm{d}x=\frac{1}{2}\int_{\mathbb R^2}\operatorname{Im}(\overline{g_+}\nabla g_+)\,\mathrm{d}x.
\end{equation*}
Integration by parts in time gives $e^{t\Delta}(u_0-\mathbb Ph(0))$ in \eqref{eq:unormal1}. By \eqref{eq:hesti4}, this agrees with the leading term in \eqref{eq:main6} up to an $O(\epsilon_0^2t^{-\frac{3}{2}})$ error in $L_x^\infty$. Since $\widehat u_0(0)=0$, the momentum of $g_+$ alone determines the diffusive profile in \eqref{eq:main10}. The $|\xi|^{-1}$ singularity of $\nabla_\xi\mathbb P(\xi)$ on $t^{-1}<|\xi|<t^{-\frac{1}{2}}$ accounts for the $\sqrt{\log t}$ term in \eqref{eq:main11}, while convection produces the logarithmic correction in \eqref{eq:main12}.

\subsection{Organization of the paper}

Section~\ref{sec:bootstrap} introduces the caloric gauge formulation and states the main bootstrap proposition. We also recall the estimates for the pure Schr\"odinger map equation from \cite{LSZ}. In Section~\ref{sec:energy}, we establish the high order energy estimates. In Section~\ref{sec:profile}, we study the Schr\"odinger profile and its coupling to the fluid. Section~\ref{sec:fluid} is devoted to the decay and weighted estimates for the velocity. In Section~\ref{sec:proof}, we return to the original system and prove the main results.

\subsection{Notation}
We write $X\lesssim Y$ if $X\leq CY$ for some universal constant $C>0$, and $X\simeq Y$ if both $X\lesssim Y$ and $Y\lesssim X$. We write $a+$ for $a$ plus an arbitrarily small positive number. We write $\langle t\rangle=(1+t^2)^{\frac{1}{2}}$. We sometimes omit the summation sign for repeated spatial indices, in which case summation over $\{1,2\}$ is understood. We denote the Galilean vector field by $J=x+2it\nabla$. The Leray projection and its Fourier symbol are given by
\begin{equation}\label{eq:leraypro}
\mathbb P=\operatorname{Id}-\nabla\Delta^{-1}\nabla\cdot,\qquad \mathbb P(\xi)=\operatorname{Id}-\frac{\xi\otimes\xi}{|\xi|^2},\quad \xi\neq0.
\end{equation}

\subsection{Acknowledgements}
J. Huang was supported by the Guangdong Basic and Applied Basic Research Foundation (No. 2025A1515011984), the National Key Research and Development Program of China (No. 2024YFA1015300), the National Natural Science Foundation of China (No. 12301293) and the Beijing Institute of Technology Research Fund Program for Young Scholars. X. Sun was supported by National Natural Science Foundation of China (No. 12271497).  L. Zhao was supported by National Natural Science Foundation of China (No. 12341102 and No. 12271497).

\section{The caloric formulation and the bootstrap estimates}\label{sec:bootstrap}

This section has four parts. First, we derive the coupled equations in the caloric gauge. Second, we recall some analysis tools used below. Third, we define the $Z$ norms, state the bootstrap proposition and Corollary~\ref{cor:bootstrappsi}, and derive several fixed time estimates. Finally, we give the estimates for the connection coefficients and the pure Schr\"odinger map terms.

\subsection{Differential fields and the coupled equations}

Huang and Zhao \cite[(2.10)]{HZ} use the Coulomb gauge for the three dimensional system. We use the caloric gauge so that we can obtain better estimates for the connection coefficients (see \cite{LSZ}). The fluid coupling has the same covariant form in either gauge. For completeness, we recall the main steps of the derivation in \cite[(2.3)-(2.7)]{HZ}.

For the given $Q\in\mathbb S^2$, we use the oriented orthonormal basis $(v_\infty,w_\infty)$ of $T_Q\mathbb S^2$ fixed above, with $w_\infty=Q\times v_\infty$. We follow the caloric gauge construction of \cite[Proposition~4.2]{BIKT}. By \eqref{eq:energy}, $\|\nabla\phi(t)\|_{L_x^2}^2\leq\|u_0\|_{L_x^2}^2+\|\nabla\phi_0\|_{L_x^2}^2\lesssim\epsilon_0^2$. Thus, for each fixed $t$, the argument in the proof of \cite[Proposition~2.1]{LSZ} gives a global heat extension $\widetilde\phi$ satisfying
\begin{equation*}
\left\{\begin{aligned}
&\partial_s\widetilde\phi=\Delta\widetilde\phi+|\nabla\widetilde\phi|^2\widetilde\phi,\qquad s>0,\\
&\widetilde\phi(0,t,x)=\phi(t,x),\\
&\lim_{s\to\infty}\widetilde\phi(s,t,x)=Q.
\end{aligned}\right.
\end{equation*}
Let $(v,w)$ be the frame obtained by parallel transport of $(v_\infty,w_\infty)$ from $s=\infty$ along $\widetilde\phi$, with $w=\widetilde\phi\times v$. Set $\partial_0=\partial_s$, $\partial_3=\partial_t$, and
\begin{equation*}
\psi_m=v\cdot\partial_m\widetilde\phi+iw\cdot\partial_m\widetilde\phi,\qquad A_m=w\cdot\partial_m v,\qquad D_m=\partial_m+iA_m,\qquad 0\leq m\leq3.
\end{equation*}
The definitions and the orthonormality of $(\widetilde\phi,v,w)$ give, for $0\leq m\leq3$,
\begin{equation}\label{eq:cal1}
\partial_m\widetilde\phi=v\operatorname{Re}\psi_m+w\operatorname{Im}\psi_m,\quad \partial_m v=-\widetilde\phi\operatorname{Re}\psi_m+wA_m,\quad \partial_m w=-\widetilde\phi\operatorname{Im}\psi_m-vA_m.
\end{equation}
Here $\psi_0$ is the differential field in the heat direction, and the caloric gauge condition is $A_0=0$. The compatibility identities and the heat equation give
\begin{equation*}
D_l\psi_m=D_m\psi_l,\qquad [D_l,D_m]=i(\partial_lA_m-\partial_mA_l)=i\operatorname{Im}(\psi_l\overline{\psi_m}),\qquad \psi_0=D_j\psi_j.
\end{equation*}
Thus, for $m=1,2,3$,
\begin{equation*}
\partial_s\psi_m=D_m\psi_0=D_jD_j\psi_m+i\operatorname{Im}(\psi_m\overline{\psi_j})\psi_j,\qquad \partial_sA_m=\operatorname{Im}(\psi_0\overline{\psi_m}).
\end{equation*}
Fix $t$ and write $\psi=(\psi_1,\psi_2)$. Expanding $D_jD_j$ and integrating $\partial_sA_m$ from $s$ to $\infty$ with $A_m(\infty,t)=0$, we obtain, for $m=1,2,3$,
\begin{equation}\label{eq:cal2}
\begin{aligned}
(\partial_s-\Delta)\psi_m&=2i\partial_j(A_j\psi_m)-(A_jA_j+i\partial_jA_j)\psi_m+i\operatorname{Im}(\psi_m\overline{\psi_j})\psi_j,\\
\psi_m(0,t)&=v(0,t)\cdot\partial_m\phi(t)+iw(0,t)\cdot\partial_m\phi(t),\\
A_m(s,t)&=-\int_s^\infty\operatorname{Im}(\psi_0\overline{\psi_m})(r,t)\,\mathrm{d}r.
\end{aligned}
\end{equation}

The spatial heat data in \eqref{eq:cal2} are $\psi(0,t)=(\psi_1(0,t),\psi_2(0,t))$. To identify the heat data for $\psi_3$, we use the map equation in \eqref{eq:system} and the heat equation at $s=0$ to obtain
\begin{equation*}
\partial_t\phi+u_j\partial_j\phi=\phi\times\Delta\phi=\phi\times\partial_s\widetilde\phi(0,t).
\end{equation*}
Since $\phi\times v=w$ and $\phi\times w=-v$ at $s=0$, taking frame components gives
\begin{equation}\label{eq:cal3}
\psi_3(0,t)=i\psi_0(0,t)-u_j(t)\psi_j(0,t)=i(D_j\psi_j)(0,t)-u_j(t)\psi_j(0,t).
\end{equation}
We now work at $s=0$ and write $\psi_m(t)=\psi_m(0,t)$ and $A_m(t)=A_m(0,t)$. Applying $D_m$ to \eqref{eq:cal3} and using the compatibility identities, we obtain, for $m=1,2$,
\begin{align*}
D_3\psi_m=D_m\psi_3&=iD_mD_j\psi_j-(\partial_m u_j)\psi_j-u_jD_m\psi_j\\
&=iD_jD_j\psi_m+i[D_m,D_j]\psi_j-(\partial_m u_j)\psi_j-u_jD_j\psi_m.
\end{align*}
The curvature identity therefore gives
\begin{equation*}
i(D_3+u_jD_j)\psi_m+D_jD_j\psi_m=-i(\partial_m u_j)\psi_j+i\operatorname{Im}(\psi_j\overline{\psi_m})\psi_j.
\end{equation*}
The two operators on the left expand as
\begin{align*}
i(D_3+u_jD_j)\psi_m&=i(\partial_t+u_j\partial_j)\psi_m-(A_3+u_jA_j)\psi_m,\\
D_jD_j\psi_m&=\Delta\psi_m+2iA_j\partial_j\psi_m+(i\partial_jA_j-A_jA_j)\psi_m.
\end{align*}
At $s=0$, the first identity in \eqref{eq:cal1} gives
\begin{equation*}
\partial_m\phi\cdot\partial_j\phi=\operatorname{Re}(\psi_m\overline{\psi_j}).
\end{equation*}
Thus, at $s=0$, the velocity and the spatial differential fields satisfy the coupled system in physical time $t$
\begin{equation}\label{eq:couplemain1}
\left\{\begin{aligned}
&\partial_tu+u\cdot\nabla u+\nabla P=\Delta u-\partial_j\operatorname{Re}(\psi\overline{\psi_j}),\\
&\nabla\cdot u=0,\\
&i(\partial_t+u\cdot\nabla)\psi_m+\Delta\psi_m=-2iA_j\partial_j\psi_m-i(\partial_m u_j)\psi_j\\
&\qquad +(A_3+u_jA_j+A_jA_j-i\partial_jA_j)\psi_m+i\operatorname{Im}(\psi_j\overline{\psi_m})\psi_j,\\
&u(0)=u_0,\qquad \psi_m(0)=v(0,0)\cdot\partial_m\phi_0+iw(0,0)\cdot\partial_m\phi_0,\qquad m=1,2.
\end{aligned}\right.
\end{equation}
Since $\nabla\cdot u=0$, applying \eqref{eq:leraypro} to the velocity equation in \eqref{eq:couplemain1} gives
\begin{equation}\label{eq:couplemain2}
(\partial_t-\Delta)u=-\mathbb P\nabla\cdot\bigl(u\otimes u+\operatorname{Re}(\psi\otimes\overline\psi)\bigr).
\end{equation}

For $m=1,2$, the heat equations in \eqref{eq:cal2} have the same form as for a Schr\"odinger map. Keeping these spatial fields fixed, let $\left.\psi_3\right|_{u=0}$ solve the $m=3$ heat equation with data $\left.\psi_3(0,t)\right|_{u=0}=i\psi_0(0,t)$. By real linearity and \eqref{eq:cal3}, $\psi_3-\left.\psi_3\right|_{u=0}$ solves the same equation with data $-u_j(t)\psi_j(0,t)$. The two parts of $A_3$ are therefore given, for $s\geq0$, by
\begin{equation}\label{eq:A3u0}
\begin{aligned}
\left.A_3(s,t)\right|_{u=0}&=-\int_s^\infty\operatorname{Im}\bigl(\psi_0\,\overline{\left.\psi_3\right|_{u=0}}\bigr)(r,t)\,\mathrm{d}r,\\
A_3(s,t)-\left.A_3(s,t)\right|_{u=0}&=-\int_s^\infty\operatorname{Im}\bigl(\psi_0\,\overline{\psi_3-\left.\psi_3\right|_{u=0}}\bigr)(r,t)\,\mathrm{d}r.
\end{aligned}
\end{equation}
At $s=0$, the fluid coupling introduces the following nonlinear terms
\begin{equation}\label{eq:newnl}
-iu_j\partial_j\psi_m,\qquad -i(\partial_m u_j)\psi_j,\qquad \bigl(A_3-\left.A_3\right|_{u=0}+u_jA_j\bigr)\psi_m.
\end{equation}

\subsection{Some analysis tools}

For $f\in\mathcal S(\RR^2)$, we use the Fourier transform convention
\[
\widehat f(\xi)=\mathcal F f(\xi):=\frac{1}{2\pi}\int_{\RR^2}e^{-ix\cdot\xi}f(x)\,\mathrm{d}x,\qquad \mathcal F^{-1}f(x):=\frac{1}{2\pi}\int_{\RR^2}e^{ix\cdot\xi}f(\xi)\,\mathrm{d}\xi.
\]
Fix an even function $\chi\in C_c^\infty(\RR;[0,1])$ such that
\[
\operatorname{supp}\chi\subset[-2,2],\qquad \chi(r)=1\quad\text{for }|r|\leq1.
\]
For each $k\in\mathbb Z$, define
\[
\varphi_k(\xi):=\chi(2^{-k}|\xi|)-\chi(2^{-k+1}|\xi|).
\]
Then $\varphi_k$ is supported in $\{2^{k-1}\leq|\xi|\leq2^{k+1}\}$, and
\[
\sum_{k\in\mathbb Z}\varphi_k(\xi)=1,\qquad \sum_{j\leq k}\varphi_j(\xi)=\chi(2^{-k}|\xi|),\qquad \xi\neq0.
\]
We define the Littlewood-Paley projections by
\[
\widehat{P_k f}(\xi):=\varphi_k(\xi)\widehat f(\xi),\qquad \widehat{P_{\leq k}f}(\xi):=\chi(2^{-k}|\xi|)\widehat f(\xi),
\]
and write
\[
P_{<k}:=P_{\leq k-1},\qquad P_{>k}:=I-P_{\leq k},\qquad P_{\geq k}:=I-P_{<k}.
\]

\begin{lemma}[Linear dispersive estimate, \cite{HN}]\label{lem:lindis}
Let $0\leq\alpha_1\leq1$ and $\alpha_2>1+2\alpha_1$. For every $f:\RR^2\to\mathbb C$ with $\langle x\rangle^{\alpha_2}f\in L_x^2$ and every $t\neq0$, one has
\begin{equation}\label{eq:lineardis}
\|e^{it\Delta}f\|_{L_x^\infty}\lesssim |t|^{-1}\|\widehat f\|_{L_\xi^\infty}+|t|^{-1-\alpha_1}\|\langle x\rangle^{\alpha_2}f\|_{L_x^2},
\end{equation}
where the implicit constant depends only on $\alpha_1$ and $\alpha_2$.
\end{lemma}

\begin{lemma}[Decay estimate for the heat operator, \cite{MYZ}]
For $f\in\mathcal S(\RR^2)$, $s>0$ and any integer $l\geq0$, one has
\begin{equation}\label{eq:heatdec}
\|\nabla^le^{s\Delta}f\|_{L_x^q}\lesssim s^{-\left(\frac{1}{p}-\frac{1}{q}\right)-\frac{l}{2}}\|f\|_{L_x^p},\qquad 1\leq p\leq q\leq\infty.
\end{equation}
\end{lemma}

\subsection{The main bootstrap proposition}

Fix the parameters
\begin{equation}\label{eq:parameter}
0<\beta\ll\frac{1}{2},\qquad \delta=\frac{\beta}{3},\qquad N\in\mathbb N,\quad N\geq9.
\end{equation}

For $t\geq0$, define the profile $f$ and the vector field $J$ by
\[
f(t)=e^{-it\Delta}\psi(t),\qquad J=x+2it\nabla,\qquad J_j=x_j+2it\partial_j,\quad j=1,2.
\]
Then, for $i,j=1,2$,
\[
J_j\psi(t)=e^{it\Delta}(x_jf(t)),\qquad J_iJ_j\psi(t)=e^{it\Delta}(x_ix_jf(t)).
\]
\begin{definition}
The $Z$ norms of the differential fields and the velocity are given by
\begin{equation}\label{eq:Zpsi}
\|\psi(t)\|_{Z_\psi}=\langle t\rangle\|\psi(t)\|_{L_x^\infty}+\|\widehat f(t)\|_{L_\xi^\infty}+\|xf(t)\|_{L_x^2}+\langle t\rangle^{-\beta}\|x^2f(t)\|_{L_x^2}
\end{equation}
and
\begin{equation}\label{eq:Zu}
\begin{aligned}
\|u(t)\|_{Z_u}={}&\langle t\rangle\left(\sum_k2^{k+4k_+}\|P_ku(t)\|_{L_x^2}+\|\nabla u(t)\|_{L_x^2}\right)\\
&+\langle t\rangle^{\frac{3}{2}}\bigl(\|\nabla^2u(t)\|_{L_x^2}+\|\nabla u(t)\|_{L_x^\infty}\bigr)\\
&+\langle t\rangle^2\bigl(\|\nabla^3u(t)\|_{L_x^2}+\|\nabla^2u(t)\|_{L_x^\infty}\bigr)\\
&+\langle t\rangle^{-\delta}\|xu(t)\|_{L_x^2}+\langle t\rangle^{\frac{1}{2}-\delta}\|x\nabla u(t)\|_{L_x^2}\\
&+\langle t\rangle^{1-\delta}\bigl(\|x\nabla^2u(t)\|_{L_x^2}+\|x\nabla u(t)\|_{L_x^\infty}\bigr),
\end{aligned}
\end{equation}
where $k_+=\max\{k,0\}$.
\end{definition}
\begin{remark}
Bernstein inequality gives
\begin{equation*}
\|u\|_{L_x^\infty}\lesssim\sum_k2^k\|P_ku\|_{L_x^2}\leq\sum_k2^{k+4k_+}\|P_ku\|_{L_x^2}.
\end{equation*}
The dyadic norm also controls the sum of the $L_x^\infty$ bounds for the individual frequency components of $u$, allowing us to combine low frequency heat decay with high frequency Sobolev bounds for the quadratic forcing in the fluid Duhamel formula. The factor $2^{4k_+}$ gives additional control of the high frequencies, and the precise choice of the exponent $4$ is inessential.

The identity $[x,e^{t\Delta}]=-2t\nabla e^{t\Delta}$ and \eqref{eq:heatdec} show that commuting one spatial weight through the heat flow costs a factor $t^{\frac{1}{2}}$ relative to the unweighted heat rate. The commutator identities for $J$ acting on the fluid terms in \eqref{eq:newnl} recover the decay needed for both profile moments using only one spatial weight on $u$.

We require a uniform bound for the first moment of $f$ and allow the second moment to grow like $\langle t\rangle^\beta$. The exponent $\delta$ allows for the logarithmic growth in the weighted estimates for $u$ and the small losses arising from interpolation. By \eqref{eq:main11}, $\|xu(t)\|_{L_x^2}$ can in fact grow like $\sqrt{\log t}$.
\end{remark}

\begin{proposition}\label{prop:bsinit}
Under \eqref{eq:initsmall}, one has
\begin{equation}\label{eq:bsinit}
\|u(0)\|_{H^N}+\|u(0)\|_{L_x^1}+\|xu(0)\|_{H^3}+\|\psi(0)\|_{H^N}+\|\psi(0)\|_{Z_\psi}+\|u(0)\|_{Z_u}\lesssim\epsilon_0.
\end{equation}
\end{proposition}

\begin{proof}
By orthonormality of the caloric frame, $|\psi(0)|=|\nabla\phi_0|$. Hence
\begin{align*}
\|\langle x\rangle^2\psi(0)\|_{L_x^2}&=\|\langle x\rangle^2\nabla\phi_0\|_{L_x^2}\lesssim\epsilon_0,\\
\|\widehat{\psi(0)}\|_{L_\xi^\infty}&\lesssim\|\psi(0)\|_{L_x^1}\lesssim\|\langle x\rangle^2\psi(0)\|_{L_x^2}\lesssim\epsilon_0.
\end{align*}
Applying \cite[(4.4), (4.11)]{BIKT} at $s=0$ with $\sigma=N+1$ gives
\[
\|\psi(0)\|_{H^N}\lesssim\|\nabla\phi_0\|_{L_x^2}+\|\phi_0-Q\|_{\dot H^{N+1}}\lesssim\epsilon_0.
\]
Since $f(0)=\psi(0)$, Sobolev embedding and \eqref{eq:Zpsi} give
\[
\|\psi(0)\|_{Z_\psi}\lesssim\|\psi(0)\|_{H^2}+\|\widehat{\psi(0)}\|_{L_\xi^\infty}+\|\langle x\rangle^2\psi(0)\|_{L_x^2}\lesssim\epsilon_0.
\]
For the dyadic term in \eqref{eq:Zu}, Bernstein inequality at low frequencies and Cauchy-Schwarz at high frequencies give
\[
\sum_k2^{k+4k_+}\|P_ku(0)\|_{L_x^2}\lesssim\|u(0)\|_{L_x^1}\sum_{k\leq0}2^{2k}+\|u(0)\|_{H^N}\left(\sum_{k>0}2^{-2(N-5)k}\right)^{\frac{1}{2}}\lesssim\epsilon_0.
\]
By $x_i\partial_j u(0)=\partial_j(x_i u(0))-\delta_{ij}u(0)$ and Sobolev embedding,
\begin{align*}
\|x\nabla u(0)\|_{L_x^\infty}+\|x\nabla u(0)\|_{L_x^2}+\|x\nabla^2u(0)\|_{L_x^2}&\lesssim\|x\nabla u(0)\|_{H^2}+\|\nabla u(0)\|_{L_x^2}\\
&\lesssim\|xu(0)\|_{H^3}+\|u(0)\|_{H^2}.
\end{align*}
Bounding the unweighted derivative terms in \eqref{eq:Zu} by $\|u(0)\|_{H^4}$, we conclude that $\|u(0)\|_{Z_u}\lesssim\epsilon_0$.
\end{proof}

We now state the main bootstrap proposition of this paper.
\begin{proposition}\label{prop:bootstrapimp}
Set $\epsilon_1=\epsilon_0^{\frac{1}{2}}$. Suppose that the initial data satisfy \eqref{eq:initsmall} and that, for every $t\in[0,T]$, the solution satisfies
\begin{equation}\label{eq:bootstrapass}
\|\psi(t)\|_{H^N}+\langle t\rangle^{\frac{1}{2}}\|u(t)\|_{H^N}+\|\psi(t)\|_{Z_\psi}+\|u(t)\|_{Z_u}+\|\nabla u\|_{L^2(0,t;H^N)}\leq2\epsilon_1.
\end{equation}
Then, for $\epsilon_0$ sufficiently small and every $t\in[0,T]$,
\begin{equation}\label{eq:bootstrapimp}
\|\psi(t)\|_{H^N}+\langle t\rangle^{\frac{1}{2}}\|u(t)\|_{H^N}+\|\psi(t)\|_{Z_\psi}+\|u(t)\|_{Z_u}+\|\nabla u\|_{L^2(0,t;H^N)}\leq\epsilon_1.
\end{equation}
\end{proposition}
\begin{proof}
By Propositions~\ref{prop:energy}, \ref{prop:profile} and~\ref{prop:uznorm}, using Sobolev embedding for $t\leq1$ and \eqref{eq:lineardis} for $t\geq1$ to bound $\langle t\rangle\|\psi(t)\|_{L_x^\infty}$, we obtain, for every $t\in[0,T]$,
\begin{align*}
\|\psi(t)\|_{H^N}+\|\nabla u\|_{L^2(0,t;H^N)}&\lesssim\epsilon_1^2,\\
\|\psi(t)\|_{Z_\psi}+\langle t\rangle^{\frac{1}{2}}\|u(t)\|_{H^N}+\|u(t)\|_{Z_u}&\lesssim\epsilon_1^2.
\end{align*}
Summing the two estimates proves \eqref{eq:bootstrapimp} for sufficiently small $\epsilon_0$.
\end{proof}

\begin{corollary}[Scattering and pointwise asymptotics of the differential fields]\label{cor:bootstrappsi}
Let $\psi$ be the differential fields in the caloric gauge and let $g_+$ be the scattering state in Theorem~\ref{thm:main}. Then $\nabla g_+\in L_x^1$ and for every $t\geq0$,
\begin{equation}\label{eq:psisca1}
\|\psi(t)-e^{it\Delta}\nabla g_+\|_{H^1}\lesssim\epsilon_0^2\langle t\rangle^{-1}\log(2+t),
\end{equation}
\begin{equation}\label{eq:psisca2}
\psi(t)=e^{it\Delta}\nabla g_++O_{L_x^\infty}\left(\epsilon_0^2\langle t\rangle^{-\frac{3}{2}}\log^{\frac{3}{2}}(2+t)\right).
\end{equation}
More explicitly, for every $t\geq1$,
\begin{equation}\label{eq:psisca3}
\psi(t,x)=\frac{e^{i\frac{|x|^2}{4t}}}{2it}\widehat{\nabla g_+}\left(\frac{x}{2t}\right)+O_{L_x^\infty}\left(\epsilon_0t^{-\frac{3}{2}+\beta}\right).
\end{equation}
\end{corollary}
\begin{proof}
See Subsections~\ref{sec:psisca} and~\ref{sec:pointwise}.
\end{proof}

We next give some results of the bootstrap assumption.
\begin{lemma}\label{lem:bootstrapest}
Under \eqref{eq:bootstrapass}, for $0\leq t\leq T$, one has
\begin{align}
\|\nabla^l\psi(t)\|_{L_x^\infty}&\lesssim\epsilon_1\langle t\rangle^{-1+\frac{l\beta}{N}},\qquad 0\leq l\leq3,\label{eq:bootcor1}\\
\|J\psi(t)\|_{H^k}&\lesssim\epsilon_1\langle t\rangle^{\frac{\beta}{2}},\qquad 1\leq k\leq\frac{N}{2},\label{eq:bootcor2}\\
\|\nabla J\psi(t)\|_{L_x^2}&\lesssim\epsilon_1\langle t\rangle^{\frac{\beta}{N}}.\label{eq:bootcor3}
\end{align}
Moreover,
\begin{equation}\label{eq:bootcor4}
\|\psi\otimes\overline\psi\|_{H^N}\lesssim\epsilon_1^2\langle t\rangle^{-1},
\end{equation}
and
\begin{align}
\|u\otimes u\|_{H^N}&\lesssim\epsilon_1^2\langle t\rangle^{-\frac{3}{2}},\label{eq:bootcor5}\\
\|\nabla\cdot(u\otimes u)\|_{H^2}&\lesssim\epsilon_1^2\langle t\rangle^{-2},\label{eq:bootcor6}\\
\|x\nabla\cdot(u\otimes u)\|_{H^1}&\lesssim\epsilon_1^2\langle t\rangle^{-\frac{3}{2}+\delta}.\label{eq:bootcor7}
\end{align}
\end{lemma}
\begin{proof}
For $t\geq1$ and $j>0$, differentiation of the cutoff, Plancherel identity and \eqref{eq:bootstrapass} give
\begin{equation*}
\|x^2P_jf\|_{L_x^2}\lesssim\|x^2f\|_{L_x^2}+2^{-j}\|xf\|_{L_x^2}+2^{-2j}\|f\|_{L_x^2}\lesssim\epsilon_1t^\beta.
\end{equation*}
Applying this and the dispersive estimate we obtain
\begin{align*}
\|P_jf\|_{L_x^1}&\lesssim\|P_jf\|_{L_x^2}^{\frac{1}{2}}\|x^2P_jf\|_{L_x^2}^\frac{1}{2}\lesssim\epsilon_1 2^{-\frac{Nj}{2}}t^{\frac{\beta}{2}},\\
\|P_j\psi\|_{L_x^\infty}&\lesssim\min\bigl\{\|\psi\|_{L_x^\infty},t^{-1}\|P_jf\|_{L_x^1}\bigr\}\lesssim\epsilon_1t^{-1}\min\bigl\{1,2^{-\frac{Nj}{2}}t^{\frac{\beta}{2}}\bigr\}.
\end{align*}
Hence, for $1\leq l\leq3$,
\begin{equation*}
\|\nabla^l\psi\|_{L_x^\infty}\lesssim\epsilon_1t^{-1}\sum_{2^j\leq t^{\frac{\beta}{N}}}2^{lj}+\epsilon_1t^{-1+\frac{\beta}{2}}\sum_{2^j>t^{\frac{\beta}{N}}}2^{(l-\frac{N}{2})j}\lesssim\epsilon_1t^{-1+\frac{l\beta}{N}}.
\end{equation*}
Sobolev embedding for $t\leq1$ and \eqref{eq:Zpsi} for $l=0$ complete the proof of \eqref{eq:bootcor1}.

For any real $k$ with $1\leq k\leq\frac{N}{2}$, integration by parts in $\xi$ and Plancherel inequality give
\begin{align*}
\|J\psi\|_{H^k}^2=\|xf\|_{H^k}^2&\lesssim\|\langle\xi\rangle^{2k}\widehat f\|_{L_\xi^2}\|\nabla_\xi^2\widehat f\|_{L_\xi^2}+\|\langle\xi\rangle^{k-1}\widehat f\|_{L_\xi^2}^2\\
&\lesssim\|f\|_{H^{2k}}\|x^2f\|_{L_x^2}+\|f\|_{H^{k-1}}^2\lesssim\epsilon_1^2\langle t\rangle^\beta.
\end{align*}
Taking $k=\frac{N}{2}$ in \eqref{eq:bootcor2} and interpolating with the $L_x^2$ bound for $J\psi$ in \eqref{eq:Zpsi} and \eqref{eq:bootstrapass}, we obtain
\begin{equation*}
\|\nabla J\psi\|_{L_x^2}\lesssim\|J\psi\|_{L_x^2}^{1-\frac{2}{N}}\|J\psi\|_{H^{\frac{N}{2}}}^{\frac{2}{N}}\lesssim\epsilon_1\langle t\rangle^{\frac{\beta}{N}}.
\end{equation*}

By \eqref{eq:Zu}, \eqref{eq:bootstrapass} and Gagliardo-Nirenberg inequality,
\begin{align*}
\|xu\|_{H^1}&\lesssim\|xu\|_{L_x^2}+\|x\nabla u\|_{L_x^2}+\|u\|_{L_x^2}\lesssim\epsilon_1\langle t\rangle^\delta,\\
\|xu\|_{L_x^\infty}&\lesssim\|xu\|_{L_x^2}^{\frac{1}{2}}\bigl(\|x\nabla^2u\|_{L_x^2}+\|\nabla u\|_{L_x^2}\bigr)^{\frac{1}{2}}\lesssim\epsilon_1\langle t\rangle^{-\frac{1}{2}+\delta}.
\end{align*}
The fractional Leibniz rule gives
\begin{align*}
\|\psi\otimes\overline\psi\|_{H^N}&\lesssim\|\psi\|_{L_x^\infty}\|\psi\|_{H^N}\lesssim\epsilon_1^2\langle t\rangle^{-1},\\
\|u\otimes u\|_{H^N}&\lesssim\|u\|_{L_x^\infty}\|u\|_{H^N}\lesssim\epsilon_1^2\langle t\rangle^{-\frac{3}{2}}.
\end{align*}
Applying the product rule and placing $x$ on the undifferentiated velocity factor, we obtain from \eqref{eq:Zu} and the preceding bounds for $xu$
\begin{align*}
\|\nabla\cdot(u\otimes u)\|_{H^2}&\lesssim\|u\|_{L_x^\infty}\|\nabla u\|_{H^2}+\|\nabla u\|_{L_x^\infty}\|u\|_{H^2}\lesssim\epsilon_1^2\langle t\rangle^{-2},\\
\|x\nabla\cdot(u\otimes u)\|_{H^1}&\lesssim\|xu\|_{L_x^\infty}\|\nabla u\|_{H^1}+\|xu\|_{H^1}\|\nabla u\|_{L_x^\infty}\lesssim\epsilon_1^2\langle t\rangle^{-\frac{3}{2}+\delta}.
\end{align*}
\end{proof}

\subsection{Caloric estimates and the pure Schr\"odinger map terms from \texorpdfstring{\cite{LSZ}}{Li, Sun and Zhao}}

We use the spatial heat envelope arguments of \cite[Propositions~3.4, 3.6 and~4.16]{LSZ} at orders $0\leq\sigma\leq N$. For each fixed physical time $t$, we have the following estimates along the heat flow.

\begin{lemma}[Caloric estimates]\label{lem:pureschApsi}
Under \eqref{eq:bootstrapass}, for $0\leq t\leq T$, $s\geq0$, $0\leq\sigma\leq N$ and integers $1\leq j\leq4$, one has
\begin{align}
\sup_{s\geq0}\|\psi(s,t)\|_{H^N}&\lesssim\epsilon_1,\label{eq:schmap1}\\
\|\psi(s,t)\|_{L_x^\infty}&\lesssim\epsilon_1(\langle t\rangle+s)^{-1},\label{eq:schmap2}\\
\|\nabla^j\psi(s,t)\|_{L_x^\infty}&\lesssim\epsilon_1s^{-\frac{j}{2}}(\langle t\rangle+s)^{-1},\qquad s>0,\label{eq:schmap3}\\
\int_s^\infty\|\nabla\psi(r,t)\|_{L_x^\infty}\,\mathrm{d}r&\lesssim\epsilon_1(\langle t\rangle+s)^{-\frac{1}{2}},\label{eq:schmap4}\\
\|\widehat A(0,t)\|_{L_\xi^\infty}&\lesssim\epsilon_1^2,\label{eq:schmap5}\\
\|A(s,t)\|_{L_x^\infty}&\lesssim\epsilon_1^2(\langle t\rangle+s)^{-\frac{3}{2}},\label{eq:schmap6}\\
\|\nabla^jA(s,t)\|_{L_x^\infty}&\lesssim\epsilon_1^2s^{-\frac{j}{2}}(\langle t\rangle+s)^{-\frac{3}{2}},\qquad s>0,\label{eq:schmap7}\\
\|A(s,t)\|_{L_x^2}&\lesssim\epsilon_1^2(\langle t\rangle+s)^{-1}(1+\log\langle t\rangle),\label{eq:schmap8}\\
\|A(s,t)\|_{\dot H^{\sigma+1}}&\lesssim\epsilon_1(\langle t\rangle+s)^{-1}\|\psi(0,t)\|_{\dot H^\sigma},\label{eq:schmap9}\\
\sup_{s\geq0}\|\nabla A(s,t)\|_{L_x^\infty}&\lesssim\epsilon_1^2\langle t\rangle^{-2}(1+\log\langle t\rangle),\label{eq:schmap10}\\
\|xA(0,t)\|_{L_x^2}&\lesssim\epsilon_1^2.\label{eq:schmap11}
\end{align}
At $s=0$, the pure temporal connection satisfies
\begin{equation}\label{eq:schmap12}
\|\left.A_3(0,t)\right|_{u=0}\|_{L_x^\infty}\lesssim\epsilon_1^2\langle t\rangle^{-2}(1+\log\langle t\rangle),\qquad \|\left.A_3(0,t)\right|_{u=0}\|_{L_x^2}\lesssim\epsilon_1^2\langle t\rangle^{-1},
\end{equation}
and, for every integer $1\leq\sigma\leq N$,
\begin{equation}\label{eq:schmap13}
\|\left.A_3(0,t)\right|_{u=0}\|_{\dot H^\sigma}\lesssim\epsilon_1\langle t\rangle^{-1}\|\psi(0,t)\|_{\dot H^\sigma}.
\end{equation}
\end{lemma}
\begin{proof}
Summing the energy envelope bounds at $\sigma=0,N$ using \cite[(3.7), (3.9)]{LSZ} gives \eqref{eq:schmap1}. The remaining estimates for $\psi$ follow from \cite[(4.9), (4.11), (4.14)]{LSZ}, and those for $A$ from \cite[(4.5), (4.20), (4.22), (4.23), (4.43), (4.44), (4.47)]{LSZ}, with dyadic summation in \eqref{eq:schmap3} and \eqref{eq:schmap7}. The bounds for $\left.A_3\right|_{u=0}$ follow from \cite[(4.83), (4.84), (4.78)]{LSZ}, respectively.
\end{proof}

By \eqref{eq:couplemain1} and \eqref{eq:A3u0} at $s=0$, the pure Schr\"odinger map contribution $f_{\mathrm{map}}^D(t)$ to $f(t)-f(0)$ has components
\begin{equation}\label{eq:schmapduhamel}
\begin{aligned}
(f_{\mathrm{map}}^D)_m(t)=-i\int_0^t e^{-i\tau\Delta}\Bigl[&-2iA_j\partial_j\psi_m+\bigl(\left.A_3\right|_{u=0}+A_jA_j-i\partial_jA_j\bigr)\psi_m\\
&+i\operatorname{Im}(\psi_j\overline{\psi_m})\psi_j\Bigr](\tau)\,\mathrm{d}\tau,\qquad m=1,2.
\end{aligned}
\end{equation}

We recall from \cite{LSZ} the energy estimate for the pure Schr\"odinger map terms and their contributions to the Fourier bound and the first and second moments of the profile. The weighted energy estimates of \cite{LSZ} suffice for the coupled energy argument. At the higher regularity considered here, we obtain stronger bounds for the full pure Schr\"odinger map Duhamel term by proving time-integrated $L_x^2$ estimates for $\langle x\rangle^2\partial_t f_{\mathrm{map}}^D$.

\begin{proposition}[Pure Schr\"odinger map contributions]\label{prop:pureschprofile}
Under \eqref{eq:bootstrapass}, for $0\leq t\leq T$, one has
\begin{align}
\bigl|\operatorname{Re}\langle f(t),\partial_t f_{\mathrm{map}}^D(t)\rangle_{H^N}\bigr|&\lesssim\epsilon_1^2\langle t\rangle^{-2}(1+\log\langle t\rangle)\|\psi(t)\|_{H^N}^2,\label{eq:schmappro1}\\
\|\widehat{f_{\mathrm{map}}^D}(t)\|_{L_\xi^\infty}&\lesssim\epsilon_1^3,\label{eq:schmappro2}\\
\|xf_{\mathrm{map}}^D(t)\|_{L_x^2}\leq\int_0^t\|x\partial_\tau f_{\mathrm{map}}^D(\tau)\|_{L_x^2}\,\mathrm{d}\tau&\lesssim\epsilon_1^3,\label{eq:schmappro3}\\
\|x^2f_{\mathrm{map}}^D(t)\|_{L_x^2}\leq\int_0^t\|x^2\partial_\tau f_{\mathrm{map}}^D(\tau)\|_{L_x^2}\,\mathrm{d}\tau&\lesssim\epsilon_1^3\langle t\rangle^\beta.\label{eq:schmappro4}
\end{align}
\end{proposition}
\begin{proof}
Estimate \eqref{eq:schmappro1} follows from the energy argument of \cite[Proposition~5.1]{LSZ} at order $N$ with \eqref{eq:schmap9}, \eqref{eq:schmap10}, \eqref{eq:schmap12} and \eqref{eq:schmap13}. For $t\geq1$, the contribution of $[1,t]$ to \eqref{eq:schmappro2} is bounded as in the proof of \cite[Proposition~6.1, (6.2)]{LSZ}. On the same interval, the estimates for the commuted source terms follow from the proofs of \cite[Propositions~7.1 and~8.1, (7.3) and (8.3)]{LSZ}. For the first moment, the sharper bound $\epsilon_1^3\tau^{-\frac{3}{2}}$ in the estimates following \cite[(7.11)]{LSZ} is integrable in time. On $[0,1]$, the corresponding Fourier and commuted source estimates follow from Sobolev embedding, \eqref{eq:bootstrapass} and \eqref{eq:bootcor2} with $k=4$.

It remains to estimate the magnetic term when all the vector fields fall on $\partial_j\psi_m$. For the first moment, \eqref{eq:schmap6} and \eqref{eq:bootcor3} give
\begin{equation*}
\int_0^t\|A_j\partial_jJ\psi_m\|_{L_x^2}\,\mathrm{d}\tau\lesssim\int_0^t\|A\|_{L_x^\infty}\|\nabla J\psi\|_{L_x^2}\,\mathrm{d}\tau\lesssim\epsilon_1^3\int_0^t\langle\tau\rangle^{-\frac{3}{2}+\frac{\beta}{N}}\,\mathrm{d}\tau\lesssim\epsilon_1^3.
\end{equation*}
For the second moment, choose $k$ such that $2^k\leq\langle\tau\rangle^{\frac{1}{2}}<2^{k+1}$. By Bernstein inequality and \eqref{eq:schmap6},
\begin{equation*}
\|A P_{\leq k}\nabla J^2\psi\|_{L_x^2}\lesssim 2^k\|A\|_{L_x^\infty}\|J^2\psi\|_{L_x^2}\lesssim\epsilon_1^2\langle\tau\rangle^{-1}\|J^2\psi\|_{L_x^2}.
\end{equation*}

At high frequencies, we use $J_i=x_i+2i\tau\partial_i$ for the outer vector field in $J_iJ_j\psi$ to write
\begin{equation*}
P_{>k}\partial_lJ_i=x_iP_{>k}\partial_l+[P_{>k}\partial_l,x_i]+2i\tau P_{>k}\partial_l\partial_i.
\end{equation*}
The commutator has uniformly bounded symbol $\partial_{\xi_i}\bigl(\xi_l(1-\chi(2^{-k}|\xi|))\bigr)$. Moreover, Bernstein inequality and Cauchy-Schwarz give
\begin{align*}
\|P_{>k}\nabla J\psi\|_{L_x^\infty}+\|P_{>k}\nabla^2J\psi\|_{L_x^2}&\lesssim\sum_{j\geq k-1}2^{2j}\|P_jJ\psi\|_{L_x^2}\lesssim 2^{-\frac{5k}{2}}\|J\psi\|_{H^{\frac{9}{2}}}.
\end{align*}
Using \eqref{eq:schmap11}, \eqref{eq:schmap6}, \eqref{eq:bootstrapass} and \eqref{eq:bootcor2} at order $\frac{9}{2}$, we obtain
\begin{align*}
\|A P_{>k}\nabla J^2\psi\|_{L_x^2}&\lesssim\|xA\|_{L_x^2}\|P_{>k}\nabla J\psi\|_{L_x^\infty}+\|A\|_{L_x^\infty}\bigl(\|J\psi\|_{L_x^2}+\tau\|P_{>k}\nabla^2J\psi\|_{L_x^2}\bigr)\\
&\lesssim\bigl(2^{-\frac{5k}{2}}\|xA\|_{L_x^2}+(1+\tau2^{-\frac{5k}{2}})\|A\|_{L_x^\infty}\bigr)\|J\psi\|_{H^{\frac{9}{2}}}\lesssim\epsilon_1^3\langle\tau\rangle^{-\frac{5}{4}+\frac{\beta}{2}}.
\end{align*}
Combining the two frequency ranges and using \eqref{eq:Zpsi} yields
\begin{equation*}
\int_0^t\|A\nabla J^2\psi\|_{L_x^2}\,\mathrm{d}\tau\lesssim\epsilon_1^3\int_0^t\bigl(\langle\tau\rangle^{-1+\beta}+\langle\tau\rangle^{-\frac{5}{4}+\frac{\beta}{2}}\bigr)\,\mathrm{d}\tau\lesssim\epsilon_1^3\langle t\rangle^\beta.
\end{equation*}
This proves \eqref{eq:schmappro3} and \eqref{eq:schmappro4}.
\end{proof}

We conclude this section with decay estimates for the higher order nonlinear terms arising from the coupling to the fluid.
\begin{lemma}\label{lem:highnl}
Under \eqref{eq:bootstrapass}, the following estimates hold at $s=0$ for $0\leq t\leq T$:
\begin{align}
\|A_3-\left.A_3\right|_{u=0}\|_{H^3}+\|u_jA_j\|_{H^N}&\lesssim\epsilon_1^3\langle t\rangle^{-2+\frac{3\beta}{N}},\label{eq:highnl2}\\
\|A_3-\left.A_3\right|_{u=0}\|_{H^N}&\lesssim\epsilon_1^3\langle t\rangle^{-\frac{3}{2}}.\label{eq:highnl1}
\end{align}
\end{lemma}
\begin{proof}
By \eqref{eq:schmap6}, \eqref{eq:schmap8}, \eqref{eq:schmap9} and \eqref{eq:bootstrapass},
\begin{equation*}
\|u_jA_j\|_{H^N}\lesssim\|u\|_{L_x^\infty}\|A\|_{H^N}+\|u\|_{H^N}\|A\|_{L_x^\infty}\lesssim\epsilon_1^3\langle t\rangle^{-2+\frac{3\beta}{N}}.
\end{equation*}

Fix $t\in[0,T]$. We estimate a solution $\psi_3$ of the $m=3$ equation in \eqref{eq:cal2} with arbitrary data at $s=0$. By real linearity, the same estimates apply to $\psi_3-\left.\psi_3\right|_{u=0}$ with data $-u_l(t)\psi_l(0,t)$.

Taking the $H^3$ energy estimate and absorbing the first order term by the heat dissipation, we obtain
\begin{equation*}
\frac{\mathrm{d}}{\mathrm{d}s}\|\psi_3\|_{H^3}^2+\|\nabla\psi_3\|_{H^3}^2\lesssim\bigl(\|A\|_{W^{4,\infty}}+\|A\|_{W^{3,\infty}}^2+\|\psi\|_{W^{3,\infty}}^2\bigr)\|\psi_3\|_{H^3}^2.
\end{equation*}
The coefficient is bounded by $C\epsilon_1^2\langle s\rangle^{-\frac{3}{2}}$, by \eqref{eq:schmap1}, \eqref{eq:schmap8}, \eqref{eq:schmap9} and Sobolev embedding for $0\leq s\leq1$ and by \eqref{eq:schmap2}, \eqref{eq:schmap3}, \eqref{eq:schmap6} and \eqref{eq:schmap7} for $s\geq1$. Hence Gronwall inequality gives
\begin{equation}\label{eq:highnl3}
\sup_{s\geq0}\|\psi_3(s,t)\|_{H^3}+\|\nabla\psi_3\|_{L_s^2H^3}\lesssim\|\psi_3(0,t)\|_{H^3}.
\end{equation}
At $s=0$, the fixed time estimate \eqref{eq:bootcor1} and \eqref{eq:bootstrapass} give
\begin{equation*}
\|u_l\psi_l(0,t)\|_{H^3}\lesssim\|u\|_{H^3}\|\psi(0,t)\|_{W^{3,\infty}}\lesssim\epsilon_1^2\langle t\rangle^{-\frac{3}{2}+\frac{3\beta}{N}}.
\end{equation*}
For $0\leq s\leq1$, interpolation between \eqref{eq:schmap1} and \eqref{eq:schmap2} gives $\|\nabla^j\psi\|_{L_x^\infty}\lesssim\epsilon_1\langle t\rangle^{-1+\frac{j}{N-1}}$ for $1\leq j\leq4$. For $s\geq1$, we use \eqref{eq:schmap3} and \eqref{eq:schmap7}. Since $\psi_0=\partial_l\psi_l+iA_l\psi_l$ and $\frac{4}{N-1}\leq\frac{1}{2}$, we obtain
\begin{align*}
\|\psi_0\|_{W^{3,\infty}}&\lesssim
\begin{cases}
\epsilon_1\langle t\rangle^{-1+\frac{4}{N-1}},&0\leq s\leq1,\\
\epsilon_1s^{-\frac{1}{2}}(\langle t\rangle+s)^{-1},&s\geq1,
\end{cases}\\
\int_0^\infty\|\psi_0(s,t)\|_{W^{3,\infty}}\,\mathrm{d}s&\lesssim\epsilon_1\langle t\rangle^{-\frac{1}{2}}.
\end{align*}
Applying \eqref{eq:highnl3} to the difference in the second identity of \eqref{eq:A3u0}, i.e., to $\psi_3-\left.\psi_3\right|_{u=0}$ with initial data $-u_l(t)\psi_l(0,t)$ at $s=0$, we obtain
\begin{equation*}
\|A_3-\left.A_3\right|_{u=0}\|_{H^3}\lesssim\|u_l\psi_l(0,t)\|_{H^3}\int_0^\infty\|\psi_0(s,t)\|_{W^{3,\infty}}\,\mathrm{d}s\lesssim\epsilon_1^3\langle t\rangle^{-2+\frac{3\beta}{N}}.
\end{equation*}
This proves \eqref{eq:highnl2}.

For the $H^N$ estimate, we first control $\|\psi_3-\left.\psi_3\right|_{u=0}\|_{L_s^2L_x^\infty}$ by establishing the corresponding estimate for $\psi_3$ with arbitrary initial data. For a function $g\in L_x^2$, Bernstein inequality and integration in $s$ give
\begin{equation*}
\|e^{s\Delta}g\|_{L_s^2L_x^\infty}^2\lesssim\sum_{k,l}\frac{2^{k+l}\|P_kg\|_{L_x^2}\|P_lg\|_{L_x^2}}{2^{2k}+2^{2l}}\lesssim\sum_{k,l}2^{-|k-l|}\|P_kg\|_{L_x^2}\|P_lg\|_{L_x^2}\lesssim\|g\|_{L_x^2}^2.
\end{equation*}
Plancherel identity also gives $\|e^{s\Delta}g\|_{L_s^\infty L_x^2}+\|\nabla e^{s\Delta}g\|_{L_s^2L_x^2}\lesssim\|g\|_{L_x^2}$. Applying these estimates and Minkowski inequality to the Duhamel formula
\begin{equation*}
\psi_3(s,t)=e^{s\Delta}\psi_3(0,t)+\int_0^s e^{(s-r)\Delta}\bigl((\partial_r-\Delta)\psi_3\bigr)(r,t)\,\mathrm{d}r,
\end{equation*}
we obtain on every finite heat time interval $[0,S]$
\begin{equation*}
\|\psi_3\|_{L_s^\infty L_x^2}+\|\nabla\psi_3\|_{L_s^2L_x^2}+\|\psi_3\|_{L_s^2L_x^\infty}\lesssim\|\psi_3(0,t)\|_{L_x^2}+\|(\partial_s-\Delta)\psi_3\|_{L_s^1L_x^2}.
\end{equation*}
By \eqref{eq:schmap2}, \eqref{eq:schmap6} and \eqref{eq:schmap7} with $j=1$,
\begin{align*}
\|A\|_{L_s^2L_x^\infty}+\|\psi\|_{L_s^2L_x^\infty}^2&\lesssim\epsilon_1^2\langle t\rangle^{-1},\\
\|\nabla A\|_{L_s^1L_x^\infty}&\lesssim\epsilon_1^2\int_0^\infty s^{-\frac{1}{2}}(\langle t\rangle+s)^{-\frac{3}{2}}\,\mathrm{d}s\lesssim\epsilon_1^2\langle t\rangle^{-1}.
\end{align*}
Expanding $\partial_j(A_j\psi_3)$ in \eqref{eq:cal2} and using these bounds, we have
\begin{align*}
\|(\partial_s-\Delta)\psi_3\|_{L_s^1L_x^2}&\lesssim\|A\|_{L_s^2L_x^\infty}\|\nabla\psi_3\|_{L_s^2L_x^2}\\
&\quad+\bigl(\|\nabla A\|_{L_s^1L_x^\infty}+\|A\|_{L_s^2L_x^\infty}^2+\|\psi\|_{L_s^2L_x^\infty}^2\bigr)\|\psi_3\|_{L_s^\infty L_x^2}\\
&\lesssim\epsilon_1^2\bigl(\|\nabla\psi_3\|_{L_s^2L_x^2}+\|\psi_3\|_{L_s^\infty L_x^2}\bigr).
\end{align*}
Absorbing the last two terms in the Duhamel estimate and letting $S\to\infty$, we obtain
\begin{equation}\label{eq:highnl4}
\|\psi_3\|_{L_s^\infty L_x^2}+\|\nabla\psi_3\|_{L_s^2L_x^2}+\|\psi_3\|_{L_s^2L_x^\infty}\lesssim\|\psi_3(0,t)\|_{L_x^2}.
\end{equation}

We next estimate $\|\psi_3-\left.\psi_3\right|_{u=0}\|_{L_s^\infty H^N}$ and $\|\psi_0\|_{L_s^2H^N}$. By \eqref{eq:schmap1}, \eqref{eq:schmap2}, \eqref{eq:schmap6}, \eqref{eq:schmap8}, \eqref{eq:schmap9} and the Leibniz rule,
\begin{align*}
\|A\|_{H^N}&\lesssim\epsilon_1^2,\qquad \|\nabla A\|_{H^N}\lesssim\epsilon_1^2(\langle t\rangle+s)^{-1},\\
\|A_lA_l\|_{H^N}+\sum_l\bigl(\||\psi_l|^2\|_{H^N}+\|\psi_l^2\|_{H^N}\bigr)&\lesssim\|A\|_{L_x^\infty}\|A\|_{H^N}+\|\psi\|_{L_x^\infty}\|\psi\|_{H^N}\\
&\lesssim\epsilon_1^2(\langle t\rangle+s)^{-1}.
\end{align*}
Together with the coefficient estimates in the proof of \eqref{eq:highnl4}, this gives
\begin{align*}
&\|\partial_jA_j\|_{L_s^1L_x^\infty\cap L_s^2H^N}+\|A_jA_j\|_{L_s^1L_x^\infty\cap L_s^2H^N}\\
&\quad+\sum_j\bigl(\||\psi_j|^2\|_{L_s^1L_x^\infty\cap L_s^2H^N}+\|\psi_j^2\|_{L_s^1L_x^\infty\cap L_s^2H^N}\bigr)\lesssim\epsilon_1^2.
\end{align*}

For $m=1,2,3$, taking the $H^N$ energy estimate in \eqref{eq:cal2} on $[0,S]$ and integrating $\partial_j(A_j\psi_m)$ by parts, we obtain
\begin{align*}
\|\psi_m\|_{L_s^\infty H^N}+\|\nabla\psi_m\|_{L_s^2H^N}&\lesssim\|\psi_m(0,t)\|_{H^N}+\|A_j\psi_m\|_{L_s^2H^N}\\
&\quad+\|(A_jA_j+i\partial_jA_j)\psi_m\|_{L_s^1H^N}+\|\operatorname{Im}(\psi_m\overline{\psi_j})\psi_j\|_{L_s^1H^N}\\
&\lesssim\|\psi_m(0,t)\|_{H^N}+\epsilon_1^2\bigl(\|\psi_m\|_{L_s^\infty H^N}+\|\psi_m\|_{L_s^2L_x^\infty}\bigr).
\end{align*}
Since \eqref{eq:highnl4} applies to each component of \eqref{eq:cal2} with the spatial coefficients fixed, absorbing the $L_s^\infty H^N$ term and letting $S\to\infty$, we obtain
\begin{equation}\label{eq:highnl5}
\sup_{s\geq0}\|\psi_m(s,t)\|_{H^N}+\|\nabla\psi_m\|_{L_s^2H^N}\lesssim\|\psi_m(0,t)\|_{H^N}.
\end{equation}
Taking $m=1,2$ in \eqref{eq:highnl5} gives $\|\nabla\psi\|_{L_s^2H^N}\lesssim\epsilon_1$. Since $\psi_0=\partial_l\psi_l+iA_l\psi_l$,
\begin{equation*}
\|\psi_0\|_{L_s^2H^N}\lesssim\|\nabla\psi\|_{L_s^2H^N}+\|A\|_{L_s^2L_x^\infty}\|\psi\|_{L_s^\infty H^N}+\|A\|_{L_s^\infty H^N}\|\psi\|_{L_s^2L_x^\infty}\lesssim\epsilon_1.
\end{equation*}

At $s=0$, \eqref{eq:bootstrapass} yields
\begin{align*}
\|u_l\psi_l\|_{H^N}&\lesssim\|u\|_{L_x^\infty}\|\psi\|_{H^N}+\|u\|_{H^N}\|\psi\|_{L_x^\infty}\lesssim\epsilon_1^2\langle t\rangle^{-1},\\
\|u_l\psi_l\|_{L_x^2}&\lesssim\|u\|_{L_x^2}\|\psi\|_{L_x^\infty}\lesssim\epsilon_1^2\langle t\rangle^{-\frac{3}{2}}.
\end{align*}
Applying \eqref{eq:highnl5} and \eqref{eq:highnl4} to $\psi_3-\left.\psi_3\right|_{u=0}$ with initial data $-u_l(t)\psi_l(0,t)$ at $s=0$, we conclude from \eqref{eq:A3u0} that
\begin{align*}
\|A_3-\left.A_3\right|_{u=0}\|_{H^N}&\lesssim\|\psi_0\|_{L_s^1L_x^\infty}\|\psi_3-\left.\psi_3\right|_{u=0}\|_{L_s^\infty H^N}\\
&\quad+\|\psi_0\|_{L_s^2H^N}\|\psi_3-\left.\psi_3\right|_{u=0}\|_{L_s^2L_x^\infty}\\
&\lesssim\|\psi_0\|_{L_s^1L_x^\infty}\|u_l\psi_l(0,t)\|_{H^N}+\|\psi_0\|_{L_s^2H^N}\|u_l\psi_l(0,t)\|_{L_x^2}\\
&\lesssim\epsilon_1^3\langle t\rangle^{-\frac{3}{2}}.
\end{align*}
This proves \eqref{eq:highnl1}.
\end{proof}

\section{High order energy estimates}\label{sec:energy}

\begin{proposition}\label{prop:energy}
Under \eqref{eq:bsinit} and \eqref{eq:bootstrapass}, one has
\begin{equation}\label{eq:energyest1}
\sup_{0\leq t\leq T}\bigl(\|u(t)\|_{H^N}^2+\|\psi(t)\|_{H^N}^2\bigr)+\int_0^T\|\nabla u(t)\|_{H^N}^2\,\mathrm{d}t\lesssim\epsilon_1^4.
\end{equation}
\end{proposition}

\begin{proof}
At order zero, integration by parts in \eqref{eq:couplemain1} gives
\begin{align*}
&\frac{1}{2}\frac{\mathrm{d}}{\mathrm{d}t}\bigl(\|u\|_{L_x^2}^2+\|\psi\|_{L_x^2}^2\bigr)+\|\nabla u\|_{L_x^2}^2\\
&\qquad=\int(\partial_lu_m)\operatorname{Re}(\psi_m\overline{\psi_l})\,\mathrm{d}x-\int(\partial_mu_l)\operatorname{Re}(\psi_l\overline{\psi_m})\,\mathrm{d}x=0.
\end{align*}

For $1\leq j\leq N$, the $j$-th order energy identity for the velocity equation in \eqref{eq:couplemain1} reads
\begin{equation*}
\frac{1}{2}\frac{\mathrm{d}}{\mathrm{d}t}\|\nabla^ju\|_{L_x^2}^2+\|\nabla^{j+1}u\|_{L_x^2}^2=\int\bigl[-\nabla^ju\cdot\nabla^j(u_l\partial_lu)+(\partial_l\nabla^ju_m)\nabla^j\operatorname{Re}(\psi_m\overline{\psi_l})\bigr]\,\mathrm{d}x.
\end{equation*}
The Schr\"odinger equation in \eqref{eq:couplemain1} gives
\begin{align*}
&\frac{1}{2}\frac{\mathrm{d}}{\mathrm{d}t}\|\nabla^j\psi\|_{L_x^2}^2=\operatorname{Im}\int\overline{\nabla^j\psi_m}\,\nabla^j\Bigl[-iu_l\partial_l\psi_m-i(\partial_mu_l)\psi_l-2iA_l\partial_l\psi_m\\
&\qquad+\bigl(A_3+u_lA_l+A_lA_l-i\partial_lA_l\bigr)\psi_m+i\operatorname{Im}(\psi_l\overline{\psi_m})\psi_l\Bigr]\,\mathrm{d}x.
\end{align*}

Since $\partial_lu_l=0$, the principal transport terms in the two identities satisfy
\begin{align*}
\int\nabla^ju\cdot u_l\partial_l\nabla^ju\,\mathrm{d}x&=-\frac{1}{2}\int(\partial_lu_l)|\nabla^ju|^2\,\mathrm{d}x=0,\\
\operatorname{Re}\int\overline{\nabla^j\psi_m}\,u_l\partial_l\nabla^j\psi_m\,\mathrm{d}x&=-\frac{1}{2}\int(\partial_lu_l)|\nabla^j\psi_m|^2\,\mathrm{d}x=0.
\end{align*}
The potential from the fluid in \eqref{eq:newnl} is real, so
\begin{equation*}
\operatorname{Im}\int\bigl(A_3-\left.A_3\right|_{u=0}+u_lA_l\bigr)|\nabla^j\psi_m|^2\,\mathrm{d}x=0.
\end{equation*}
Adding the two energy identities, summing over $1\leq j\leq N$ and including the $L_x^2$ identity, we obtain
\begin{equation}\label{eq:energyest2}
\begin{aligned}
&\frac{1}{2}\frac{\mathrm{d}}{\mathrm{d}t}\bigl(\|u\|_{H^N}^2+\|\psi\|_{H^N}^2\bigr)+\|\nabla u\|_{H^N}^2\\
&=-\sum_{j=1}^N\int\nabla^ju\cdot[\nabla^j,u_l]\partial_lu\,\mathrm{d}x\\
&\quad+\sum_{j=1}^N\int(\partial_l\nabla^ju_m)\nabla^j\operatorname{Re}(\psi_m\overline{\psi_l})\,\mathrm{d}x\\
&\quad-\sum_{j=1}^N\operatorname{Re}\int\overline{\nabla^j\psi_m}\bigl([\nabla^j,u_l]\partial_l\psi_m+\nabla^j((\partial_mu_l)\psi_l)\bigr)\,\mathrm{d}x\\
&\quad+\sum_{j=1}^N\operatorname{Im}\int\overline{\nabla^j\psi_m}\,[\nabla^j,A_3-\left.A_3\right|_{u=0}+u_lA_l]\psi_m\,\mathrm{d}x\\
&\quad+\operatorname{Im}\Bigl\langle\psi_m,-2iA_l\partial_l\psi_m+\bigl(\left.A_3\right|_{u=0}+A_lA_l-i\partial_lA_l\bigr)\psi_m+i\operatorname{Im}(\psi_l\overline{\psi_m})\psi_l\Bigr\rangle_{H^N}.
\end{aligned}
\end{equation}

For the first term in \eqref{eq:energyest2}, Leibniz formula and Gagliardo-Nirenberg inequality give
\begin{align*}
&\sum_{j=1}^N\left|\int\nabla^ju\cdot[\nabla^j,u_l]\partial_lu\,\mathrm{d}x\right|\\
&\quad\lesssim\|\nabla u\|_{L_x^\infty}\|\nabla u\|_{L_x^2}^2+\sum_{j=2}^N\|\nabla^ju\|_{L_x^2}\sum_{a=0}^{j-1}\|\nabla^a\nabla u\|_{L_x^{\frac{2(j-1)}{a}}}\|\nabla^{j-1-a}\nabla u\|_{L_x^{\frac{2(j-1)}{j-1-a}}}\\
&\quad\lesssim\|\nabla u\|_{L_x^\infty}\|u\|_{H^N}^2.
\end{align*}
For the second term, H\"older inequality and interpolation give
\begin{align*}
&\sum_{j=1}^N\left|\int(\partial_l\nabla^ju_m)\nabla^j\operatorname{Re}(\psi_m\overline{\psi_l})\,\mathrm{d}x\right|\\
&\quad\lesssim\sum_{j=1}^N\|\nabla^{j+1}u\|_{L_x^2}\sum_{a=0}^j\|\nabla^a\psi\|_{L_x^{\frac{2j}{a}}}\|\nabla^{j-a}\psi\|_{L_x^{\frac{2j}{j-a}}}\\
&\quad\lesssim\|\psi\|_{L_x^\infty}\sum_{j=1}^N\|\nabla^{j+1}u\|_{L_x^2}\|\nabla^j\psi\|_{L_x^2}\lesssim\|\nabla u\|_{H^N}\|\psi\|_{L_x^\infty}\|\psi\|_{H^N}.
\end{align*}
For the third term, Leibniz formula, interpolation and Young inequality give
\begin{align*}
&\sum_{j=1}^N\left|\operatorname{Re}\int\overline{\nabla^j\psi_m}\bigl([\nabla^j,u_l]\partial_l\psi_m+\nabla^j((\partial_mu_l)\psi_l)\bigr)\,\mathrm{d}x\right|\\
&\quad\lesssim\sum_{j=1}^N\|\nabla^j\psi\|_{L_x^2}\sum_{a=0}^j\|\nabla^a\nabla u\|_{L_x^{\frac{2j}{a}}}\|\nabla^{j-a}\psi\|_{L_x^{\frac{2j}{j-a}}}\\
&\quad\lesssim\sum_{j=1}^N\|\nabla^j\psi\|_{L_x^2}\bigl(\|\nabla u\|_{L_x^\infty}\|\nabla^j\psi\|_{L_x^2}+\|\nabla^{j+1}u\|_{L_x^2}\|\psi\|_{L_x^\infty}\bigr)\\
&\quad\lesssim\|\nabla u\|_{L_x^\infty}\|\psi\|_{H^N}^2+\|\nabla u\|_{H^N}\|\psi\|_{L_x^\infty}\|\psi\|_{H^N}.
\end{align*}
For the fourth term, interpolation, Sobolev embedding, \eqref{eq:highnl2}, \eqref{eq:highnl1} and \eqref{eq:bootstrapass} give
\begin{align*}
&\sum_{j=1}^N\left|\operatorname{Im}\int\overline{\nabla^j\psi_m}\,[\nabla^j,A_3-\left.A_3\right|_{u=0}+u_lA_l]\psi_m\,\mathrm{d}x\right|\\
&\quad\lesssim\bigl(\|A_3-\left.A_3\right|_{u=0}+u_lA_l\|_{H^3}\|\psi\|_{H^N}+\|A_3-\left.A_3\right|_{u=0}+u_lA_l\|_{H^N}\|\psi\|_{L_x^\infty}\bigr)\|\psi\|_{H^N}\\
&\quad\lesssim\epsilon_1^3\langle t\rangle^{-2+\frac{3\beta}{N}}\|\psi\|_{H^N}^2+\epsilon_1^4\langle t\rangle^{-\frac{5}{2}}\|\psi\|_{H^N}\\
&\quad\lesssim\epsilon_1^2\langle t\rangle^{-2+\frac{3\beta}{N}}\|\psi\|_{H^N}^2+\epsilon_1^6\langle t\rangle^{-\frac{5}{2}}.
\end{align*}
For the fifth term, \eqref{eq:schmappro1} gives
\begin{align*}
&\left|\operatorname{Im}\Bigl\langle\psi_m,-2iA_l\partial_l\psi_m+\bigl(\left.A_3\right|_{u=0}+A_lA_l-i\partial_lA_l\bigr)\psi_m+i\operatorname{Im}(\psi_l\overline{\psi_m})\psi_l\Bigr\rangle_{H^N}\right|\\
&\quad\lesssim\epsilon_1^2\langle t\rangle^{-2}(1+\log\langle t\rangle)\|\psi\|_{H^N}^2.
\end{align*}

Combining the second and third estimates, we use Young inequality in the form
\begin{equation*}
C\|\nabla u\|_{H^N}\|\psi\|_{L_x^\infty}\|\psi\|_{H^N}\leq\frac{1}{2}\|\nabla u\|_{H^N}^2+C\|\psi\|_{L_x^\infty}^2\|\psi\|_{H^N}^2.
\end{equation*}
Also by \eqref{eq:Zu}, \eqref{eq:Zpsi} and \eqref{eq:bootstrapass},
\begin{equation*}
\|\nabla u\|_{L_x^\infty}\lesssim\epsilon_1\langle t\rangle^{-\frac{3}{2}},\qquad \|\psi\|_{L_x^\infty}\lesssim\epsilon_1\langle t\rangle^{-1}.
\end{equation*}
Substituting these estimates into \eqref{eq:energyest2} we obtain
\begin{equation*}
\frac{\mathrm{d}}{\mathrm{d}t}\bigl(\|u\|_{H^N}^2+\|\psi\|_{H^N}^2\bigr)+\|\nabla u\|_{H^N}^2\lesssim\epsilon_1\langle t\rangle^{-\frac{3}{2}}\bigl(\|u\|_{H^N}^2+\|\psi\|_{H^N}^2\bigr)+\epsilon_1^6\langle t\rangle^{-\frac{5}{2}}.
\end{equation*}
By Gronwall inequality and \eqref{eq:bsinit}, we conclude that
\begin{equation*}
\sup_{0\leq t\leq T}\bigl(\|u(t)\|_{H^N}^2+\|\psi(t)\|_{H^N}^2\bigr)+\int_0^T\|\nabla u(\tau)\|_{H^N}^2\,\mathrm{d}\tau\lesssim\epsilon_1^4.
\end{equation*}
This proves \eqref{eq:energyest1}.
\end{proof}

\section{The Schr\"odinger profile and the fluid coupling}\label{sec:profile}

\begin{proposition}\label{prop:profile}
Under \eqref{eq:bsinit} and \eqref{eq:bootstrapass}, for $0\leq t\leq T$, the profile $f(t)=e^{-it\Delta}\psi(t)$ satisfies
\begin{equation*}
\|\widehat f(t)\|_{L_\xi^\infty}+\|xf(t)\|_{L_x^2}+\langle t\rangle^{-\beta}\|x^2f(t)\|_{L_x^2}\lesssim\epsilon_1^2.
\end{equation*}
\end{proposition}
\begin{proof}
For $t\in[0,T]$ with $t\leq1$, integration by parts in \eqref{eq:couplemain1}, together with \eqref{eq:bootstrapass}, \eqref{eq:Zu} and \eqref{eq:schmap6}, gives
\begin{align*}
\frac{\mathrm{d}}{\mathrm{d}t}\|\langle x\rangle^2\psi\|_{L_x^2}&\lesssim\|\langle x\rangle\nabla\psi\|_{L_x^2}+\bigl(\|u\|_{L_x^\infty}+\|A\|_{L_x^\infty}\bigr)\|\langle x\rangle\psi\|_{L_x^2}\\
&\quad+\bigl(\|\nabla u\|_{L_x^\infty}+\|\psi\|_{L_x^\infty}^2\bigr)\|\langle x\rangle^2\psi\|_{L_x^2}\\
&\lesssim\|\langle x\rangle\nabla\psi\|_{L_x^2}+\|\langle x\rangle^2\psi\|_{L_x^2}.
\end{align*}
A further integration by parts gives
\begin{equation*}
\|\langle x\rangle\nabla\psi\|_{L_x^2}^2=-\operatorname{Re}\int\langle x\rangle^2\overline{\psi}\Delta\psi\,\mathrm{d}x+2\|\psi\|_{L_x^2}^2\lesssim\|\langle x\rangle^2\psi\|_{L_x^2}\|\Delta\psi\|_{L_x^2}+\|\psi\|_{L_x^2}^2.
\end{equation*}
Since $\|\psi(t)\|_{H^2}\lesssim\epsilon_0$ by \eqref{eq:energyest1}, Gronwall inequality and \eqref{eq:bsinit} yield $\|\langle x\rangle^2\psi(t)\|_{L_x^2}+\|\langle x\rangle\nabla\psi(t)\|_{L_x^2}\lesssim\epsilon_0$. Expanding $J_j=x_j+2it\partial_j$, we have
\begin{equation*}
J_iJ_j\psi=x_ix_j\psi+2it\bigl(x_i\partial_j\psi+x_j\partial_i\psi+\delta_{ij}\psi\bigr)-4t^2\partial_i\partial_j\psi.
\end{equation*}
Since $t\leq1$,
\begin{equation*}
\|xf(t)\|_{L_x^2}+\|x^2f(t)\|_{L_x^2}\lesssim\|\langle x\rangle^2\psi(t)\|_{L_x^2}+t\|\langle x\rangle\nabla\psi(t)\|_{L_x^2}+(t+t^2)\|\psi(t)\|_{H^2}\lesssim\epsilon_0.
\end{equation*}
Using $\|\widehat f(t)\|_{L_\xi^\infty}=\|\widehat\psi(t)\|_{L_\xi^\infty}\lesssim\|\psi(t)\|_{L_x^1}\lesssim\|\langle x\rangle^2\psi(t)\|_{L_x^2}$ and Sobolev embedding, we conclude from \eqref{eq:Zpsi} that
\begin{equation}\label{eq:profileshort}
\|\psi(t)\|_{Z_\psi}\lesssim\|\langle x\rangle^2\psi(t)\|_{L_x^2}+\|\psi(t)\|_{H^2}\lesssim\epsilon_0.
\end{equation}
It therefore suffices to consider $1\leq t\leq T$ in the following three subsections.

\subsection{Uniform Fourier control of the profile}

We omit Fourier constants in the estimates below. By \eqref{eq:schmapduhamel} and \eqref{eq:newnl}, the Duhamel formula on $[1,t]$ gives
\begin{align*}
\widehat f_m(t,\xi)&=\widehat f_m(1,\xi)+(\widehat{f_{\mathrm{map}}^D})_m(t,\xi)-(\widehat{f_{\mathrm{map}}^D})_m(1,\xi)\\
&\quad-\int_1^t e^{i\tau|\xi|^2}\mathcal F\bigl[u_l\partial_l\psi_m+(\partial_m u_l)\psi_l\bigr](\tau,\xi)\,\mathrm{d}\tau\\
&\quad-i\int_1^t e^{i\tau|\xi|^2}\mathcal F\bigl[(A_3-\left.A_3\right|_{u=0}+u\cdot A)\psi_m\bigr](\tau,\xi)\,\mathrm{d}\tau.
\end{align*}
For $1\leq\tau\leq t$ we have
\begin{equation*}
\|\mathcal F[u\cdot\nabla\psi_m]\|_{L_\xi^\infty}\lesssim\left\|\int e^{i\tau(|\xi|^2-|\xi-\eta|^2)}(\xi-\eta)\cdot\widehat u(\eta)\widehat f_m(\xi-\eta)\,\mathrm{d}\eta\right\|_{L_\xi^\infty}.
\end{equation*}
The transport multiplier satisfies
\[
(\xi-\eta)e^{i\tau(|\xi|^2-|\xi-\eta|^2)}=\frac{1}{2i\tau}\nabla_\eta e^{i\tau(|\xi|^2-|\xi-\eta|^2)}.
\]
Integrating by parts in $\eta$ gives
\begin{equation}\label{eq:profilehat1}
\begin{aligned}
&2i\tau\int e^{i\tau(|\xi|^2-|\xi-\eta|^2)}(\xi-\eta)\cdot\widehat u(\eta)\widehat f_m(\xi-\eta)\,\mathrm{d}\eta\\
&\quad=-\int e^{i\tau(|\xi|^2-|\xi-\eta|^2)}(\nabla_\eta\cdot\widehat u)(\eta)\widehat f_m(\xi-\eta)\,\mathrm{d}\eta\\
&\qquad+\int e^{i\tau(|\xi|^2-|\xi-\eta|^2)}\widehat u(\eta)\cdot(\nabla\widehat f_m)(\xi-\eta)\,\mathrm{d}\eta.
\end{aligned}
\end{equation}

Splitting at $|\eta|=2^k$, Cauchy-Schwarz and Plancherel inequality give
\begin{align*}
\|\widehat{xu}\|_{L_\eta^1}&\lesssim\|1\|_{L^2(|\eta|\leq2^k)}\|\widehat{xu}\|_{L_\eta^2}+\||\eta|^{-2}\|_{L^2(|\eta|>2^k)}\||\eta|^2\widehat{xu}\|_{L_\eta^2}\\
&\lesssim 2^k\|xu\|_{L_x^2}+2^{-k}\|\nabla^2(xu)\|_{L_x^2}.
\end{align*}
Optimizing in $k$ and applying the same estimate to $\nabla u$, we obtain from $\|\nabla^2(xu)\|_{L_x^2}\lesssim\|x\nabla^2u\|_{L_x^2}+\|\nabla u\|_{L_x^2}$, \eqref{eq:Zu} and \eqref{eq:bootstrapass} that
\begin{equation}\label{eq:profilehat2}
\begin{aligned}
\|\nabla_\eta\widehat u\|_{L_\eta^1}&\lesssim\|xu\|_{L_x^2}^{\frac{1}{2}}\bigl(\|x\nabla^2u\|_{L_x^2}+\|\nabla u\|_{L_x^2}\bigr)^{\frac{1}{2}}\lesssim\epsilon_1\tau^{-\frac{1}{2}+\delta},\\
\||\eta|\widehat u\|_{L_\eta^1}&\lesssim\|\nabla u\|_{L_x^2}^{\frac{1}{2}}\|\nabla^3u\|_{L_x^2}^{\frac{1}{2}}\lesssim\epsilon_1\tau^{-\frac{3}{2}}.
\end{aligned}
\end{equation}
Applying Young inequality to \eqref{eq:profilehat1}, we obtain from \eqref{eq:profilehat2}, \eqref{eq:Zpsi} and \eqref{eq:bootstrapass}
\begin{equation*}
\|\mathcal F[u\cdot\nabla\psi_m]\|_{L_\xi^\infty}\lesssim\tau^{-1}\|\nabla_\eta\widehat u\|_{L_\eta^1}\|\widehat f_m\|_{L_\xi^\infty}+\tau^{-1}\|u\|_{L_x^2}\|xf_m\|_{L_x^2}\lesssim\epsilon_1^2\tau^{-\frac{3}{2}+\delta}.
\end{equation*}
For the other quadratic term, \eqref{eq:Zpsi}, \eqref{eq:bootstrapass} and \eqref{eq:profilehat2} give
\[
\|\mathcal F[(\partial_m u_l)\psi_l]\|_{L_\xi^\infty}\lesssim\||\eta|\widehat u\|_{L_\eta^1}\|\widehat f\|_{L_\xi^\infty}\lesssim\epsilon_1^2\tau^{-\frac{3}{2}}.
\]

For the remaining terms, \eqref{eq:highnl2} and \eqref{eq:bootstrapass} give
\begin{equation*}
\left\|\mathcal F\left[\bigl(A_3-\left.A_3\right|_{u=0}+u_jA_j\bigr)\psi\right]\right\|_{L_\xi^\infty}\lesssim\|A_3-\left.A_3\right|_{u=0}+u_jA_j\|_{L_x^2}\|\psi\|_{L_x^2}\lesssim\epsilon_1^4\tau^{-2+\frac{3\beta}{N}}.
\end{equation*}
By \eqref{eq:schmappro2}, $\|\widehat{f_{\mathrm{map}}^D}(t)-\widehat{f_{\mathrm{map}}^D}(1)\|_{L_\xi^\infty}\lesssim\epsilon_1^3$. Duhamel formula on $[1,t]$ and \eqref{eq:profileshort} give
\begin{equation*}
\|\widehat f(t)\|_{L_\xi^\infty}\lesssim\|\widehat f(1)\|_{L_\xi^\infty}+\epsilon_1^2\lesssim\epsilon_1^2.
\end{equation*}

\subsection{The first moment of the profile}

Applying $J_j$ to the Schr\"odinger equation in \eqref{eq:couplemain1} and using \eqref{eq:schmapduhamel}, we obtain
\begin{align*}
(i\partial_t+\Delta)J_j\psi_m&=ie^{it\Delta}x_j\partial_t(f_{\mathrm{map}}^D)_m+J_j\bigl(-iu_l\partial_l\psi_m-i(\partial_m u_l)\psi_l\bigr)\\
&\quad+J_j\bigl((A_3-\left.A_3\right|_{u=0}+u\cdot A)\psi_m\bigr).
\end{align*}
By the definition of $J_j$, the transport term satisfies
\begin{equation}\label{eq:Jcom1}
2it\,u_j\partial_j\psi=u_jJ_j\psi-(x\cdot u)\psi.
\end{equation}
Applying \eqref{eq:Jcom1} with $\partial_j u$ in place of $u$ and using $[J_j,\partial_l]=-\delta_{jl}$, we obtain
\begin{equation}\label{eq:Jcom2}
[J_j,u_l\partial_l]\psi_m=2it(\partial_j u_l)\partial_l\psi_m-u_j\psi_m=(\partial_j u_l)J_l\psi_m-\partial_j(x\cdot u)\psi_m.
\end{equation}
Also
\begin{equation*}
J_j\bigl((\partial_m u_l)\psi_l\bigr)=(\partial_m u_l)J_j\psi_l+2it(\partial_j\partial_m u_l)\psi_l.
\end{equation*}
Hence,
\begin{align*}
(i\partial_t+\Delta)J_j\psi_m&=ie^{it\Delta}x_j\partial_t(f_{\mathrm{map}}^D)_m-iu_l\partial_lJ_j\psi_m\\
&\quad-i(\partial_j u_l)J_l\psi_m-i(\partial_m u_l)J_j\psi_l+i\partial_j(x\cdot u)\psi_m\\
&\quad+2t(\partial_j\partial_m u_l)\psi_l+(A_3-\left.A_3\right|_{u=0}+u\cdot A)J_j\psi_m\\
&\quad+2it\partial_j(A_3-\left.A_3\right|_{u=0}+u\cdot A)\psi_m.
\end{align*}
Since $\partial_lu_l=0$, the principal transport term in the $L_x^2$ energy estimate for $J_j\psi_m$ satisfies
\begin{equation*}
\operatorname{Re}\int(u_l\partial_lJ_j\psi_m)\overline{J_j\psi_m}\,\mathrm{d}x=-\frac{1}{2}\int(\partial_lu_l)|J_j\psi_m|^2\,\mathrm{d}x=0.
\end{equation*}
By \eqref{eq:bootstrapass}, \eqref{eq:Zu} and \eqref{eq:Zpsi}, the remaining quadratic terms satisfy
\begin{align*}
\|(\nabla u)J\psi\|_{L_x^2}&\lesssim\|\nabla u\|_{L_x^\infty}\|J\psi\|_{L_x^2}\lesssim\epsilon_1^2t^{-\frac{3}{2}},\\
\|\nabla(x\cdot u)\psi\|_{L_x^2}&\lesssim\bigl(\|u\|_{L_x^2}+\|x\nabla u\|_{L_x^2}\bigr)\|\psi\|_{L_x^\infty}\lesssim\epsilon_1^2t^{-\frac{3}{2}+\delta},\\
t\|(\nabla^2u)\psi\|_{L_x^2}&\lesssim t\|\nabla^2u\|_{L_x^2}\|\psi\|_{L_x^\infty}\lesssim\epsilon_1^2t^{-\frac{3}{2}}.
\end{align*}
For the real potential,
\begin{equation*}
\operatorname{Im}\int(A_3-\left.A_3\right|_{u=0}+u\cdot A)|J_j\psi_m|^2\,\mathrm{d}x=0.
\end{equation*}
By \eqref{eq:highnl2} and \eqref{eq:Zpsi},
\begin{align*}
t\|\partial_j(A_3-\left.A_3\right|_{u=0}+u\cdot A)\psi_m\|_{L_x^2}&\lesssim t\|A_3-\left.A_3\right|_{u=0}+u\cdot A\|_{H^3}\|\psi\|_{L_x^\infty}\lesssim\epsilon_1^4t^{-2+\frac{3\beta}{N}}.
\end{align*}
Applying the $L_x^2$ energy inequality to $J\psi$, we obtain
\begin{equation*}
\frac{\mathrm{d}}{\mathrm{d}t}\|J\psi\|_{L_x^2}\lesssim\|x\partial_t f_{\mathrm{map}}^D\|_{L_x^2}+\epsilon_1^2t^{-\frac{3}{2}+\delta}.
\end{equation*}
Integrating from $1$ to $t$ and using \eqref{eq:schmappro3} and \eqref{eq:profileshort} gives
\begin{align*}
\|xf(t)\|_{L_x^2}=\|J\psi(t)\|_{L_x^2}&\lesssim\|xf(1)\|_{L_x^2}+\epsilon_1^2\lesssim\epsilon_1^2.
\end{align*}

\subsection{The second moment of the profile}

Applying $J_iJ_j$ to the Schr\"odinger equation in \eqref{eq:couplemain1} and using \eqref{eq:schmapduhamel}, we obtain
\begin{align*}
(i\partial_t+\Delta)J_iJ_j\psi_m&=ie^{it\Delta}x_ix_j\partial_t(f_{\mathrm{map}}^D)_m+J_iJ_j\bigl(-iu_l\partial_l\psi_m-i(\partial_m u_l)\psi_l\bigr)\\
&\quad+J_iJ_j\bigl((A_3-\left.A_3\right|_{u=0}+u\cdot A)\psi_m\bigr).
\end{align*}
Using $[J_iJ_j,u_l\partial_l]=J_i[J_j,u_l\partial_l]+[J_i,u_l\partial_l]J_j$ and computing $[J_i,[J_j,u_l\partial_l]]$ by \eqref{eq:Jcom2}, we obtain
\begin{align*}
[J_iJ_j,u_l\partial_l]\psi_m&=[J_j,u_l\partial_l]J_i\psi_m+[J_i,u_l\partial_l]J_j\psi_m\\
&\quad-4t^2(\partial_i\partial_j u_l)\partial_l\psi_m-2it(\partial_i u_j+\partial_j u_i)\psi_m.
\end{align*}
Applying \eqref{eq:Jcom1} with $\partial_i\partial_j u$ in place of $u$ and using the product rule, we have
\begin{align*}
-4t^2(\partial_i\partial_j u_l)\partial_l\psi_m&=2it(\partial_i\partial_j u_l)J_l\psi_m-2itx_l(\partial_i\partial_j u_l)\psi_m,\\
x_l\partial_i\partial_j u_l+\partial_i u_j+\partial_j u_i&=\partial_i\partial_j(x\cdot u).
\end{align*}
Substituting these identities and applying \eqref{eq:Jcom2} to the two first order commutators, we obtain
\begin{align}
[J_iJ_j,u_l\partial_l]\psi_m&=(\partial_j u_l)J_lJ_i\psi_m+(\partial_i u_l)J_lJ_j\psi_m-\partial_j(x\cdot u)J_i\psi_m-\partial_i(x\cdot u)J_j\psi_m\notag\\
&\quad+2it(\partial_i\partial_j u_l)J_l\psi_m-2it\partial_i\partial_j(x\cdot u)\psi_m.\label{eq:Jcom3}
\end{align}
Thus the twice commuted transport contains at most one spatial weight on the velocity. For the other quadratic term, the two commutations give
\begin{align*}
J_iJ_j\bigl((\partial_m u_l)\psi_l\bigr)&=(\partial_m u_l)J_iJ_j\psi_l+2it(\partial_i\partial_m u_l)J_j\psi_l\\
&\quad+2it(\partial_j\partial_m u_l)J_i\psi_l-4t^2(\partial_i\partial_j\partial_m u_l)\psi_l.
\end{align*}
Hence,
\begin{align*}
(i\partial_t+\Delta)J_iJ_j\psi_m&=ie^{it\Delta}x_ix_j\partial_t(f_{\mathrm{map}}^D)_m-iu_l\partial_lJ_iJ_j\psi_m\\
&\quad-i(\partial_j u_l)J_lJ_i\psi_m-i(\partial_i u_l)J_lJ_j\psi_m-i(\partial_m u_l)J_iJ_j\psi_l\\
&\quad+i\partial_j(x\cdot u)J_i\psi_m+i\partial_i(x\cdot u)J_j\psi_m\\
&\quad+2t(\partial_i\partial_j u_l)J_l\psi_m-2t\partial_i\partial_j(x\cdot u)\psi_m\\
&\quad+2t(\partial_i\partial_m u_l)J_j\psi_l+2t(\partial_j\partial_m u_l)J_i\psi_l\\
&\quad+4it^2(\partial_i\partial_j\partial_m u_l)\psi_l+(A_3-\left.A_3\right|_{u=0}+u\cdot A)J_iJ_j\psi_m\\
&\quad+2it\partial_i(A_3-\left.A_3\right|_{u=0}+u\cdot A)J_j\psi_m\\
&\quad+2it\partial_j(A_3-\left.A_3\right|_{u=0}+u\cdot A)J_i\psi_m\\
&\quad-4t^2\partial_i\partial_j(A_3-\left.A_3\right|_{u=0}+u\cdot A)\psi_m.
\end{align*}
Since $\nabla\cdot u=0$, the principal transport again satisfies
\begin{equation*}
\operatorname{Re}\int(u_l\partial_lJ_iJ_j\psi_m)\overline{J_iJ_j\psi_m}\,\mathrm{d}x=-\frac{1}{2}\int(\partial_lu_l)|J_iJ_j\psi_m|^2\,\mathrm{d}x=0.
\end{equation*}
For the terms containing $J^2\psi$ or $J\psi$, \eqref{eq:bootstrapass}, \eqref{eq:Zu} and \eqref{eq:Zpsi} give
\begin{align*}
\|(\nabla u)J^2\psi\|_{L_x^2}&\lesssim\|\nabla u\|_{L_x^\infty}\|J^2\psi\|_{L_x^2}\lesssim\epsilon_1^2t^{-\frac{3}{2}+\beta},\\
\|uJ\psi\|_{L_x^2}&\lesssim\|u\|_{L_x^\infty}\|J\psi\|_{L_x^2}\lesssim\epsilon_1^2t^{-1},\\
\|(x\nabla u)J\psi\|_{L_x^2}&\lesssim\|x\nabla u\|_{L_x^\infty}\|J\psi\|_{L_x^2}\lesssim\epsilon_1^2t^{-1+\delta},\\
t\|(\nabla^2u)J\psi\|_{L_x^2}&\lesssim t\|\nabla^2u\|_{L_x^\infty}\|J\psi\|_{L_x^2}\lesssim\epsilon_1^2t^{-1}.
\end{align*}
For the terms containing $\psi$, using the $L_x^2$ bounds for the velocity coefficients in \eqref{eq:Zu}, we obtain from \eqref{eq:bootstrapass} and \eqref{eq:Zpsi}
\begin{align*}
t\|(\nabla u)\psi\|_{L_x^2}&\lesssim t\|\nabla u\|_{L_x^2}\|\psi\|_{L_x^\infty}\lesssim\epsilon_1^2t^{-1},\\
t\|(x\nabla^2u)\psi\|_{L_x^2}&\lesssim t\|x\nabla^2u\|_{L_x^2}\|\psi\|_{L_x^\infty}\lesssim\epsilon_1^2t^{-1+\delta},\\
t^2\|(\nabla^3u)\psi\|_{L_x^2}&\lesssim t^2\|\nabla^3u\|_{L_x^2}\|\psi\|_{L_x^\infty}\lesssim\epsilon_1^2t^{-1}.
\end{align*}
For the real potential,
\begin{equation*}
\operatorname{Im}\int(A_3-\left.A_3\right|_{u=0}+u\cdot A)|J_iJ_j\psi_m|^2\,\mathrm{d}x=0.
\end{equation*}
By \eqref{eq:highnl2}, \eqref{eq:Zpsi} and $H^3\hookrightarrow W^{1,\infty}$,
\begin{align*}
t\|\nabla(A_3-\left.A_3\right|_{u=0}+u\cdot A)J\psi\|_{L_x^2}&\lesssim\epsilon_1^3t^{-1+\frac{3\beta}{N}}\|J\psi\|_{L_x^2}\lesssim\epsilon_1^4t^{-1+\frac{3\beta}{N}},\\
t^2\|\nabla^2(A_3-\left.A_3\right|_{u=0}+u\cdot A)\psi\|_{L_x^2}&\lesssim\epsilon_1^3t^{\frac{3\beta}{N}}\|\psi\|_{L_x^\infty}\lesssim\epsilon_1^4t^{-1+\frac{3\beta}{N}}.
\end{align*}
Applying the $L_x^2$ energy inequality to $J^2\psi$, we obtain
\begin{equation*}
\frac{\mathrm{d}}{\mathrm{d}t}\|J^2\psi\|_{L_x^2}\lesssim\|x^2\partial_t f_{\mathrm{map}}^D\|_{L_x^2}+\epsilon_1^2t^{-1+\delta}.
\end{equation*}
Integrating from $1$ to $t$, we obtain from \eqref{eq:schmappro4}, \eqref{eq:profileshort} and $\frac{3\beta}{N}\leq\delta<\beta$ that
\begin{equation*}
\|x^2f(t)\|_{L_x^2}=\|J^2\psi(t)\|_{L_x^2}\lesssim\|x^2f(1)\|_{L_x^2}+\epsilon_1^3t^\beta+\epsilon_1^2t^\delta+\epsilon_1^4t^{\frac{3\beta}{N}}\lesssim\epsilon_1^2t^\beta.
\end{equation*}
This completes the proof of Proposition~\ref{prop:profile}.
\end{proof}

\subsection{Improved decay and regularity of the profile}

We next strengthen the uniform $L_x^2$ bound for $xf$ to an $H^3$ bound and improve \eqref{eq:bootcor1} for $0\leq l\leq3$.

\begin{corollary}\label{cor:profilehigh}
Under \eqref{eq:bsinit} and \eqref{eq:bootstrapass}, for $0\leq t\leq T$ one has
\begin{equation}\label{eq:prohigh1}
\langle t\rangle\|\psi(t)\|_{W^{3,\infty}}+\|J\psi(t)\|_{H^3}\lesssim\epsilon_1^2.
\end{equation}
\end{corollary}
\begin{proof}
For $1\leq t\leq T$, we obtain from \eqref{eq:Jcom1}, \eqref{eq:Zpsi}, \eqref{eq:Zu} and \eqref{eq:bootstrapass}
\begin{align*}
\|u_j\partial_j\psi\|_{L_x^2}&\lesssim t^{-1}\bigl(\|u\|_{L_x^\infty}\|J\psi\|_{L_x^2}+\|xu\|_{L_x^2}\|\psi\|_{L_x^\infty}\bigr)\lesssim\epsilon_1^2t^{-2+\delta},\\
\|(\partial_m u_j)\psi_j\|_{L_x^2}&\lesssim\|\nabla u\|_{L_x^2}\|\psi\|_{L_x^\infty}\lesssim\epsilon_1^2t^{-2}.
\end{align*}
By \eqref{eq:bootcor1}, \eqref{eq:schmap6}, \eqref{eq:schmap8}, \eqref{eq:schmap9}, \eqref{eq:schmap12}, \eqref{eq:highnl2} and $\frac{\beta}{N}<\delta$,
\begin{align*}
\|A_j\partial_j\psi\|_{L_x^2}&\lesssim\|A\|_{L_x^2}\|\nabla\psi\|_{L_x^\infty}\lesssim\epsilon_1^3t^{-2+\frac{\beta}{N}}(1+\log t)\lesssim\epsilon_1^3t^{-2+\delta},\\
\|(A_3+u_jA_j)\psi\|_{L_x^2}&\lesssim\left(\|\left.A_3\right|_{u=0}\|_{L_x^2}+\|A_3-\left.A_3\right|_{u=0}+u_jA_j\|_{L_x^2}\right)\|\psi\|_{L_x^\infty}\lesssim\epsilon_1^3t^{-2},\\
\|(\partial_jA_j)\psi\|_{L_x^2}&\lesssim\|\nabla A\|_{L_x^2}\|\psi\|_{L_x^\infty}\lesssim\epsilon_1^3t^{-2},\\
\|A_jA_j\psi_m\|_{L_x^2}&+\|\operatorname{Im}(\psi_j\overline{\psi_m})\psi_j\|_{L_x^2}\lesssim\bigl(\|A\|_{L_x^\infty}^2+\|\psi\|_{L_x^\infty}^2\bigr)\|\psi\|_{L_x^2}\lesssim\epsilon_1^3t^{-2}.
\end{align*}
It follows from \eqref{eq:couplemain1} that
\begin{equation*}
\|\partial_t f(t)\|_{L_x^2}\lesssim\epsilon_1^2t^{-2+\delta}.
\end{equation*}
Combining this estimate with \eqref{eq:energyest1} and the second moment bound in Proposition~\ref{prop:profile}, we obtain for $1\leq\tau\leq t\leq\min\{2\tau,T\}$
\begin{align*}
\|f(t)-f(\tau)\|_{L_x^2}&\lesssim\epsilon_1^2\int_\tau^t r^{-2+\delta}\,\mathrm{d}r\lesssim\epsilon_1^2\tau^{-1+\delta},\\
\|f(t)-f(\tau)\|_{H^N}&\lesssim\|\psi(t)\|_{H^N}+\|\psi(\tau)\|_{H^N}\lesssim\epsilon_1^2,\\
\|\langle x\rangle^2(f(t)-f(\tau))\|_{L_x^2}&\lesssim\|f(t)-f(\tau)\|_{L_x^2}+\|x^2f(t)\|_{L_x^2}+\|x^2f(\tau)\|_{L_x^2}\\
&\lesssim\epsilon_1^2\tau^\beta.
\end{align*}

We use the interpolation inequality
\begin{equation}\label{eq:prohigh2}
\|h\|_{L_x^1}+\|xh\|_{L_x^2}\lesssim\|h\|_{L_x^2}^{\frac{1}{2}}\|x^2h\|_{L_x^2}^{\frac{1}{2}}.
\end{equation}
For $k>0$, differentiating the cutoff and applying Plancherel identity give
\begin{equation*}
\|x^2P_kh\|_{L_x^2}\lesssim\|\langle x\rangle^2h\|_{L_x^2},\qquad \|P_kh\|_{L_x^2}\lesssim\min\{\|h\|_{L_x^2},2^{-Nk}\|h\|_{H^N}\}.
\end{equation*}
By \eqref{eq:prohigh2},
\begin{align*}
2^{3k}\bigl(\|P_kh\|_{L_x^1}+\|xP_kh\|_{L_x^2}\bigr)&\lesssim 2^{3k}\|P_kh\|_{L_x^2}^{\frac{1}{2}}\|\langle x\rangle^2h\|_{L_x^2}^{\frac{1}{2}}\\
&\lesssim 2^{(3-\frac{3N}{8})k}\|h\|_{L_x^2}^{\frac{1}{8}}\|h\|_{H^N}^{\frac{3}{8}}\|\langle x\rangle^2h\|_{L_x^2}^{\frac{1}{2}}.
\end{align*}
The same bound holds for $P_{\leq0}$ without the frequency factor. Since $3-\frac{3N}{8}<0$ for $N\geq9$, Bernstein inequality and summation in $k$ give
\begin{equation}\label{eq:prohigh3}
\|h\|_{W^{3,1}}+\|xh\|_{H^3}\lesssim\|h\|_{L_x^2}^{\frac{1}{8}}\|h\|_{H^N}^{\frac{3}{8}}\|\langle x\rangle^2h\|_{L_x^2}^{\frac{1}{2}}.
\end{equation}
Applying \eqref{eq:prohigh3} to $f(t)-f(\tau)$, we obtain
\begin{equation*}
\|f(t)-f(\tau)\|_{W^{3,1}}+\|x(f(t)-f(\tau))\|_{H^3}\lesssim\epsilon_1^2\tau^{-\frac{1}{8}+\frac{\delta}{8}+\frac{\beta}{2}}.
\end{equation*}
For $t\leq1$, \eqref{eq:prohigh3}, \eqref{eq:profileshort} and \eqref{eq:energyest1} give $\|f(t)\|_{W^{3,1}}+\|xf(t)\|_{H^3}\lesssim\epsilon_1^2$. For $1\leq t\leq T$, we decompose $[1,t]$ dyadically and sum the corresponding increments of $f$. Since $\frac{\delta}{8}+\frac{\beta}{2}<\frac{1}{8}$ by \eqref{eq:parameter}, we obtain
\begin{align*}
\|f(t)\|_{W^{3,1}}+\|xf(t)\|_{H^3}&\lesssim\|f(1)\|_{W^{3,1}}+\|xf(1)\|_{H^3}+\epsilon_1^2\sum_{k\geq0}2^{(-\frac{1}{8}+\frac{\delta}{8}+\frac{\beta}{2})k}\\
&\lesssim\epsilon_1^2.
\end{align*}
By unitarity and the dispersive estimate for $t\geq1$,
\begin{equation*}
\|J\psi(t)\|_{H^3}=\|xf(t)\|_{H^3},\qquad t\|\psi(t)\|_{W^{3,\infty}}\lesssim\|f(t)\|_{W^{3,1}}.
\end{equation*}
Together with \eqref{eq:energyest1} and Sobolev embedding for $t\leq1$, this proves \eqref{eq:prohigh1}.
\end{proof}

\section{Decay and weighted estimates for the fluid}\label{sec:fluid}

\begin{proposition}\label{prop:uznorm}
Under \eqref{eq:initsmall} and \eqref{eq:bootstrapass}, for every $0\leq t\leq T$ one has
\begin{equation}\label{eq:uestimate}
\langle t\rangle^{\frac{1}{2}}\|u(t)\|_{H^N}+\|u(t)\|_{Z_u}\lesssim\epsilon_1^2.
\end{equation}
\end{proposition}

This section is devoted to the proof of Proposition~\ref{prop:uznorm}.

\subsection{Local estimates for the velocity}\label{sec:ulocal}

For $t\in[0,T]$ with $t\leq2$, let $F=u\otimes u$ or $F=\operatorname{Re}(\psi\otimes\overline\psi)$. By \eqref{eq:Zu}, \eqref{eq:bootstrapass} and \eqref{eq:bootcor2} with $k=2$, using $x\psi=J\psi-2it\nabla\psi$, we have $\|xu\|_{H^2}+\|x\psi\|_{H^2}\lesssim\epsilon_1$. Placing $x$ on the undifferentiated factor of each product in $\nabla\cdot F$ yields
\begin{align*}
&\|F\|_{L_x^1}+\|F\|_{H^3}+\|x\nabla\cdot F\|_{H^2}\\
&\quad\lesssim(\|u\|_{H^3}+\|\psi\|_{H^3})(\|u\|_{H^3}+\|\psi\|_{H^3}+\|xu\|_{H^2}+\|x\psi\|_{H^2})\lesssim\epsilon_1^2.
\end{align*}

By \eqref{eq:leraypro}, the symbol of $e^{s\Delta}\mathbb P_{ij}\partial_l$ is
\begin{equation*}
e^{-s|\xi|^2}\left(\delta_{ij}-\frac{\xi_i\xi_j}{|\xi|^2}\right)i\xi_l=\delta_{ij}(i\xi_l)e^{-s|\xi|^2}+(i\xi_i)(i\xi_j)(i\xi_l)\int_s^\infty e^{-r|\xi|^2}\,\mathrm{d}r,\qquad \xi\neq0.
\end{equation*}
Thus, in physical space,
\begin{equation*}
e^{s\Delta}\mathbb P_{ij}\partial_l F_{jl}=\delta_{ij}\partial_l e^{s\Delta}F_{jl}+\int_s^\infty\partial_i\partial_j\partial_l e^{r\Delta}F_{jl}\,\mathrm{d}r.
\end{equation*}
By \eqref{eq:heatdec},
\begin{align*}
\|e^{s\Delta}\mathbb P\nabla\cdot F\|_{L_x^1}&\lesssim\|\nabla e^{s\Delta}F\|_{L_x^1}+\int_s^\infty\|\nabla^3e^{r\Delta}F\|_{L_x^1}\,\mathrm{d}r\\
&\lesssim\left(s^{-\frac{1}{2}}+\int_s^\infty r^{-\frac{3}{2}}\,\mathrm{d}r\right)\|F\|_{L_x^1}\lesssim s^{-\frac{1}{2}}\|F\|_{L_x^1}.
\end{align*}
Using $[x_l,e^{s\Delta}]=-2s\partial_l e^{s\Delta}$, we write $x_l e^{s\Delta}\mathbb P\nabla\cdot F=e^{s\Delta}\mathbb P(x_l\nabla\cdot F)+e^{s\Delta}[x_l,\mathbb P]\nabla\cdot F-2s\partial_l e^{s\Delta}\mathbb P\nabla\cdot F$. Since \eqref{eq:leraypro} gives $|\xi|\,|\nabla_\xi\mathbb P(\xi)|\lesssim1$, Plancherel identity and \eqref{eq:heatdec} yield, for $0<s\leq2$,
\begin{equation*}
\|xe^{s\Delta}\mathbb P\nabla\cdot F\|_{H^3}\lesssim\|e^{s\Delta}\mathbb P(x\nabla\cdot F)\|_{H^3}+\|F\|_{H^3}\lesssim(1+s^{-\frac{1}{2}})\|x\nabla\cdot F\|_{H^2}+\|F\|_{H^3}.
\end{equation*}
Applying these bounds to the Duhamel formula for \eqref{eq:couplemain2} from $t=0$, and using \eqref{eq:bsinit} and \eqref{eq:energyest1}, we obtain
\begin{equation}\label{eq:ulocal1}
\|u(t)\|_{L_x^1}+\|u(t)\|_{H^N}+\|xu(t)\|_{H^3}\lesssim\epsilon_1^2\left(1+\int_0^t\bigl(1+(t-\tau)^{-\frac{1}{2}}\bigr)\,\mathrm{d}\tau\right)\lesssim\epsilon_1^2.
\end{equation}
Since $\langle t\rangle\lesssim1$, the estimates in the proof of Proposition~\ref{prop:bsinit} and \eqref{eq:ulocal1} give
\begin{equation}\label{eq:ulocal2}
\langle t\rangle^{\frac{1}{2}}\|u(t)\|_{H^N}+\|u(t)\|_{Z_u}\lesssim\|u(t)\|_{L_x^1}+\|u(t)\|_{H^N}+\|xu(t)\|_{H^3}\lesssim\epsilon_1^2.
\end{equation}
It therefore suffices to prove \eqref{eq:uestimate} for $2\leq t\leq T$. For $1\leq t\leq T$, Duhamel formula for \eqref{eq:couplemain2} gives
\begin{equation}\label{eq:uduh1}
u(t)=e^{(t-1)\Delta}u(1)-\int_1^t e^{(t-\tau)\Delta}\mathbb P\nabla\cdot\bigl(u\otimes u+\operatorname{Re}(\psi\otimes\overline\psi)\bigr)(\tau)\,\mathrm{d}\tau.
\end{equation}

\subsection{The projected stress and its spatial derivatives}\label{sec:stress}

In this subsection we establish two a priori estimates for the fluid Duhamel formula. Using the curvature identity, we introduce the corrected velocity $u+\mathbb PA$ and carry out a calculation of normal form type to obtain a uniform $L_\xi^\infty$ bound for $\widehat u(t)$, which yields a Gaussian bound for the free evolution $e^{\frac{t}{2}\Delta}u(\frac{t}{2})$ from the right endpoint of the interval $1\leq\tau\leq\frac{t}{2}$. For $\frac{t}{2}\leq\tau\leq t$, we use the vector field $J$ to exploit the cancellation in nonlinearities of the form $\nabla(\psi_j\overline{\psi_k})$ and gain an additional factor of $\tau^{-1}$.

At $s=0$, the compatibility identity $D_j\psi_m=D_m\psi_j$ gives
\begin{equation*}
\partial_j\operatorname{Re}(\psi_j\overline{\psi_m})=\operatorname{Re}\bigl((D_j\psi_j)\overline{\psi_m}\bigr)+\operatorname{Re}\bigl(\psi_j\overline{D_m\psi_j}\bigr)=\operatorname{Re}\bigl((D_j\psi_j)\overline{\psi_m}\bigr)+\frac{1}{2}\partial_m|\psi|^2.
\end{equation*}
By the curvature identity and \eqref{eq:cal3},
\begin{equation*}
\partial_tA_m-\partial_mA_3=\operatorname{Im}(\psi_3\overline{\psi_m})=\operatorname{Re}\bigl((D_j\psi_j)\overline{\psi_m}\bigr)-u_j\operatorname{Im}(\psi_j\overline{\psi_m}).
\end{equation*}
Combining these identities and applying $\mathbb P$ to remove $\nabla(\frac{1}{2}|\psi|^2-A_3)$, we obtain
\begin{equation}\label{eq:velcor1}
\mathbb P\partial_j\operatorname{Re}(\psi_j\overline\psi)=\partial_t\mathbb PA+\mathbb P\bigl(u_j\operatorname{Im}(\psi_j\overline\psi)\bigr).
\end{equation}

To absorb $\partial_t\mathbb PA$ into the time derivative of the velocity, we introduce $u+\mathbb PA$, where the correction $\mathbb PA$ is of quadratic order by \eqref{eq:cal2}. Combining \eqref{eq:velcor1} with \eqref{eq:couplemain2}, we obtain
\begin{equation}\label{eq:velcor2}
(\partial_t-\Delta)(u+\mathbb PA)=-\mathbb P\nabla\cdot(u\otimes u)-\Delta\mathbb PA-\mathbb P\bigl(u_j\operatorname{Im}(\psi_j\overline\psi)\bigr).
\end{equation}

This correction replaces the quadratic stress $-\mathbb P\partial_j\operatorname{Re}(\psi_j\overline\psi)$ by $-\Delta\mathbb PA$ up to the cubic term in \eqref{eq:velcor2}. The multiplier $|\xi|^2\mathbb P(\xi)$ gains one power of the output frequency over the divergence in the original stress. Indeed, the estimate $\|\widehat A(0,t)\|_{L_\xi^\infty}\lesssim\epsilon_1^2$ in \eqref{eq:schmap5} controls the quadratic correction. With this low frequency gain, the factor $|\xi|^2$ compensates for the time integration of the heat multiplier in Duhamel formula, giving a bound uniform in $t$ and $\xi$.

\begin{lemma}\label{lem:velcor}
Under the assumptions of Proposition~\ref{prop:uznorm}, for $0\leq t\leq T$ one has
\begin{equation}\label{eq:hatu}
\|\widehat u(t)\|_{L_\xi^\infty}\lesssim\epsilon_1^2.
\end{equation}
\end{lemma}
\begin{proof}
For $0\leq t\leq1$, \eqref{eq:ulocal1} gives $\|\widehat u(t)\|_{L_\xi^\infty}\lesssim\|u(t)\|_{L_x^1}\lesssim\epsilon_1^2$. For $1\leq t\leq T$, applying Duhamel formula to \eqref{eq:velcor2} gives
\begin{align*}
(u+\mathbb PA)(t)&=e^{(t-1)\Delta}(u+\mathbb PA)(1)-\int_1^t e^{(t-\tau)\Delta}\Delta\mathbb PA(\tau)\,\mathrm{d}\tau\\
&\quad-\int_1^t e^{(t-\tau)\Delta}\mathbb P\bigl(\nabla\cdot(u\otimes u)+u_j\operatorname{Im}(\psi_j\overline\psi)\bigr)(\tau)\,\mathrm{d}\tau.
\end{align*}
By \eqref{eq:ulocal1} and \eqref{eq:schmap5},
\begin{equation*}
\left\|\mathcal F\left[e^{(t-1)\Delta}(u+\mathbb PA)(1)\right]\right\|_{L_\xi^\infty}\lesssim\|u(1)\|_{L_x^1}+\|\widehat A(0,1)\|_{L_\xi^\infty}\lesssim\epsilon_1^2.
\end{equation*}
For the remaining quadratic term in the projected stress, \eqref{eq:schmap5} gives
\begin{align*}
\left|\mathcal F\left[\int_1^t e^{(t-\tau)\Delta}\Delta\mathbb PA(\tau)\,\mathrm{d}\tau\right](\xi)\right|&\lesssim\epsilon_1^2\int_1^t|\xi|^2e^{-(t-\tau)|\xi|^2}\,\mathrm{d}\tau\\
&=\epsilon_1^2\bigl(1-e^{-(t-1)|\xi|^2}\bigr)\leq\epsilon_1^2\min\{1,(t-1)|\xi|^2\}.
\end{align*}
By \eqref{eq:bootstrapass},
\begin{equation*}
\|u_j\operatorname{Im}(\psi_j\overline\psi)\|_{L_x^1}\lesssim\|u\|_{L_x^2}\|\psi\|_{L_x^2}\|\psi\|_{L_x^\infty}\lesssim\epsilon_1^3\tau^{-\frac{3}{2}}.
\end{equation*}
It follows that
\begin{equation*}
\left\|\mathcal F\left[\int_1^t e^{(t-\tau)\Delta}\mathbb P\bigl(u_j\operatorname{Im}(\psi_j\overline\psi)\bigr)(\tau)\,\mathrm{d}\tau\right]\right\|_{L_\xi^\infty}\lesssim\epsilon_1^3\int_1^t\tau^{-\frac{3}{2}}\,\mathrm{d}\tau\lesssim\epsilon_1^3.
\end{equation*}
For the convection term, \eqref{eq:bootstrapass} and $\tau^{-1}\leq\tau^{-\frac{1}{2}}$ for $\tau\geq1$ give
\begin{align*}
\left|\mathcal F\left[\int_1^t e^{(t-\tau)\Delta}\mathbb P\nabla\cdot(u\otimes u)(\tau)\,\mathrm{d}\tau\right](\xi)\right|&\lesssim\int_1^t|\xi|e^{-(t-\tau)|\xi|^2}\|u(\tau)\|_{L_x^2}^2\,\mathrm{d}\tau\\
&\lesssim\epsilon_1^2\int_1^t(t-\tau)^{-\frac{1}{2}}\tau^{-\frac{1}{2}}\,\mathrm{d}\tau\lesssim\epsilon_1^2.
\end{align*}
Combining these estimates with \eqref{eq:schmap5}, we obtain
\begin{equation*}
\|\widehat u(t)\|_{L_\xi^\infty}\leq\|\widehat{u+\mathbb PA}(t)\|_{L_\xi^\infty}+\|\widehat A(0,t)\|_{L_\xi^\infty}\lesssim\epsilon_1^2.
\end{equation*}
\end{proof}

Applying \eqref{eq:hatu} at $\frac{t}{2}$ for $2\leq t\leq T$ gives the following estimate, which we use repeatedly below:
\begin{equation}\label{eq:ut2hat}
\left\|e^{\frac{t}{2}|\xi|^2}\widehat{e^{\frac{t}{2}\Delta}u(\frac{t}{2})}(\xi)\right\|_{L_\xi^\infty}=\left\|\widehat u\left(\frac{t}{2}\right)\right\|_{L_\xi^\infty}\lesssim\epsilon_1^2.
\end{equation}

We next exploit the null structure of $\nabla(\psi_j\overline{\psi_k})$ to gain an additional factor of $t^{-1}$ in the estimates for the stress divergence. More precisely, expanding $J_l=x_l+2it\partial_l$ gives
\begin{equation}\label{eq:psinull1}
2it\partial_l(\psi_j\overline{\psi_k})=(J_l\psi_j)\overline{\psi_k}-\psi_j\overline{J_l\psi_k}.
\end{equation}

\begin{lemma}\label{lem:psibarpsinull}
Under the assumptions of Proposition~\ref{prop:uznorm}, for $0\leq t\leq T$ one has
\begin{align}
\|\nabla\cdot(\psi\otimes\overline\psi)\|_{H^2}&\lesssim\epsilon_1^2\langle t\rangle^{-2},\label{eq:psinull2}\\
\|x\nabla\cdot(\psi\otimes\overline\psi)\|_{H^1}&\lesssim\epsilon_1^2\langle t\rangle^{-1}.\label{eq:psinull3}
\end{align}
\end{lemma}

\begin{proof}
For $t\leq1$, both estimates follow from the product estimates in Subsection~\ref{sec:ulocal}. For $1\leq t\leq T$, \eqref{eq:psinull1} and \eqref{eq:prohigh1} give
\begin{equation*}
\|\nabla\cdot(\psi\otimes\overline\psi)\|_{H^2}\lesssim t^{-1}\|J\psi\|_{H^2}\|\psi\|_{W^{2,\infty}}\lesssim\epsilon_1^2t^{-2}.
\end{equation*}
Placing $x_i$ on the factor without $J_l$ in \eqref{eq:psinull1} and using $x_i\psi=J_i\psi-2it\partial_i\psi$, we have
\begin{align*}
2itx_i\partial_l(\psi_j\overline{\psi_k})&=(J_l\psi_j)\overline{x_i\psi_k}-(x_i\psi_j)\overline{J_l\psi_k}\\
&=(J_l\psi_j)\overline{J_i\psi_k}-(J_i\psi_j)\overline{J_l\psi_k}+2it(J_l\psi_j)\overline{\partial_i\psi_k}+2it(\partial_i\psi_j)\overline{J_l\psi_k}.
\end{align*}
Hence, by \eqref{eq:prohigh1} and Sobolev embedding, we obtain
\begin{align*}
\|x\nabla\cdot(\psi\otimes\overline\psi)\|_{H^1}&\lesssim t^{-1}\|J\psi\|_{H^2}^2+\|J\psi\|_{H^1}\|\nabla\psi\|_{W^{1,\infty}}\lesssim\epsilon_1^2t^{-1}.
\end{align*}
\end{proof}

For the convection term, we use \eqref{eq:bootcor5}, \eqref{eq:bootcor6} and \eqref{eq:bootcor7} to bound $u\otimes u$, its divergence and its weighted divergence, respectively.

By \eqref{eq:uduh1} and the semigroup property, for $2\leq t\leq T$ we have
\begin{equation}\label{eq:udul2}
u(t)=e^{\frac{t}{2}\Delta}u\left(\frac{t}{2}\right)-\int_{\frac{t}{2}}^t e^{(t-\tau)\Delta}\mathbb P\nabla\cdot\bigl(u\otimes u+\operatorname{Re}(\psi\otimes\overline\psi)\bigr)(\tau)\,\mathrm{d}\tau.
\end{equation}
We use \eqref{eq:udul2} in the next three subsections to estimate $\|u(t)\|_{H^N}$ and the unweighted terms in \eqref{eq:Zu}.

\subsection{Decay of the fluid energy norm}

Applying Plancherel identity to \eqref{eq:udul2} and using \eqref{eq:ut2hat}, \eqref{eq:bootcor4}, \eqref{eq:bootcor5} and \eqref{eq:heatdec}, we obtain
\begin{equation}\label{eq:uHN}
\begin{aligned}
\|u(t)\|_{H^N}&\lesssim\epsilon_1^2\|\langle\xi\rangle^Ne^{-ct|\xi|^2}\|_{L_\xi^2}+\epsilon_1^2\int_{\frac{t}{2}}^t(t-\tau)^{-\frac{1}{2}}(\tau^{-1}+\tau^{-\frac{3}{2}})\,\mathrm{d}\tau\\
&\lesssim\epsilon_1^2t^{-\frac{1}{2}}.
\end{aligned}
\end{equation}

\subsection{The dyadic sum and the first derivative of the velocity}

For either quadratic tensor $F$ and $k\leq0$, use \eqref{eq:psinull2} and \eqref{eq:bootcor6} on $[\frac{t}{2},t]$. Integrating the heat multiplier at each frequency gives
\begin{align*}
&\sum_{k\leq0}2^k\int_{\frac{t}{2}}^t\|P_ke^{(t-\tau)\Delta}\mathbb P\nabla\cdot F(\tau)\|_{L_x^2}\,\mathrm{d}\tau\lesssim\sum_{k\leq0}2^k\int_{\frac{t}{2}}^te^{-c(t-\tau)2^{2k}}\|P_k\nabla\cdot F(\tau)\|_{L_x^2}\,\mathrm{d}\tau\\
&\quad\lesssim\epsilon_1^2t^{-2}\sum_{k\leq0}2^k\min\{t,2^{-2k}\}\lesssim\epsilon_1^2t^{-2}\left(t\sum_{2^k\leq t^{-\frac{1}{2}}}2^k+\sum_{t^{-\frac{1}{2}}<2^k\leq1}2^{-k}\right)\\
&\quad\lesssim\epsilon_1^2t^{-\frac{3}{2}}\lesssim\epsilon_1^2t^{-1}.
\end{align*}
For $k>0$, keep the divergence on the heat kernel. By \eqref{eq:bootcor4} and \eqref{eq:bootcor5}, $\|P_kF(\tau)\|_{L_x^2}\lesssim\epsilon_1^2 2^{-8k}t^{-1}$ on the same interval. Thus
\begin{align*}
&\sum_{k>0}2^{5k}\int_{\frac{t}{2}}^t\|P_ke^{(t-\tau)\Delta}\mathbb P\nabla\cdot F(\tau)\|_{L_x^2}\,\mathrm{d}\tau\lesssim\sum_{k>0}2^{5k}\int_{\frac{t}{2}}^t2^ke^{-c(t-\tau)2^{2k}}\|P_kF(\tau)\|_{L_x^2}\,\mathrm{d}\tau\\
&\quad\lesssim\epsilon_1^2t^{-1}\sum_{k>0}2^{5k+k-8k}\int_{\frac{t}{2}}^te^{-c(t-\tau)2^{2k}}\,\mathrm{d}\tau\lesssim\epsilon_1^2t^{-1}\sum_{k>0}2^{-4k}\lesssim\epsilon_1^2t^{-1}.
\end{align*}
It remains to estimate the contribution of $e^{\frac{t}{2}\Delta}u(\frac{t}{2})$ to the dyadic sum. On $|\xi|\simeq2^k$, \eqref{eq:ut2hat} and Plancherel identity give $\|P_ke^{\frac{t}{2}\Delta}u(\frac{t}{2})\|_{L_x^2}\lesssim\epsilon_1^2 2^ke^{-ct2^{2k}}$. Splitting the low frequencies at $2^k=t^{-\frac{1}{2}}$, we obtain
\begin{align*}
&\sum_k2^{k+4k_+}\|P_ke^{\frac{t}{2}\Delta}u(\frac{t}{2})\|_{L_x^2}\lesssim\epsilon_1^2\left(\sum_{k\leq0}2^{2k}e^{-ct2^{2k}}+\sum_{k>0}2^{6k}e^{-ct2^{2k}}\right)\\
&\quad\lesssim\epsilon_1^2\left(\sum_{2^k\leq t^{-\frac{1}{2}}}2^{2k}+t^{-2}\sum_{t^{-\frac{1}{2}}<2^k\leq1}2^{-2k}+t^{-4}\sum_{k>0}2^{-2k}\right)\lesssim\epsilon_1^2t^{-1}.
\end{align*}
Summing the contributions in \eqref{eq:udul2} and applying Bernstein inequality gives
\begin{equation}\label{eq:Zubound1}
\|u(t)\|_{L_x^\infty}+\|\nabla u(t)\|_{L_x^2}\lesssim\sum_k2^{k+4k_+}\|P_ku(t)\|_{L_x^2}\lesssim\epsilon_1^2t^{-1}.
\end{equation}

\subsection{Second and third derivatives of the velocity}

For $j=2,3$, we first estimate the term $e^{\frac{t}{2}\Delta}u(\frac{t}{2})$ in \eqref{eq:udul2}. By \eqref{eq:ut2hat}, Plancherel identity and Fourier inversion give
\begin{align*}
&\left\|\nabla^je^{\frac{t}{2}\Delta}u\left(\frac{t}{2}\right)\right\|_{L_x^2}+\left\|\nabla^{j-1}e^{\frac{t}{2}\Delta}u\left(\frac{t}{2}\right)\right\|_{L_x^\infty}\\
&\quad\lesssim\epsilon_1^2\bigl(\||\xi|^je^{-ct|\xi|^2}\|_{L_\xi^2}+\||\xi|^{j-1}e^{-ct|\xi|^2}\|_{L_\xi^1}\bigr)\lesssim\epsilon_1^2t^{-\frac{j+1}{2}}.
\end{align*}

For the Duhamel integral, \eqref{eq:heatdec}, Plancherel identity and Fourier inversion give, for $s>0$ and $0\leq l\leq j-1$,
\begin{align*}
&\|\nabla^je^{s\Delta}\mathbb Pg\|_{L_x^2}+\|\nabla^{j-1}e^{s\Delta}\mathbb Pg\|_{L_x^\infty}\\
&\quad\lesssim\bigl(\||\xi|^{j-l}e^{-s|\xi|^2}\|_{L_\xi^\infty}+\||\xi|^{j-1-l}e^{-s|\xi|^2}\|_{L_\xi^2}\bigr)\|\nabla^lg\|_{L_x^2}\lesssim s^{-\frac{j-l}{2}}\|\nabla^lg\|_{L_x^2}.
\end{align*}
We apply this estimate with $s=t-\tau$ and $g=\nabla\cdot F(\tau)$ for either quadratic tensor $F$. Taking $l=0$ on $[\frac{t}{2},t-1]$ and $l=j-1$ on $[t-1,t]$, we obtain from \eqref{eq:udul2}, \eqref{eq:psinull2} and \eqref{eq:bootcor6}
\begin{align*}
&\|\nabla^ju(t)\|_{L_x^2}+\|\nabla^{j-1}u(t)\|_{L_x^\infty}\\
&\quad\lesssim\epsilon_1^2t^{-\frac{j+1}{2}}+\epsilon_1^2t^{-2}\left(\int_1^{\frac{t}{2}}s^{-\frac{j}{2}}\,\mathrm{d}s+\int_0^1s^{-\frac{1}{2}}\,\mathrm{d}s\right).
\end{align*}
For $j=2$, we have
\begin{equation}\label{eq:Zubound2}
\|\nabla^2u(t)\|_{L_x^2}+\|\nabla u(t)\|_{L_x^\infty}\lesssim\epsilon_1^2t^{-\frac{3}{2}}+\epsilon_1^2t^{-2}(1+\log t)\lesssim\epsilon_1^2t^{-\frac{3}{2}}.
\end{equation}
For $j=3$, both integrals are uniformly bounded. Hence
\begin{equation}\label{eq:Zubound3}
\|\nabla^3u(t)\|_{L_x^2}+\|\nabla^2u(t)\|_{L_x^\infty}\lesssim\epsilon_1^2t^{-2}.
\end{equation}

\subsection{One spatial weight on the velocity}

For $2\leq t\leq T$, we use \eqref{eq:uduh1} with initial time $1$. Since $[x_l,\partial_m]=-\delta_{lm}$ and $[x_l,e^{s\Delta}]=-2s\partial_le^{s\Delta}$, for either quadratic tensor $F$ and $j=0,1,2$ we have
\begin{equation}\label{eq:Zubound4}
\begin{aligned}
x_l\nabla^je^{s\Delta}\mathbb P\nabla\cdot F={}&\nabla^je^{s\Delta}\mathbb P(x_l\nabla\cdot F)+[x_l,\nabla^j]e^{s\Delta}\mathbb P\nabla\cdot F\\
&+\nabla^je^{s\Delta}[x_l,\mathbb P]\nabla\cdot F-2s\nabla^j\partial_le^{s\Delta}\mathbb P\nabla\cdot F.
\end{aligned}
\end{equation}

For the free term, we use the heat and derivative commutators in \eqref{eq:Zubound4}. For $s>0$ and $(j,p)=(0,2),(1,2),(2,2),(1,\infty)$, \eqref{eq:heatdec} and Fourier inversion give
\begin{equation}\label{eq:Zubound5}
\begin{aligned}
\|x\nabla^je^{s\Delta}g\|_{L_x^p}&\lesssim\|\nabla^je^{s\Delta}(xg)\|_{L_x^p}+\|[x,\nabla^j]e^{s\Delta}g\|_{L_x^p}+s\|\nabla^{j+1}e^{s\Delta}g\|_{L_x^p}\\
&\lesssim s^{-\frac{j+1}{2}+\frac{1}{p}}\bigl(\|xg\|_{L_x^2}+\|g\|_{L_x^1}\bigr).
\end{aligned}
\end{equation}
With $g=u(1)$ and $s=t-1\simeq t$, \eqref{eq:Zubound5} and \eqref{eq:ulocal1} give $\|x\nabla^je^{(t-1)\Delta}u(1)\|_{L_x^p}\lesssim\epsilon_1^2t^{-\frac{j+1}{2}+\frac{1}{p}}$.

For the Duhamel term, set $s=t-\tau$. The symbol of $[x_l,\mathbb P]\partial_m$ is $-\xi_m\partial_{\xi_l}\mathbb P(\xi)$, which is bounded by \eqref{eq:leraypro}. Using $(1+s|\xi|^2)e^{-s|\xi|^2}\lesssim e^{-\frac{s}{2}|\xi|^2}$ in \eqref{eq:Zubound4}, we obtain
\begin{equation}\label{eq:Zubound6}
\bigl|\mathcal F(x_l\nabla^je^{s\Delta}\mathbb P\nabla\cdot F)(\xi)\bigr|\lesssim|\xi|^je^{-\frac{s}{2}|\xi|^2}\bigl(|\widehat{x_l\nabla\cdot F}(\xi)|+|\widehat F(\xi)|\bigr).
\end{equation}
By \eqref{eq:bootcor5}, \eqref{eq:bootcor7}, \eqref{eq:bootcor4} and \eqref{eq:psinull3}, for $0\leq\tau\leq T$ we have
\begin{equation}\label{eq:Zubound7}
\|x\nabla\cdot F(\tau)\|_{H^1}+\|F(\tau)\|_{H^1}\lesssim
\begin{cases}
\epsilon_1^2\langle\tau\rangle^{-\frac{3}{2}+\delta},&F=u\otimes u,\\
\epsilon_1^2\langle\tau\rangle^{-1},&F=\operatorname{Re}(\psi\otimes\overline\psi).
\end{cases}
\end{equation}

By \eqref{eq:Zubound6} and the Plancherel identity,
\begin{equation}\label{eq:Zubound8}
\|x\nabla^je^{s\Delta}\mathbb P\nabla\cdot F\|_{L_x^2}\lesssim s^{-\frac{j}{2}}\bigl(\|x\nabla\cdot F\|_{L_x^2}+\|F\|_{L_x^2}\bigr),\qquad j=0,1,2.
\end{equation}
For $j=0,1$, we split the integral in \eqref{eq:uduh1} at $\tau=\frac{t}{2}$. Since $\delta<\frac{1}{2}$, \eqref{eq:Zubound7} and \eqref{eq:Zubound8} give
\begin{equation}\label{eq:Zubound9}
\begin{aligned}
\|x\nabla^ju(t)\|_{L_x^2}&\lesssim\epsilon_1^2t^{-\frac{j}{2}}+\epsilon_1^2t^{-\frac{j}{2}}\int_1^{\frac{t}{2}}\tau^{-1}\,\mathrm{d}\tau+\epsilon_1^2t^{-1}\int_0^{\frac{t}{2}}s^{-\frac{j}{2}}\,\mathrm{d}s\\
&\lesssim\epsilon_1^2t^{-\frac{j}{2}}\log(2+t).
\end{aligned}
\end{equation}

Applying the Plancherel identity for $j=2$ and Fourier inversion followed by the Cauchy-Schwarz inequality for $j=1$ in \eqref{eq:Zubound6}, we obtain for $l=0,1$
\begin{equation}\label{eq:Zubound10}
\begin{aligned}
&\|x\nabla^2e^{s\Delta}\mathbb P\nabla\cdot F\|_{L_x^2}+\|x\nabla e^{s\Delta}\mathbb P\nabla\cdot F\|_{L_x^\infty}\\
&\quad\lesssim\bigl(\||\xi|^{2-l}e^{-\frac{s}{2}|\xi|^2}\|_{L_\xi^\infty}+\||\xi|^{1-l}e^{-\frac{s}{2}|\xi|^2}\|_{L_\xi^2}\bigr)\bigl(\|x\nabla\cdot F\|_{H^l}+\|F\|_{H^l}\bigr)\\
&\quad\lesssim s^{-1+\frac{l}{2}}\bigl(\|x\nabla\cdot F\|_{H^l}+\|F\|_{H^l}\bigr).
\end{aligned}
\end{equation}
Taking $l=0$ on $[1,t-1]$ and $l=1$ on $[t-1,t]$ in \eqref{eq:Zubound10}, we obtain from \eqref{eq:uduh1} and \eqref{eq:Zubound7}
\begin{equation}\label{eq:Zubound11}
\begin{aligned}
&\|x\nabla^2u(t)\|_{L_x^2}+\|x\nabla u(t)\|_{L_x^\infty}\\
&\quad\lesssim\epsilon_1^2t^{-1}+\epsilon_1^2\int_1^{t-1}(t-\tau)^{-1}\tau^{-1}\,\mathrm{d}\tau+\epsilon_1^2t^{-1}\int_0^1s^{-\frac{1}{2}}\,\mathrm{d}s\\
&\quad\lesssim\epsilon_1^2t^{-1}\log(2+t).
\end{aligned}
\end{equation}

\begin{proof}[Proof of Proposition~\ref{prop:uznorm}]
For $t\leq2$, the estimates follow from \eqref{eq:ulocal2}. For $2\leq t\leq T$, \eqref{eq:uHN} gives $\langle t\rangle^{\frac{1}{2}}\|u(t)\|_{H^N}\lesssim\epsilon_1^2$. Substituting \eqref{eq:Zubound1}, \eqref{eq:Zubound2}, \eqref{eq:Zubound3}, \eqref{eq:Zubound9} and \eqref{eq:Zubound11} into \eqref{eq:Zu} gives $\|u(t)\|_{Z_u}\lesssim\epsilon_1^2$. This proves \eqref{eq:uestimate}.
\end{proof}

\section{Proofs of the main results}\label{sec:proof}

\subsection{Global existence and the caloric frame}

We first recall a local result from \cite{H}.
\begin{proposition}[Local existence and uniqueness, {\cite{H}}]\label{prop:locexi}
Let $k\geq3$ be an integer. Suppose that $\nabla\cdot u_0=0$, $|\phi_0|=1$, and $(u_0,\phi_0-Q)\in H^k\times H^{k+1}$. There exists $T>0$, depending only on $\|u_0\|_{H^3}$ and $\|\phi_0-Q\|_{H^4}$, such that \eqref{eq:system} admits a unique solution on $[0,T]$ with $(u,\phi-Q)\in C([0,T];H^k\times H^{k+1})$ and
\[
\sup_{0\leq t\leq T}\bigl(\|u(t)\|_{H^k}+\|\phi(t)-Q\|_{H^{k+1}}\bigr)+\|\nabla u\|_{L^2(0,T;H^k)}\leq C\bigl(k,\|u_0\|_{H^k},\|\phi_0-Q\|_{H^{k+1}}\bigr).
\]
\end{proposition}

Let $[0,T_{\max})$ be the maximal interval of existence of the solution given by Proposition~\ref{prop:locexi} with $k=N$. By \eqref{eq:energy}, $\|\nabla\phi(t)\|_{L_x^2}^2\leq\|u_0\|_{L_x^2}^2+\|\nabla\phi_0\|_{L_x^2}^2\lesssim\epsilon_0^2$, so the caloric frame is defined for every $t<T_{\max}$. Fix $T<T_{\max}$. Then $xf,x^2f\in C([0,T];L_x^2)$ and $xu\in C([0,T];H^3)$. Indeed, using the local Sobolev bounds in the weighted energy estimate of Proposition~\ref{prop:profile} and commuting $x_l$ with \eqref{eq:couplemain2}, we obtain
\begin{align*}
\left|\frac{\mathrm{d}}{\mathrm{d}t}\|\langle x\rangle^2\psi\|_{L_x^2}\right|&\lesssim\|\langle x\rangle\nabla\psi\|_{L_x^2}+\|\langle x\rangle^2\psi\|_{L_x^2}\lesssim1+\|\langle x\rangle^2\psi\|_{L_x^2},\\
\frac{\mathrm{d}}{\mathrm{d}t}\|xu\|_{H^3}^2+\|\nabla(xu)\|_{H^3}^2&\lesssim1+\|xu\|_{H^3}^2+\|x\psi\|_{H^3}^2.
\end{align*}
The claim follows from \eqref{eq:bsinit}, \eqref{eq:prohigh3} and Gronwall inequality, using $J=x+2it\nabla$. Proposition~\ref{prop:bsinit} gives \eqref{eq:bootstrapass} at $t=0$. By continuity and the estimates in the proof of Proposition~\ref{prop:bootstrapimp}, the left hand side of \eqref{eq:bootstrapass} is bounded by $C\epsilon_1^2$ for every $t<T_{\max}$. Throughout the rest of this section, we use the resulting estimates with $C\epsilon_0$ in place of $\epsilon_1$.

Since $\nabla\cdot u=0$ and $Q\cdot(\phi\times\Delta\phi)=\partial_j[Q\cdot((\phi-Q)\times\partial_j\phi)]$, integration by parts in \eqref{eq:system} gives $\|\phi(t)-Q\|_{L_x^2}=\|\phi_0-Q\|_{L_x^2}$. By $\partial_j\phi=v\operatorname{Re}\psi_j+w\operatorname{Im}\psi_j$, \eqref{eq:energyest1}, \eqref{eq:prohigh1} and \cite[Proposition~4.2, (4.4) and (4.9)]{BIKT},
\begin{align*}
\|\phi-Q\|_{H^{N+1}}&\lesssim\|\phi_0-Q\|_{L_x^2}+\|\psi\|_{H^N}+\|\psi\|_{L_x^\infty}\bigl(\|v-v_\infty\|_{\dot H^N}+\|w-w_\infty\|_{\dot H^N}\bigr)\\
&\lesssim\epsilon_0+C_N\epsilon_0\|\phi-Q\|_{H^{N+1}}.
\end{align*}
Taking $\epsilon_0$ sufficiently small and using the bootstrap bound for $u$ in \eqref{eq:uestimate}, we obtain
\[
\sup_{0\leq t<T_{\max}}\bigl(\|u(t)\|_{H^N}+\|\phi(t)-Q\|_{H^{N+1}}\bigr)\lesssim\epsilon_0.
\]
The uniform $H^3\times H^4$ bound and Proposition~\ref{prop:locexi} imply that $T_{\max}=\infty$, proving global well-posedness.

By \eqref{eq:Zu}, \eqref{eq:uestimate} and Bernstein inequality, we obtain \eqref{eq:main1}. Since $|\nabla\phi|=|\psi|$, \eqref{eq:prohigh1} gives the first estimate in \eqref{eq:main2}. Integrating in heat time and using $A_0=0$, $\psi_0=D_j\psi_j$, \eqref{eq:schmap2}, \eqref{eq:schmap4} and \eqref{eq:schmap6}, we obtain
\begin{equation}\label{eq:mainproof1}
\begin{aligned}
&\|\widetilde\phi(s,t)-Q\|_{L_x^\infty}+\|v(s,t)-v_\infty\|_{L_x^\infty}+\|w(s,t)-w_\infty\|_{L_x^\infty}\\
&\quad\lesssim\int_s^\infty\|\psi_0(r,t)\|_{L_x^\infty}\,\mathrm{d}r\\
&\quad\lesssim\epsilon_0(\langle t\rangle+s)^{-\frac{1}{2}}+\epsilon_0^3\int_s^\infty(\langle t\rangle+r)^{-\frac{5}{2}}\,\mathrm{d}r\lesssim\epsilon_0(\langle t\rangle+s)^{-\frac{1}{2}}.
\end{aligned}
\end{equation}

\subsection{Decay of the stereographic coordinate}

At $s=0$, \eqref{eq:mainproof1} gives $1+Q\cdot\phi\geq1$. By \cite[(9.5), (9.8), (9.12)-(9.16)]{LSZ},
\begin{equation}\label{eq:mainproof2}
z=\frac{(v_\infty+iw_\infty)\cdot(\phi-Q)}{1+Q\cdot\phi},\qquad \partial_jz=\frac{(v_\infty+iw_\infty-zQ)\cdot v}{1+Q\cdot\phi}\,\psi_j.
\end{equation}
Differentiating the stereographic coordinate in \eqref{eq:mainproof2} with respect to $t$ and using $\psi_3=iD_j\psi_j-u_j\psi_j$, we obtain
\begin{equation*}
\partial_t z=\frac{(v_\infty+iw_\infty-zQ)\cdot v}{1+Q\cdot\phi}(iD_j\psi_j-u_j\psi_j)=i\frac{(v_\infty+iw_\infty-zQ)\cdot v}{1+Q\cdot\phi}D_j\psi_j-u_j\partial_jz,
\end{equation*}
where the second equality follows from the formula for $\partial_jz$ in \eqref{eq:mainproof2}. Combining this identity with the spatial calculation in \cite[(9.14)-(9.16)]{LSZ} gives
\begin{equation}\label{eq:mainproof3}
(i\partial_t+\Delta)z=\frac{2\bar z}{1+|z|^2}\sum_j(\partial_jz)^2-iu_j\partial_jz.
\end{equation}
By \eqref{eq:main0}, \eqref{eq:mainproof1}, \eqref{eq:initsmall}, \eqref{eq:bsinit}, \eqref{eq:prohigh1} and $|\nabla z|=\frac{1+|z|^2}{2}|\psi|$, we have
\[
\|z\|_{H^{N+1}}+\langle t\rangle^{\frac{1}{2}}\|z\|_{L_x^\infty}+\langle t\rangle\|\nabla z\|_{L_x^\infty}+\|\langle x\rangle^2z(0)\|_{H^1}\lesssim\epsilon_0.
\]

The coefficient of $\psi_j$ in \eqref{eq:mainproof2} is uniformly bounded in $W^{2,\infty}$ by the map and frame estimates. Thus \eqref{eq:prohigh1} gives
\begin{equation*}
\|\nabla z\|_{W^{2,\infty}}\lesssim\|\psi\|_{W^{2,\infty}}\lesssim\epsilon_0\langle t\rangle^{-1}.
\end{equation*}
By \cite[(9.14)]{LSZ}, we have
\begin{equation*}
\partial_l\left(\frac{(v_\infty+iw_\infty-zQ)\cdot v}{1+Q\cdot\phi}\right)=\left(iA_l+\frac{2\bar z\partial_lz}{1+|z|^2}\right)\frac{(v_\infty+iw_\infty-zQ)\cdot v}{1+Q\cdot\phi}.
\end{equation*}
By \eqref{eq:schmap6}, \eqref{eq:schmap8} and \eqref{eq:schmap9},
\begin{align*}
&\|A\|_{L_x^\infty}+\|z\nabla z\|_{L_x^\infty}\lesssim\epsilon_0^2\langle t\rangle^{-\frac{3}{2}},\qquad \|A\|_{L_x^2}\lesssim\epsilon_0^2\langle t\rangle^{-1}(1+\log\langle t\rangle),\\
&\|\nabla A\|_{H^1}+\|z\nabla z\|_{H^2}\lesssim\epsilon_0^2\langle t\rangle^{-1}+\|z\|_{H^2}\|\nabla z\|_{W^{2,\infty}}\lesssim\epsilon_0^2\langle t\rangle^{-1}.
\end{align*}
Applying $J_l(ab)=aJ_lb+2it(\partial_la)b$ in \eqref{eq:mainproof2} and using \eqref{eq:prohigh1}, we obtain
\begin{equation*}
\|J\nabla z\|_{H^2}\lesssim\|J\psi\|_{H^2}+t\epsilon_0^2\|\psi\|_{W^{2,\infty}}\lesssim\epsilon_0.
\end{equation*}
Applying the same identity twice and using \eqref{eq:Zpsi} gives
\begin{equation}\label{eq:mainproof4}
\begin{aligned}
\|J^2\nabla z\|_{L_x^2}&\lesssim\|J^2\psi\|_{L_x^2}+\epsilon_0^2t\langle t\rangle^{-\frac{3}{2}}\|J\psi\|_{L_x^2}+\epsilon_0^2t^2\langle t\rangle^{-1}\|\psi\|_{L_x^\infty}\\
&\lesssim\epsilon_0\langle t\rangle^\beta.
\end{aligned}
\end{equation}

Using $J_jh=2it e^{i\frac{|x|^2}{4t}}\partial_j(e^{-i\frac{|x|^2}{4t}}h)$, the product and chain rules, and Gagliardo-Nirenberg inequality, we obtain from \eqref{eq:mainproof3}, \eqref{eq:mainproof4} and \eqref{eq:main1}
\begin{gather*}
\|J^2(u_j\partial_jz)\|_{L_x^2}\lesssim\|u\|_{L_x^\infty}\|J^2\nabla z\|_{L_x^2}+t^2\|\nabla^2u\|_{L_x^2}\|\nabla z\|_{L_x^\infty}\lesssim\epsilon_0^2\langle t\rangle^{-\frac{1}{2}},\\
\begin{aligned}
\left\|J^2\left(\frac{2\bar z}{1+|z|^2}\sum_j(\partial_jz)^2\right)\right\|_{L_x^2}&\lesssim\|\nabla z\|_{L_x^\infty}^2\|J^2z\|_{L_x^2}+\|z\|_{L_x^\infty}\|\nabla z\|_{L_x^\infty}\|J^2\nabla z\|_{L_x^2}\\
&\lesssim\epsilon_0^2\langle t\rangle^{-2}\|J^2z\|_{L_x^2}+\epsilon_0^3\langle t\rangle^{-\frac{3}{2}+\beta}.
\end{aligned}
\end{gather*}
Since $J$ commutes with $i\partial_t+\Delta$, the $L_x^2$ energy estimate and Gronwall inequality give
\begin{align*}
\frac{\mathrm{d}}{\mathrm{d}t}\|J^2z(t)\|_{L_x^2}&\lesssim\epsilon_0^2\langle t\rangle^{-\frac{1}{2}}+\epsilon_0^2\langle t\rangle^{-2}\|J^2z(t)\|_{L_x^2},\\
\|J^2z(t)\|_{L_x^2}&\lesssim\|x^2z(0)\|_{L_x^2}+\epsilon_0^2\langle t\rangle^{\frac{1}{2}}\lesssim\epsilon_0\langle t\rangle^{\frac{1}{2}}.
\end{align*}
Substituting this bound into the two nonlinear estimates gives $\|J^2(i\partial_t+\Delta)z\|_{L_x^2}\lesssim\epsilon_0^2\langle t\rangle^{-\frac{1}{2}}$. Applying \eqref{eq:prohigh2} to $e^{-it\Delta}z(t)$ and using the dispersive estimate, we obtain for $t\geq1$
\[
t\|z(t)\|_{L_x^\infty}+\|Jz(t)\|_{L_x^2}\lesssim\|z(t)\|_{L_x^2}^{\frac{1}{2}}\|J^2z(t)\|_{L_x^2}^{\frac{1}{2}}\lesssim\epsilon_0t^{\frac{1}{4}}.
\]
Applying \eqref{eq:Jcom1} with $z$ in place of $\psi$, we obtain from \eqref{eq:mainproof3}, \eqref{eq:main1}, \eqref{eq:ulocal2} and \eqref{eq:Zubound9}
\begin{align*}
\|(i\partial_t+\Delta)z\|_{L_x^2}&\lesssim t^{-1}\bigl(\|u\|_{L_x^\infty}\|Jz\|_{L_x^2}+\|xu\|_{L_x^2}\|z\|_{L_x^\infty}\bigr)+\|z\|_{L_x^2}\|\nabla z\|_{L_x^\infty}^2\\
&\lesssim\epsilon_0^2t^{-\frac{7}{4}}\log(2+t).
\end{align*}
For $0\leq t\leq1$, Sobolev embedding gives $\|(i\partial_t+\Delta)z\|_{L_x^2}\lesssim\epsilon_0^2$. By \eqref{eq:prohigh2},
\begin{equation}\label{eq:mainproof5}
\begin{aligned}
&\|e^{-it\Delta}(i\partial_t+\Delta)z\|_{L_x^1}+\|J(i\partial_t+\Delta)z\|_{L_x^2}\\
&\quad\lesssim\|(i\partial_t+\Delta)z\|_{L_x^2}^{\frac{1}{2}}\|J^2(i\partial_t+\Delta)z\|_{L_x^2}^{\frac{1}{2}}\lesssim\epsilon_0^2\langle t\rangle^{-\frac{9}{8}}\log(2+t).
\end{aligned}
\end{equation}
Duhamel formula and \eqref{eq:mainproof5} give $\|e^{-it\Delta}z(t)\|_{L_x^1}+\|Jz(t)\|_{L_x^2}\lesssim\epsilon_0$. By the dispersive estimate for $t\geq1$ and Sobolev embedding for $t\leq1$, we have $\|z(t)\|_{L_x^\infty}\lesssim\epsilon_0\langle t\rangle^{-1}$. Since $[\partial_j,J_l]=\delta_{jl}$,
\begin{equation*}
\|Jz\|_{H^3}\lesssim\|Jz\|_{L_x^2}+\|J\nabla z\|_{H^2}+\|z\|_{H^2}\lesssim\epsilon_0.
\end{equation*}
Together with \eqref{eq:mainproof4} and the bound for $\nabla z$ in $W^{2,\infty}$, this gives
\begin{equation}\label{eq:mainproof6}
\langle t\rangle\|z(t)\|_{W^{3,\infty}}+\|Jz(t)\|_{H^3}+\langle t\rangle^{-\beta}\|J^2\nabla z(t)\|_{L_x^2}\lesssim\epsilon_0.
\end{equation}
The identity $|\phi-Q|=\frac{2|z|}{(1+|z|^2)^{\frac{1}{2}}}$ completes \eqref{eq:main2}.

\subsection{The second moment of the stereographic profile}

By \eqref{eq:ulocal2}, \eqref{eq:Zubound9}, \eqref{eq:Zubound11}, \eqref{eq:main1} and the product rule,
\begin{equation}\label{eq:mainproof7}
\|xu\|_{H^2}+\langle t\rangle\bigl(\|\nabla^2(x\cdot u)\|_{L_x^2}+\|\nabla(x\cdot u)\|_{L_x^\infty}\bigr)\lesssim\epsilon_0\log(2+t).
\end{equation}
Applying \eqref{eq:Jcom3} with $z$ in place of $\psi_m$ and using \eqref{eq:main1}, \eqref{eq:mainproof6}, \eqref{eq:mainproof7} and $\|J^2z\|_{L_x^2}\lesssim\epsilon_0\langle t\rangle^{\frac{1}{2}}$, we obtain
\begin{equation}\label{eq:mainproof8}
\begin{aligned}
\|[J_iJ_j,u_l\partial_l]z\|_{L_x^2}&\lesssim\|\nabla u\|_{L_x^\infty}\|J^2z\|_{L_x^2}+t\|\nabla^2(x\cdot u)\|_{L_x^2}\|z\|_{L_x^\infty}\\
&\quad+\bigl(\|\nabla(x\cdot u)\|_{L_x^\infty}+t\|\nabla^2u\|_{L_x^\infty}\bigr)\|Jz\|_{L_x^2}\\
&\lesssim\epsilon_0^2\langle t\rangle^{-1}\log(2+t).
\end{aligned}
\end{equation}
For the cubic term, the estimate in the proof of \eqref{eq:mainproof5} and \eqref{eq:mainproof6} give
\begin{equation}\label{eq:mainproof9}
\left\|J^2\left(\frac{2\bar z}{1+|z|^2}\sum_j(\partial_jz)^2\right)\right\|_{L_x^2}\lesssim\epsilon_0^3\bigl(\langle t\rangle^{-\frac{3}{2}}+\langle t\rangle^{-2+\beta}\bigr)\lesssim\epsilon_0^3\langle t\rangle^{-\frac{3}{2}}.
\end{equation}
For the free evolution, using $J_iJ_je^{it\Delta}z(0)=e^{it\Delta}(x_ix_jz(0))$, we obtain from \eqref{eq:mainproof2}, \eqref{eq:bsinit} and \eqref{eq:main1}
\begin{align*}
\|u\cdot\nabla J_iJ_je^{it\Delta}z(0)\|_{L_x^2}&\lesssim\|u\|_{L_x^\infty}\|\nabla(x_ix_jz(0))\|_{L_x^2}\\
&\lesssim\|u\|_{L_x^\infty}\bigl(\|xz(0)\|_{L_x^2}+\|x^2\psi(0)\|_{L_x^2}\bigr)\lesssim\epsilon_0^2\langle t\rangle^{-1}.
\end{align*}

Apply $J_iJ_j$ to the equation for $z-e^{it\Delta}z(0)$. Since $\nabla\cdot u=0$, the transport of $J_iJ_j(z-e^{it\Delta}z(0))$ contributes zero to its $L_x^2$ energy. By \eqref{eq:mainproof3}, \eqref{eq:mainproof8}, \eqref{eq:mainproof9} and the estimate for the free evolution,
\begin{align*}
\frac{\mathrm{d}}{\mathrm{d}t}\|J_iJ_j(z-e^{it\Delta}z(0))\|_{L_x^2}&\leq\|[J_iJ_j,u\cdot\nabla]z\|_{L_x^2}+\|u\cdot\nabla J_iJ_je^{it\Delta}z(0)\|_{L_x^2}\\
&\quad+\left\|J_iJ_j\left(\frac{2\bar z}{1+|z|^2}\sum_l(\partial_lz)^2\right)\right\|_{L_x^2}\\
&\lesssim\epsilon_0^2\langle t\rangle^{-1}\log(2+t)+\epsilon_0^3\langle t\rangle^{-\frac{3}{2}} .
\end{align*}
Integrating from zero we obtain
\begin{equation}\label{eq:mainproof10}
\|x^2(e^{-it\Delta}z(t)-z(0))\|_{L_x^2}\lesssim\epsilon_0^2\int_0^t\frac{\log(2+\tau)}{\langle\tau\rangle}\,\mathrm{d}\tau\lesssim\epsilon_0^2\log^2(2+t).
\end{equation}

\subsection{Scattering of the map and its differential fields}\label{sec:psisca}

For $0\leq l\leq3$, applying \eqref{eq:Jcom1} with $\nabla^lz$ in place of $\psi$, we have
\begin{equation*}
2it\,u_j\partial_j\nabla^lz=u_jJ_j\nabla^lz-(x\cdot u)\nabla^lz.
\end{equation*}
By $[J_j,\partial_m]=-\delta_{jm}$, the product rule, \eqref{eq:main1}, \eqref{eq:mainproof6} and \eqref{eq:mainproof7},
\begin{align*}
\langle t\rangle\|u_j\partial_jz\|_{H^3}&\lesssim\|u\|_{L_x^\infty}\bigl(\|z\|_{H^4}+\|Jz\|_{H^3}\bigr)+\|xu\|_{L_x^2}\|z\|_{W^{3,\infty}}\\
&\quad+\langle t\rangle\|\nabla u\|_{H^2}\|\nabla z\|_{W^{2,\infty}}\lesssim\epsilon_0^2\langle t\rangle^{-1}\log(2+t).
\end{align*}
For the cubic term, the Sobolev product and composition estimates give
\begin{align*}
\left\|\frac{2\bar z}{1+|z|^2}\sum_j(\partial_jz)^2\right\|_{H^3}&\lesssim\|z\|_{H^3}\|\nabla z\|_{L_x^\infty}^2+\|z\|_{L_x^\infty}\|\nabla z\|_{L_x^\infty}\|z\|_{H^4}\lesssim\epsilon_0^3\langle t\rangle^{-2}.
\end{align*}
It follows from \eqref{eq:mainproof3} that
\begin{equation*}
\|(i\partial_t+\Delta)z(t)\|_{H^3}\lesssim\epsilon_0^2\langle t\rangle^{-2}\log(2+t).
\end{equation*}
Combining this with \eqref{eq:mainproof5}, we obtain
\begin{equation*}
\int_0^\infty\bigl(\|e^{-i\tau\Delta}(i\partial_\tau+\Delta)z(\tau)\|_{L_x^1}+\|(i\partial_\tau+\Delta)z(\tau)\|_{H^3}\bigr)\,\mathrm{d}\tau\lesssim\epsilon_0^2.
\end{equation*}
Since $\|z(0)\|_{L_x^1}\lesssim\|\langle x\rangle^2z(0)\|_{L_x^2}\lesssim\epsilon_0$, Duhamel formula gives the following limit in $L_x^1\cap H^3$,
\[
g_+=\lim_{t\to\infty}2e^{-it\Delta}z(t)=2z(0)-2i\int_0^\infty e^{-i\tau\Delta}(i\partial_\tau+\Delta)z(\tau)\,\mathrm d\tau .
\]
Taking the tail of this integral in $H^3$, we obtain
\begin{equation}\label{eq:mainproof11}
\begin{aligned}
\|2e^{-it\Delta}z(t)-g_+\|_{H^3}&\leq 2\int_t^\infty\|(i\partial_\tau+\Delta)z(\tau)\|_{H^3}\,\mathrm d\tau\\
&\lesssim\epsilon_0^2\int_t^\infty\frac{\log(2+\tau)}{\langle\tau\rangle^2}\,\mathrm d\tau\lesssim\epsilon_0^2\frac{\log(2+t)}{\langle t\rangle},\\
\|g_+\|_{L_x^1}+\|g_+\|_{H^{N+1}}&\leq 2\liminf_{t\to\infty}\bigl(\|e^{-it\Delta}z(t)\|_{L_x^1}+\|z(t)\|_{H^{N+1}}\bigr)\lesssim\epsilon_0.
\end{aligned}
\end{equation}

The inverse stereographic projection gives
\begin{equation}\label{eq:mainproof12}
\phi-Q-2v_\infty\operatorname{Re}z-2w_\infty\operatorname{Im}z=-\frac{2|z|^2}{1+|z|^2}\bigl(Q+v_\infty\operatorname{Re}z+w_\infty\operatorname{Im}z\bigr).
\end{equation}
By the product rule, Gagliardo-Nirenberg inequality and \eqref{eq:mainproof6},
\begin{align*}
\|\phi-Q-2v_\infty\operatorname{Re}z-2w_\infty\operatorname{Im}z\|_{H^2}&\lesssim\|z\|_{L_x^\infty}\|z\|_{H^2}+\|\nabla z\|_{L_x^4}^2\lesssim\epsilon_0^2\langle t\rangle^{-1}.
\end{align*}
Combining this with \eqref{eq:mainproof11} and unitarity gives
\begin{align*}
&\|\phi-Q-v_\infty\operatorname{Re}(e^{it\Delta}g_+)-w_\infty\operatorname{Im}(e^{it\Delta}g_+)\|_{H^2}\\
&\qquad\lesssim\epsilon_0^2\langle t\rangle^{-1}+\|2e^{-it\Delta}z(t)-g_+\|_{H^2}\lesssim\epsilon_0^2\frac{\log(2+t)}{\langle t\rangle}.
\end{align*}
This proves \eqref{eq:main3} in $H^2$. Orthonormality of the fixed frame and unitarity give uniqueness of $g_+$. Conservation of $\|\phi-Q\|_{L_x^2}$ gives the identity in \eqref{eq:main4},
\[
\|g_+\|_{L_x^2}=\lim_{t\to\infty}\|\phi(t)-Q\|_{L_x^2}=\|\phi_0-Q\|_{L_x^2}.
\]

Finally, $\partial_j\phi=v\operatorname{Re}\psi_j+w\operatorname{Im}\psi_j$. By \cite[Proposition~2.1, (2.13)]{LSZ} at $s=0$ and \eqref{eq:prohigh1},
\begin{align*}
\|\psi-(v_\infty+iw_\infty)\cdot\nabla\phi\|_{H^1}&\lesssim\bigl(\|v-v_\infty\|_{H^1}+\|w-w_\infty\|_{H^1}\bigr)\|\psi\|_{W^{1,\infty}}\\
&\lesssim\|\phi-Q\|_{H^1}\|\psi\|_{W^{1,\infty}}\lesssim\epsilon_0^2\langle t\rangle^{-1}.
\end{align*}
Combining this with the $H^2$ scattering estimate, we obtain
\begin{align*}
&\|\psi-e^{it\Delta}\nabla g_+\|_{H^1}\\
&\quad\leq\|\psi-(v_\infty+iw_\infty)\cdot\nabla\phi\|_{H^1}+\|\nabla[(v_\infty+iw_\infty)\cdot(\phi-Q)-e^{it\Delta}g_+]\|_{H^1}\\
&\quad\lesssim\epsilon_0^2\langle t\rangle^{-1}\log(2+t).
\end{align*}
This proves \eqref{eq:psisca1} with the same $g_+$.

\subsection{Uniform pointwise asymptotics of the map and its differential fields}\label{sec:pointwise}

By \eqref{eq:prohigh2} and the cutoff estimate in the proof of \eqref{eq:prohigh3}, for $k>0$,
\begin{equation*}
2^k\|P_kh\|_{L_x^1}\lesssim 2^k\|P_kh\|_{L_x^2}^{\frac{1}{2}}\|\langle x\rangle^2h\|_{L_x^2}^{\frac{1}{2}}\lesssim 2^{-\frac{k}{2}}\|h\|_{H^3}^{\frac{1}{2}}\|\langle x\rangle^2h\|_{L_x^2}^{\frac{1}{2}}.
\end{equation*}
The same bound holds for $P_{\leq0}$ without the frequency factor. By Bernstein inequality,
\begin{equation*}
\|h\|_{W^{1,1}}\lesssim\|P_{\leq0}h\|_{L_x^1}+\sum_{k>0}2^k\|P_kh\|_{L_x^1}\lesssim\|h\|_{H^3}^{\frac{1}{2}}\|\langle x\rangle^2h\|_{L_x^2}^{\frac{1}{2}}.
\end{equation*}
Write $h(t)=2e^{-it\Delta}z(t)$. By \eqref{eq:mainproof11} and \eqref{eq:mainproof10}, for $\tau\geq1$,
\begin{align*}
\|h(2\tau)-h(\tau)\|_{H^3}&\leq\|h(2\tau)-g_+\|_{H^3}+\|h(\tau)-g_+\|_{H^3}\lesssim\epsilon_0^2\tau^{-1}\log\langle \tau\rangle,\\
\|x^2(h(2\tau)-h(\tau))\|_{L_x^2}&\leq\|x^2(h(2\tau)-2z(0))\|_{L_x^2}+\|x^2(h(\tau)-2z(0))\|_{L_x^2}\\
&\lesssim\epsilon_0^2\log^2\langle \tau\rangle.
\end{align*}
Hence
\begin{equation*}
\|h(2\tau)-h(\tau)\|_{W^{1,1}}\lesssim\|h(2\tau)-h(\tau)\|_{H^3}^{\frac{1}{2}}\|\langle x\rangle^2(h(2\tau)-h(\tau))\|_{L_x^2}^{\frac{1}{2}}\lesssim\epsilon_0^2\tau^{-\frac{1}{2}}\log^{\frac{3}{2}}\langle \tau\rangle.
\end{equation*}
For $t\geq1$, summing the dyadic increments in $W^{1,1}$ as in \cite[(9.42)-(9.43)]{LSZ} and using \eqref{eq:mainproof11} to identify the limit, we obtain $\nabla g_+\in L_x^1$ and
\begin{equation}\label{eq:mainproof13}
\begin{aligned}
\|h(t)-g_+\|_{W^{1,1}}&\lesssim\sum_{k\geq0}\|h(2^{k+1}t)-h(2^kt)\|_{W^{1,1}}\\
&\lesssim\epsilon_0^2\sum_{k\geq0}(2^kt)^{-\frac{1}{2}}\log^{\frac{3}{2}}\langle 2^kt\rangle\lesssim\epsilon_0^2t^{-\frac{1}{2}}\log^{\frac{3}{2}}\langle t\rangle.
\end{aligned}
\end{equation}
By the dispersive estimate and \eqref{eq:mainproof13}, for $t\geq1$,
\begin{equation*}
\|2z(t)-e^{it\Delta}g_+\|_{W^{1,\infty}}\lesssim t^{-1}\|h(t)-g_+\|_{W^{1,1}}\lesssim\epsilon_0^2t^{-\frac{3}{2}}\log^{\frac{3}{2}}\langle t\rangle.
\end{equation*}
For $t\leq1$, Sobolev embedding and \eqref{eq:mainproof11} bound the left hand side by $C\epsilon_0^2$. Thus by \eqref{eq:mainproof12} and \eqref{eq:mainproof6},
\begin{align*}
&\|\phi(t)-Q-v_\infty\operatorname{Re}(e^{it\Delta}g_+)-w_\infty\operatorname{Im}(e^{it\Delta}g_+)\|_{L_x^\infty}\\
&\quad\lesssim\|2z(t)-e^{it\Delta}g_+\|_{L_x^\infty}+\|z(t)\|_{L_x^\infty}^2\lesssim\epsilon_0^2\langle t\rangle^{-\frac{3}{2}}\log^{\frac{3}{2}}(2+t).
\end{align*}
This proves \eqref{eq:main5}.

Since $2(1-Q\cdot\phi)=|\phi-Q|^2$ and $(v_\infty,w_\infty)$ is orthonormal, we obtain from \eqref{eq:main2}, \eqref{eq:main4}, \eqref{eq:main5} and the dispersive estimate, for $t\geq1$,
\begin{align*}
&\left\|Q\cdot\phi(t)-1+\frac{1}{2}|e^{it\Delta}g_+|^2\right\|_{L_x^\infty}\\
&\quad\lesssim\epsilon_0t^{-1}\|\phi(t)-Q-v_\infty\operatorname{Re}(e^{it\Delta}g_+)-w_\infty\operatorname{Im}(e^{it\Delta}g_+)\|_{L_x^\infty}\lesssim\epsilon_0^3t^{-\frac{5}{2}}\log^{\frac{3}{2}}\langle t\rangle.
\end{align*}
This proves \eqref{eq:main7}. For $t\geq1$, the Schr\"odinger kernel formula and Cauchy-Schwarz inequality give
\begin{equation}\label{eq:mainproof14}
\left\|e^{it\Delta}f-\frac{e^{i\frac{|x|^2}{4t}}}{2it}\widehat f\left(\frac{x}{2t}\right)\right\|_{L_x^\infty}\lesssim t^{-1}\left\|\left(e^{i\frac{|x|^2}{4t}}-1\right)f\right\|_{L_x^1}\lesssim t^{-\frac{3}{2}}\|x^2f\|_{L_x^2}.
\end{equation}
Applying \eqref{eq:mainproof14} to $h(t)$ and using \eqref{eq:mainproof10} and \eqref{eq:mainproof13}, we obtain
\begin{equation*}
\left\|2z(t)-\frac{e^{i\frac{|x|^2}{4t}}}{2it}\widehat g_+\left(\frac{x}{2t}\right)\right\|_{L_x^\infty}\lesssim t^{-\frac{3}{2}}\|x^2h(t)\|_{L_x^2}+t^{-1}\|h(t)-g_+\|_{L_x^1}\lesssim\epsilon_0t^{-\frac{3}{2}}\log^2\langle t\rangle.
\end{equation*}
Substituting the real and imaginary parts in \eqref{eq:mainproof12} proves \eqref{eq:main8}. By \eqref{eq:main2}, \eqref{eq:main4} and \eqref{eq:main8},
\begin{align*}
\left\|Q\cdot\phi(t)-1+\frac{1}{8t^2}\left|\widehat g_+\left(\frac{x}{2t}\right)\right|^2\right\|_{L_x^\infty}&\lesssim\epsilon_0t^{-1}\left\||\phi(t)-Q|-\frac{1}{2t}\left|\widehat g_+\left(\frac{x}{2t}\right)\right|\right\|_{L_x^\infty}\\
&\lesssim\epsilon_0^2t^{-\frac{5}{2}}\log^2\langle t\rangle.
\end{align*}
This proves \eqref{eq:main9} and completes the proof of Corollary~\ref{thm:main1}.

For the differential fields, by \eqref{eq:mainproof2}, \eqref{eq:mainproof1}, \eqref{eq:mainproof6} and \eqref{eq:prohigh1},
\begin{align*}
\|\psi-2\nabla z\|_{L_x^\infty}&\lesssim\bigl(\|v-v_\infty\|_{L_x^\infty}+\|\phi-Q\|_{L_x^\infty}+\|z\|_{L_x^\infty}\bigr)\|\psi\|_{L_x^\infty}\lesssim\epsilon_0^2\langle t\rangle^{-\frac{3}{2}}.
\end{align*}
Thus
\begin{equation*}
\|\psi-e^{it\Delta}\nabla g_+\|_{L_x^\infty}\lesssim\|\psi-2\nabla z\|_{L_x^\infty}+\|2z-e^{it\Delta}g_+\|_{W^{1,\infty}}\lesssim\epsilon_0^2\langle t\rangle^{-\frac{3}{2}}\log^{\frac{3}{2}}(2+t),
\end{equation*}
which proves \eqref{eq:psisca2}. Applying \eqref{eq:mainproof14} to $\nabla h(t)$ and using \eqref{eq:mainproof6} and \eqref{eq:mainproof13}, for $t\geq1$ we obtain
\begin{align*}
\left\|2\nabla z(t)-\frac{e^{i\frac{|x|^2}{4t}}}{2it}\widehat{\nabla g_+}\left(\frac{x}{2t}\right)\right\|_{L_x^\infty}&\lesssim t^{-\frac{3}{2}}\|J^2\nabla z(t)\|_{L_x^2}+t^{-1}\|\nabla h(t)-\nabla g_+\|_{L_x^1}\\
&\lesssim\epsilon_0t^{-\frac{3}{2}+\beta}+\epsilon_0^2t^{-\frac{3}{2}}\log^{\frac{3}{2}}\langle t\rangle\lesssim\epsilon_0t^{-\frac{3}{2}+\beta}.
\end{align*}
Together with the estimate for $\psi-2\nabla z$, this proves \eqref{eq:psisca3} and completes the proof of Corollary~\ref{cor:bootstrappsi}.

Finally, by \eqref{eq:main8}, \eqref{eq:psisca3} and $|\nabla\phi|=|\psi|$,
\[
\lim_{t\to\infty}t\|\phi(t)-Q\|_{L_x^\infty}=\frac{1}{2}\|\widehat g_+\|_{L_\xi^\infty},\qquad\lim_{t\to\infty}t\|\nabla\phi(t)\|_{L_x^\infty}=\frac{1}{2}\|\widehat{\nabla g_+}\|_{L_\xi^\infty}.
\]
If $\phi_0\not\equiv Q$, then $g_+\ne0$ by \eqref{eq:main4}. Since $g_+\in L_x^2$, we also have $\nabla g_+\not\equiv0$. Thus both limits are positive and both decay rates in \eqref{eq:main2} are optimal.

\subsection{Uniform asymptotics and the first spatial moment of the velocity}\label{sec:uasymp}

\smallskip\noindent\textit{The corrected momentum density and its conservation law.} To obtain uniform asymptotics for $u$, we construct a corrected momentum density $h$ in the stereographic coordinate $z$. Adding the time tail of the cubic term in \eqref{eq:velcor1} to the stereographic momentum density absorbs this term upon differentiation in $t$. The spatial integral of $h$ is then conserved and determines the leading velocity on the diffusive scale.

We first identify the Leray projection of the stereographic momentum density.
\begin{lemma}\label{lem:zp}
For $t\geq0$, one has
\begin{equation}\label{eq:zP}
\mathbb P\left(\frac{2\operatorname{Im}(\bar z\nabla z)}{1+|z|^2}\right)=-\mathbb PA.
\end{equation}
\end{lemma}
\begin{proof}
By \eqref{eq:mainproof2} and the formula for $\partial_tz$, for $l=1,2,3$ we have
\begin{equation*}
\partial_lz=\frac{(v_\infty+iw_\infty-zQ)\cdot v}{1+Q\cdot\phi}\,\psi_l,\qquad \left|\frac{(v_\infty+iw_\infty-zQ)\cdot v}{1+Q\cdot\phi}\right|=\frac{1+|z|^2}{2}.
\end{equation*}
Differentiating and using the modulus of this coefficient, we obtain for $m=1,2$
\begin{equation}\label{eq:psilpsim}
\partial_l\left(\frac{2\operatorname{Im}(\bar z\partial_mz)}{1+|z|^2}\right)-\partial_m\left(\frac{2\operatorname{Im}(\bar z\partial_lz)}{1+|z|^2}\right)=-\frac{4\operatorname{Im}(\partial_lz\overline{\partial_mz})}{(1+|z|^2)^2}=-\operatorname{Im}(\psi_l\overline{\psi_m}).
\end{equation}
For $l=1,2$, adding the curvature identity $\partial_lA_m-\partial_mA_l=\operatorname{Im}(\psi_l\overline{\psi_m})$ shows that $A+\frac{2\operatorname{Im}(\bar z\nabla z)}{1+|z|^2}$ is curl free. This field belongs to $L_x^2$ by \eqref{eq:schmap8}, $z\in L_x^\infty$ and $\nabla z\in L_x^2$. Applying \eqref{eq:leraypro} gives \eqref{eq:zP}.
\end{proof}

\begin{remark}
We call $\frac{2\operatorname{Im}(\bar z\nabla z)}{1+|z|^2}$ the stereographic momentum density since its spatial integral converges to half the momentum of $g_+$. Indeed, by \eqref{eq:mainproof11}, $2e^{-it\Delta}z(t)\to g_+$ in $H^1$ as $t\to\infty$. Substituting the leading term $\frac{1}{2}e^{it\Delta}g_+$ for $z(t)$ and using \eqref{eq:mainproof6}, we obtain
\begin{align*}
&\left\|\frac{2\operatorname{Im}(\bar z\nabla z)}{1+|z|^2}-\frac{1}{2}\operatorname{Im}\bigl(\overline{e^{it\Delta}g_+}\nabla e^{it\Delta}g_+\bigr)\right\|_{L_x^1}\\
&\quad\lesssim\|z\|_{L_x^\infty}^2\|z\|_{L_x^2}\|\nabla z\|_{L_x^2}+\epsilon_0\|2e^{-it\Delta}z(t)-g_+\|_{H^1}\lesssim\epsilon_0^3\frac{\log(2+t)}{\langle t\rangle}\to 0,\quad t\to\infty.
\end{align*}
Integrating in space and applying Plancherel identity, we obtain
\begin{equation*}
\lim_{t\to\infty}\int_{\mathbb R^2}\frac{2\operatorname{Im}(\bar z\nabla z)}{1+|z|^2}\,\mathrm{d}x=\frac{1}{2}\int_{\mathbb R^2}\operatorname{Im}(\overline{g_+}\nabla g_+)\,\mathrm{d}x=\frac{1}{2}\int_{\mathbb R^2}\xi|\widehat g_+(\xi)|^2\,\mathrm{d}\xi.
\end{equation*}
\end{remark}

We next use the null structure in \eqref{eq:psinull1} to estimate the cubic term and its first spatial moment.
\begin{lemma}\label{lem:upsipsi}
For $t\geq0$, one has
\begin{align}
\|u_j\operatorname{Im}(\psi_j\overline\psi)\|_{L_x^1}&\lesssim\epsilon_0^3\langle t\rangle^{-\frac{5}{2}},\label{eq:upsipsi1}\\
\|u_j\operatorname{Im}(\psi_j\overline\psi)\|_{H^1}&\lesssim\epsilon_0^3\langle t\rangle^{-3},\label{eq:upsipsi2}\\
\|xu_j\operatorname{Im}(\psi_j\overline\psi)\|_{L_x^1\cap L_x^2}&\lesssim\epsilon_0^3\langle t\rangle^{-2}\log(2+t).\label{eq:upsipsi3}
\end{align}
\end{lemma}
\begin{proof}
Applying \eqref{eq:psinull1} to $\bar z\partial_mz$ and $|z|^2$, the two terms containing $x_l$ cancel and we obtain
\begin{equation*}
2it\partial_l(\bar z\partial_mz)=\bar zJ_l\partial_mz-\overline{J_lz}\partial_mz,\qquad 2it\partial_l|z|^2=\bar zJ_lz-z\overline{J_lz}.
\end{equation*}
By \eqref{eq:psilpsim} and the identities for $J_l$ above, we have for $t\geq1$
\begin{align*}
|\operatorname{Im}(\psi_j\overline\psi)|&\lesssim\left|\nabla\left(\frac{2\operatorname{Im}(\bar z\nabla z)}{1+|z|^2}\right)\right|\lesssim|\nabla(\bar z\nabla z)|+|z||\nabla z||\nabla(|z|^2)|\\
&\lesssim t^{-1}\bigl(|z||J\nabla z|+|Jz||\nabla z|\bigr).
\end{align*}
Thus by \eqref{eq:mainproof6},
\begin{equation}\label{eq:psibarpsi2}
\begin{aligned}
\|\operatorname{Im}(\psi_j\overline\psi)\|_{L_x^2}&\lesssim\left\|\nabla\left(\frac{2\operatorname{Im}(\bar z\nabla z)}{1+|z|^2}\right)\right\|_{L_x^2}\\
&\lesssim t^{-1}\bigl(\|Jz\|_{H^1}+\|z\|_{L_x^2}\bigr)\|z\|_{W^{1,\infty}}\lesssim\epsilon_0^2t^{-2}.
\end{aligned}
\end{equation}
Applying \eqref{eq:psinull1} directly to $\psi_j\overline{\psi_m}$ and using \eqref{eq:prohigh1} gives
\begin{equation*}
\|\nabla\operatorname{Im}(\psi_j\overline\psi)\|_{L_x^2}\lesssim t^{-1}\|J\psi\|_{L_x^2}\|\psi\|_{L_x^\infty}\lesssim\epsilon_0^2t^{-2}.
\end{equation*}
Together with the Sobolev bounds for $t\leq1$, these estimates give $\|\operatorname{Im}(\psi_j\overline\psi)\|_{H^1}\lesssim\epsilon_0^2\langle t\rangle^{-2}$. By H\"older inequality and \eqref{eq:main1},
\begin{equation*}
\|u_j\operatorname{Im}(\psi_j\overline\psi)\|_{L_x^1}\lesssim\|u\|_{L_x^2}\|\operatorname{Im}(\psi_j\overline\psi)\|_{L_x^2}\lesssim\epsilon_0^3\langle t\rangle^{-\frac{5}{2}}.
\end{equation*}
The product rule and \eqref{eq:main1} give
\begin{equation*}
\|u_j\operatorname{Im}(\psi_j\overline\psi)\|_{H^1}\lesssim\|u\|_{W^{1,\infty}}\|\operatorname{Im}(\psi_j\overline\psi)\|_{H^1}\lesssim\epsilon_0^3\langle t\rangle^{-3}.
\end{equation*}
Placing $x$ on $u$ and using \eqref{eq:mainproof7} and \eqref{eq:prohigh1}, we obtain
\begin{equation*}
\|xu_j\operatorname{Im}(\psi_j\overline\psi)\|_{L_x^1\cap L_x^2}\lesssim\|xu\|_{L_x^2}\bigl(\|\operatorname{Im}(\psi_j\overline\psi)\|_{L_x^2}+\|\psi\|_{L_x^\infty}^2\bigr)\lesssim\epsilon_0^3\langle t\rangle^{-2}\log(2+t).
\end{equation*}
\end{proof}

In view of \eqref{eq:upsipsi1} and \eqref{eq:upsipsi2}, we define the corrected momentum density $h$ by
\begin{equation}\label{eq:hdef}
h_m(t)=\frac{2\operatorname{Im}(\bar z\partial_mz)}{1+|z|^2}(t)+\int_t^\infty\bigl(u_j\operatorname{Im}(\psi_j\overline{\psi_m})\bigr)(\tau)\,\mathrm{d}\tau,\qquad m=1,2.
\end{equation}
By \eqref{eq:zP} and \eqref{eq:velcor1}, differentiating \eqref{eq:hdef} gives $\partial_t\mathbb Ph=-\mathbb P\partial_j\operatorname{Re}(\psi_j\overline\psi)$. We now derive the identity before projection and determine the conserved spatial integral of $h$.
\begin{proposition}\label{prop:hsetting}
For $m=1,2$, the field $h$ satisfies
\begin{equation}\label{eq:hesti1}
\partial_th_m+\partial_j\operatorname{Re}(\psi_j\overline{\psi_m})=\partial_m\left(\frac{1}{2}|\psi|^2+\frac{2\operatorname{Im}(\bar z\partial_tz)}{1+|z|^2}\right).
\end{equation}
For $t\geq0$, one has
\begin{equation}\label{eq:hesti2}
\|h(t)\|_{L_x^1}+\langle t\rangle\|h(t)\|_{L_x^2}+\langle t\rangle^2\|\nabla h(t)\|_{L_x^2}+\|xh(t)\|_{L_x^2}+\|xh(0)\|_{L_x^1}\lesssim\epsilon_0^2.
\end{equation}
Moreover,
\begin{equation}\label{eq:hesti3}
\widehat h(t,0)=\widehat h(0,0)=\frac{1}{4\pi}\int_{\mathbb R^2}\operatorname{Im}(\overline{g_+}\nabla g_+)\,\mathrm{d}x,
\end{equation}
and
\begin{equation}\label{eq:hesti4}
|\widehat h(0,\xi)-\widehat h(0,0)|+\left|\frac{1}{2}\mathcal F\bigl(\operatorname{Im}(\overline{g_+}\nabla g_+)\bigr)(\xi)-\widehat h(0,0)\right|\lesssim\epsilon_0^2|\xi|.
\end{equation}
\end{proposition}
\begin{proof}
Taking $l=3$ in the curvature calculation \eqref{eq:psilpsim} and differentiating \eqref{eq:hdef}, we obtain from \eqref{eq:cal3}
\begin{align*}
\partial_th_m&=\partial_m\left(\frac{2\operatorname{Im}(\bar z\partial_tz)}{1+|z|^2}\right)-\operatorname{Im}(\psi_3\overline{\psi_m})-u_j\operatorname{Im}(\psi_j\overline{\psi_m})\\
&=\partial_m\left(\frac{2\operatorname{Im}(\bar z\partial_tz)}{1+|z|^2}\right)-\operatorname{Re}\bigl((D_j\psi_j)\overline{\psi_m}\bigr).
\end{align*}
Adding $\partial_j\operatorname{Re}(\psi_j\overline{\psi_m})=\operatorname{Re}((D_j\psi_j)\overline{\psi_m})+\frac{1}{2}\partial_m|\psi|^2$, as in the proof of \eqref{eq:velcor1}, gives \eqref{eq:hesti1}. By \eqref{eq:hdef}, \eqref{eq:mainproof6}, \eqref{eq:upsipsi1} and \eqref{eq:upsipsi2},
\begin{equation*}
\|h\|_{L_x^1}+\langle t\rangle\|h\|_{L_x^2}\lesssim\bigl(\|z\|_{L_x^2}+\langle t\rangle\|z\|_{L_x^\infty}\bigr)\|\nabla z\|_{L_x^2}+\epsilon_0^3\lesssim\epsilon_0^2.
\end{equation*}
By \eqref{eq:psibarpsi2} and \eqref{eq:upsipsi2}, we obtain
\begin{equation*}
\|\nabla h\|_{L_x^2}\lesssim\epsilon_0^2\langle t\rangle^{-2}+\epsilon_0^3\int_t^\infty\langle\tau\rangle^{-3}\,\mathrm{d}\tau\lesssim\epsilon_0^2\langle t\rangle^{-2}.
\end{equation*}
By $xz=Jz-2it\nabla z$, \eqref{eq:mainproof6} and \eqref{eq:upsipsi3},
\begin{align*}
\|xh\|_{L_x^2}&\lesssim\bigl(\|Jz\|_{L_x^2}+t\|\nabla z\|_{L_x^2}\bigr)\|\nabla z\|_{L_x^\infty}+\epsilon_0^3\lesssim\epsilon_0^2,\\
\|xh(0)\|_{L_x^1}&\lesssim\|xz(0)\|_{L_x^2}\|\nabla z(0)\|_{L_x^2}+\epsilon_0^3\lesssim\epsilon_0^2.
\end{align*}
By \eqref{eq:mainproof3}, $\partial_tz\in L_x^2$, so the fluxes in \eqref{eq:hesti1} belong to $L_x^1$. Since $h(t)\in L_x^1$ by \eqref{eq:hesti2}, integration in space gives $\widehat h(t,0)=\widehat h(0,0)$. By unitarity, \eqref{eq:mainproof11} and \eqref{eq:upsipsi1},
\begin{align*}
&\left|\int_{\mathbb R^2}h(t,x)\,\mathrm{d}x-\frac{1}{2}\int_{\mathbb R^2}\operatorname{Im}(\overline{g_+}\nabla g_+)\,\mathrm{d}x\right|\\
&\quad\lesssim\epsilon_0\|2e^{-it\Delta}z(t)-g_+\|_{H^1}+\epsilon_0^2\|z(t)\|_{L_x^\infty}^2+\epsilon_0^3\int_t^\infty\langle\tau\rangle^{-\frac{5}{2}}\,\mathrm{d}\tau\to 0, \quad t\to\infty.
\end{align*}
This proves \eqref{eq:hesti3}. By \eqref{eq:mainproof11} and \eqref{eq:mainproof6}, $\|xg_+\|_{L_x^2}\leq2\liminf_{t\to\infty}\|Jz(t)\|_{L_x^2}\lesssim\epsilon_0$. Thus by \eqref{eq:hesti3} and \eqref{eq:hesti2},
\begin{align*}
&|\widehat h(0,\xi)-\widehat h(0,0)|+\left|\frac{1}{2}\mathcal F\bigl(\operatorname{Im}(\overline{g_+}\nabla g_+)\bigr)(\xi)-\widehat h(0,0)\right|\\
&\quad\lesssim|\xi|\bigl(\|xh(0)\|_{L_x^1}+\|xg_+\|_{L_x^2}\|\nabla g_+\|_{L_x^2}\bigr)\lesssim\epsilon_0^2|\xi|,
\end{align*}
which gives \eqref{eq:hesti4}.
\end{proof}

\smallskip\noindent\textit{The leading term of the velocity.} We use the conservation law for $h$ to identify the leading contribution of the magnetic stress to $u(t)$ and prove \eqref{eq:main6}. Applying $\mathbb P$ to \eqref{eq:hesti1} and integrating by parts in $\tau$, we obtain
\begin{align*}
&-\int_0^{\frac{t}{2}}e^{(t-\tau)\Delta}\mathbb P\partial_j\operatorname{Re}(\psi_j\overline\psi)(\tau)\,\mathrm{d}\tau=\int_0^{\frac{t}{2}}e^{(t-\tau)\Delta}\partial_\tau\mathbb Ph(\tau)\,\mathrm{d}\tau\\
&\quad=\bigl[e^{(t-\tau)\Delta}\mathbb Ph(\tau)\bigr]_{\tau=0}^{\tau=\frac{t}{2}}+\int_0^{\frac{t}{2}}\Delta e^{(t-\tau)\Delta}\mathbb Ph(\tau)\,\mathrm{d}\tau.
\end{align*}
Substituting this identity into the Duhamel formula for \eqref{eq:couplemain2} gives
\begin{equation}\label{eq:unormal1}
\begin{aligned}
u(t)={}&e^{t\Delta}(u_0-\mathbb Ph(0))+e^{\frac{t}{2}\Delta}\mathbb Ph\left(\frac{t}{2}\right)+\int_0^{\frac{t}{2}}\Delta e^{(t-\tau)\Delta}\mathbb Ph(\tau)\,\mathrm{d}\tau\\
&-\int_0^{\frac{t}{2}}e^{(t-\tau)\Delta}\mathbb P\nabla\cdot(u\otimes u)(\tau)\,\mathrm{d}\tau\\
&-\int_{\frac{t}{2}}^te^{(t-\tau)\Delta}\mathbb P\nabla\cdot\bigl(u\otimes u+\operatorname{Re}(\psi\otimes\overline\psi)\bigr)(\tau)\,\mathrm{d}\tau.
\end{aligned}
\end{equation}
For $t\geq4$ and $(p,q)=(2,2),(\infty,1)$, by Hausdorff-Young inequality, H\"older inequality, \eqref{eq:hesti4}, \eqref{eq:hesti2} and \eqref{eq:leraypro}, we obtain
\begin{align*}
\left\|e^{t\Delta}\mathbb P\left(h(0)-\frac{1}{2}\operatorname{Im}(\overline{g_+}\nabla g_+)\right)\right\|_{L_x^p}&\lesssim\epsilon_0^2\||\xi|e^{-t|\xi|^2}\|_{L_\xi^q}\lesssim\epsilon_0^2t^{-\frac{3}{2}+\frac{1}{p}},\\
\left\|e^{\frac{t}{2}\Delta}\mathbb Ph\left(\frac{t}{2}\right)\right\|_{L_x^p}&\lesssim t^{-\frac{1}{2}+\frac{1}{p}}\left\|h\left(\frac{t}{2}\right)\right\|_{L_x^2}\lesssim\epsilon_0^2t^{-\frac{3}{2}+\frac{1}{p}}.
\end{align*}
For the integral containing $\Delta$, we use \eqref{eq:hesti2} to bound $\|h(\tau)\|_{L_x^1}$ on $[0,\sqrt t]$ and $\|\nabla h(\tau)\|_{L_x^2}$ on $[\sqrt t,\frac{t}{2}]$. By $\Delta\mathbb P=\Delta\operatorname{Id}-\nabla\nabla\cdot$ and \eqref{eq:heatdec},
\begin{align*}
&\left\|\int_0^{\frac{t}{2}}\Delta e^{(t-\tau)\Delta}\mathbb Ph(\tau)\,\mathrm{d}\tau\right\|_{L_x^p}\lesssim t^{-2+\frac{1}{p}}\int_0^{\sqrt t}\|h(\tau)\|_{L_x^1}\,\mathrm{d}\tau+t^{-1+\frac{1}{p}}\int_{\sqrt t}^{\frac{t}{2}}\|\nabla h(\tau)\|_{L_x^2}\,\mathrm{d}\tau\\
&\quad\lesssim\epsilon_0^2\left(t^{-\frac{3}{2}+\frac{1}{p}}+t^{-1+\frac{1}{p}}\int_{\sqrt t}^{\frac{t}{2}}\tau^{-2}\,\mathrm{d}\tau\right)\lesssim\epsilon_0^2t^{-\frac{3}{2}+\frac{1}{p}}.
\end{align*}
For either quadratic tensor $F$ in \eqref{eq:unormal1}, \eqref{eq:heatdec}, \eqref{eq:psinull2} and \eqref{eq:bootcor6} give
\begin{align*}
\left\|\int_{\frac{t}{2}}^te^{(t-\tau)\Delta}\mathbb P\nabla\cdot F(\tau)\,\mathrm{d}\tau\right\|_{L_x^p}&\lesssim\int_{\frac{t}{2}}^t(t-\tau)^{-\frac{1}{2}+\frac{1}{p}}\|\nabla\cdot F(\tau)\|_{L_x^2}\,\mathrm{d}\tau\lesssim\epsilon_0^2t^{-\frac{3}{2}+\frac{1}{p}}.
\end{align*}
We keep the convection term on $[0,\frac{t}{2}]$ separate since it determines the logarithmic correction in \eqref{eq:main12}. Combining these bounds in \eqref{eq:unormal1}, we obtain
\begin{equation}\label{eq:unormal2}
\begin{aligned}
&\left\|u(t)-e^{t\Delta}u_0+\frac{1}{2}e^{t\Delta}\mathbb P\operatorname{Im}(\overline{g_+}\nabla g_+)+\int_0^{\frac{t}{2}}e^{(t-\tau)\Delta}\mathbb P\nabla\cdot(u\otimes u)(\tau)\,\mathrm{d}\tau\right\|_{L_x^p}\\
&\quad\lesssim\epsilon_0^2t^{-\frac{3}{2}+\frac{1}{p}}.
\end{aligned}
\end{equation}
By Hausdorff-Young inequality, \eqref{eq:main1} and \eqref{eq:leraypro}, we obtain
\begin{equation}\label{eq:unormal3}
\left\|\int_0^{\frac{t}{2}}e^{(t-\tau)\Delta}\mathbb P\nabla\cdot(u\otimes u)(\tau)\,\mathrm{d}\tau\right\|_{L_x^p}\lesssim t^{-\frac{3}{2}+\frac{1}{p}}\int_0^{\frac{t}{2}}\|u(\tau)\|_{L_x^2}^2\,\mathrm{d}\tau\lesssim\epsilon_0^2t^{-\frac{3}{2}+\frac{1}{p}}\log(2+t).
\end{equation}
Taking $p=\infty$ in \eqref{eq:unormal2} and the estimate above for $t\geq4$, and using the Duhamel formula and Sobolev embedding for $t\leq4$, we obtain \eqref{eq:main6}.

\smallskip\noindent\textit{The velocity on the diffusive scale.}
Since $u_0\in L_x^1$ and $\nabla\cdot u_0=0$, we have $\xi\cdot\widehat u_0(0)=\lim_{r\to0}\xi\cdot\widehat u_0(r\xi)=0$ for every $\xi\in\mathbb R^2$. Hence $\widehat u_0(0)=0$. By \eqref{eq:hesti4},
\begin{equation*}
\left\|e^{-|\xi|^2}\left(\frac{1}{2}\widehat{\operatorname{Im}(\overline{g_+}\nabla g_+)}\left(\frac{\xi}{\sqrt t}\right)-\widehat h(0,0)\right)\right\|_{L_\xi^1\cap L_\xi^2}\lesssim\epsilon_0^2t^{-\frac{1}{2}}\||\xi|e^{-|\xi|^2}\|_{L_\xi^1\cap L_\xi^2}\lesssim\epsilon_0^2t^{-\frac{1}{2}}.
\end{equation*}
Using $\mathcal F[t u(t,\sqrt t\,\cdot)](\xi)=\widehat u(t,\frac{\xi}{\sqrt t})$ and $\mathbb P(\frac{\xi}{\sqrt t})=\mathbb P(\xi)$, we deduce from \eqref{eq:unormal2}, \eqref{eq:unormal3} and the Hausdorff-Young inequality that
\begin{equation}\label{eq:unormal4}
\begin{aligned}
&\left\|t u(t,\sqrt t\,x)+\frac{1}{2\pi}\int_{\mathbb R^2}e^{ix\cdot\xi-|\xi|^2}\mathbb P(\xi)\widehat h(0,0)\,\mathrm{d}\xi\right\|_{L_x^2\cap L_x^\infty}\\
&\quad\lesssim\left\|e^{-|\xi|^2}\widehat u_0\left(\frac{\xi}{\sqrt t}\right)\right\|_{L_\xi^1\cap L_\xi^2}+\epsilon_0^2t^{-\frac{1}{2}}\log(2+t)\to 0, \quad t\to\infty.
\end{aligned}
\end{equation}
By \eqref{eq:hesti3}, this gives \eqref{eq:main10}. We first consider the $L_x^\infty$ limit. Since $\int_{\mathbb R^2}e^{-|\xi|^2}\mathbb P(\xi)\,\mathrm{d}\xi=\frac{\pi}{2}\operatorname{Id}$ and $\mathbb P(\xi)$ is an orthogonal projection, for $|\eta|=1$ we have
\begin{align*}
\left|\int_{\mathbb R^2}e^{ix\cdot\xi-|\xi|^2}\eta\cdot\mathbb P(\xi)\widehat h(0,0)\,\mathrm{d}\xi\right|&\leq\left\|e^{-\frac{|\xi|^2}{2}}\mathbb P(\xi)\eta\right\|_{L_\xi^2}\left\|e^{-\frac{|\xi|^2}{2}}\mathbb P(\xi)\widehat h(0,0)\right\|_{L_\xi^2}\\
&=\frac{\pi}{2}|\widehat h(0,0)|.
\end{align*}
Taking the supremum over $|\eta|=1$, we see that the limiting velocity attains its maximum in magnitude at $x=0$. Thus by \eqref{eq:unormal4},
\begin{equation*}
\lim_{t\to\infty}tu(t,0)=-\frac{1}{4}\widehat h(0,0),\qquad \lim_{t\to\infty}t\|u(t)\|_{L_x^\infty}=\frac{1}{4}|\widehat h(0,0)|.
\end{equation*}
For the $L_x^2$ limit, by \eqref{eq:unormal4} and Plancherel identity,
\begin{equation*}
\lim_{t\to\infty}t\|u(t)\|_{L_x^2}^2=\int_{\mathbb R^2}e^{-2|\xi|^2}|\mathbb P(\xi)\widehat h(0,0)|^2\,\mathrm{d}\xi=\frac{\pi}{4}|\widehat h(0,0)|^2.
\end{equation*}
Substituting \eqref{eq:hesti3} gives the three limits in Corollary~\ref{thm:main2}. If $\widehat h(0,0)\ne0$, then by \eqref{eq:unormal4} and lower semicontinuity under distributional convergence, for $p=2$, $0\leq j\leq3$, and for $p=\infty$, $0\leq j\leq2$,
\begin{align*}
\liminf_{t\to\infty}t^{1+\frac{j}{2}-\frac{1}{p}}\|\nabla^ju(t)\|_{L_x^p}&\geq\frac{1}{2\pi}\left\|\nabla_x^j\int_{\mathbb R^2}e^{ix\cdot\xi-|\xi|^2}\mathbb P(\xi)\widehat h(0,0)\,\mathrm{d}\xi\right\|_{L_x^p}>0.
\end{align*}
This proves the sharpness of the $L_x^2$ and $L_x^\infty$ decay rates for $u$ and its spatial derivatives in \eqref{eq:main1}.

\smallskip\noindent\textit{The first spatial moment.} For $t\geq2$, \eqref{eq:Zubound9} with $j=0$ gives $\|xu(t)\|_{L_x^2}\lesssim\epsilon_0\log(2+t)$. We now prove \eqref{eq:main11}, which identifies the coefficient of $\sqrt{\log t}$ in terms of the momentum of $g_+$ and shows that $\|xu(t)\|_{L_x^2}$ is uniformly bounded if and only if this momentum vanishes.

We use the Duhamel formula for \eqref{eq:couplemain2} from $t=0$. For the free term, \eqref{eq:Zubound5} with $(j,p)=(0,2)$ and \eqref{eq:initsmall} give $\|xe^{t\Delta}u_0\|_{L_x^2}\lesssim\|xu_0\|_{L_x^2}+\|u_0\|_{L_x^1}\lesssim\epsilon_0$. By \eqref{eq:Zubound8} with $j=0$ and \eqref{eq:Zubound7},
\begin{align*}
&\left\|x\int_0^te^{(t-\tau)\Delta}\mathbb P\nabla\cdot(u\otimes u)(\tau)\,\mathrm{d}\tau\right\|_{L_x^2}+\left\|x\int_{\frac{t}{2}}^te^{(t-\tau)\Delta}\mathbb P\nabla\cdot\operatorname{Re}(\psi\otimes\overline\psi)(\tau)\,\mathrm{d}\tau\right\|_{L_x^2}\\
&\quad\lesssim\epsilon_0^2\left(\int_0^t\langle\tau\rangle^{-\frac{3}{2}+\delta}\,\mathrm{d}\tau+\int_{\frac{t}{2}}^t\tau^{-1}\,\mathrm{d}\tau\right)\lesssim\epsilon_0^2.
\end{align*}

It remains to estimate the magnetic stress on $[0,\frac{t}{2}]$. On $|\xi|\leq t^{-1}$, we keep the divergence in the Duhamel formula. By $x\psi=J\psi-2i\tau\nabla\psi$, \eqref{eq:energyest1} and \eqref{eq:prohigh1}, for $0\leq\tau\leq\frac{t}{2}$ we have
\begin{align*}
&\|\operatorname{Re}(\psi\otimes\overline\psi)(\tau)\|_{L_x^1}+t^{-1}\|x\operatorname{Re}(\psi\otimes\overline\psi)(\tau)\|_{L_x^1}\\
&\quad\lesssim\|\psi\|_{L_x^2}\left(\|\psi\|_{L_x^2}+t^{-1}\|J\psi\|_{L_x^2}+\frac{\tau}{t}\|\nabla\psi\|_{L_x^2}\right)\lesssim\epsilon_0^2.
\end{align*}
Using $[x_l,\partial_m]=-\delta_{lm}$ in \eqref{eq:Zubound6} with $j=0$, we obtain
\begin{align*}
&\left\|\nabla_\xi\mathcal F\left[\int_0^{\frac{t}{2}}e^{(t-\tau)\Delta}\mathbb P\nabla\cdot\operatorname{Re}(\psi\otimes\overline\psi)(\tau)\,\mathrm{d}\tau\right]\right\|_{L_\xi^2(|\xi|\leq t^{-1})}\\
&\quad\lesssim\int_0^{\frac{t}{2}}\bigl\||\widehat{\operatorname{Re}(\psi\otimes\overline\psi)}(\tau,\xi)|+|\xi||\widehat{x\operatorname{Re}(\psi\otimes\overline\psi)}(\tau,\xi)|\bigr\|_{L_\xi^2(|\xi|\leq t^{-1})}\,\mathrm{d}\tau\\
&\quad\lesssim t^{-1}\int_0^{\frac{t}{2}}\bigl(\|\operatorname{Re}(\psi\otimes\overline\psi)(\tau)\|_{L_x^1}+t^{-1}\|x\operatorname{Re}(\psi\otimes\overline\psi)(\tau)\|_{L_x^1}\bigr)\,\mathrm{d}\tau\lesssim\epsilon_0^2.
\end{align*}

On $|\xi|>t^{-1}$, we use the decomposition of the stress term in \eqref{eq:unormal1},
\begin{align*}
-\int_0^{\frac{t}{2}}e^{(t-\tau)\Delta}\mathbb P\nabla\cdot\operatorname{Re}(\psi\otimes\overline\psi)(\tau)\,\mathrm{d}\tau&=-e^{t\Delta}\mathbb Ph(0)+e^{\frac{t}{2}\Delta}\mathbb Ph\left(\frac{t}{2}\right)\\
&\quad+\int_0^{\frac{t}{2}}\Delta e^{(t-\tau)\Delta}\mathbb Ph(\tau)\,\mathrm{d}\tau.
\end{align*}
By \eqref{eq:leraypro}, $|\nabla_\xi(e^{-\frac{t}{2}|\xi|^2}\mathbb P(\xi))|\lesssim t^{\frac{1}{2}}+|\xi|^{-1}\lesssim t$ on this region. Thus \eqref{eq:hesti2} gives
\begin{equation*}
\left\|\nabla_\xi\left(e^{-\frac{t}{2}|\xi|^2}\mathbb P(\xi)\widehat h\left(\frac{t}{2},\xi\right)\right)\right\|_{L_\xi^2(|\xi|>t^{-1})}\lesssim t\left\|h\left(\frac{t}{2}\right)\right\|_{L_x^2}+\left\|xh\left(\frac{t}{2}\right)\right\|_{L_x^2}\lesssim\epsilon_0^2.
\end{equation*}
Since $|\xi|^2\mathbb P(\xi)=|\xi|^2\operatorname{Id}-\xi\otimes\xi$, we have $|\nabla_\xi(|\xi|^2e^{-s|\xi|^2}\mathbb P(\xi))|\lesssim|\xi|e^{-\frac{s}{2}|\xi|^2}$. Using $s=t-\tau\simeq t$, Plancherel identity and \eqref{eq:hesti2}, we obtain
\begin{equation*}
\left\|x\int_0^{\frac{t}{2}}\Delta e^{(t-\tau)\Delta}\mathbb Ph(\tau)\,\mathrm{d}\tau\right\|_{L_x^2}\lesssim\int_0^{\frac{t}{2}}\bigl(t^{-\frac{1}{2}}\|h(\tau)\|_{L_x^2}+t^{-1}\|xh(\tau)\|_{L_x^2}\bigr)\,\mathrm{d}\tau\lesssim\epsilon_0^2.
\end{equation*}

For the initial boundary term, \eqref{eq:leraypro} and \eqref{eq:hesti4} give
\begin{equation*}
|\nabla_\xi\mathbb P(\xi)|\,|\widehat h(0,\xi)-\widehat h(0,0)|\lesssim|\xi|^{-1}|\widehat h(0,\xi)-\widehat h(0,0)|\lesssim\epsilon_0^2.
\end{equation*}
Hence by \eqref{eq:hesti2},
\begin{align*}
&\left\|\nabla_\xi\bigl(e^{-t|\xi|^2}\mathbb P(\xi)\widehat h(0,\xi)\bigr)-e^{-t|\xi|^2}\nabla_\xi\mathbb P(\xi)\widehat h(0,0)\right\|_{L_\xi^2(|\xi|>t^{-1})}\\
&\quad\lesssim\|t|\xi|e^{-t|\xi|^2}\|_{L_\xi^2}\|h(0)\|_{L_x^1}+\|e^{-t|\xi|^2}\|_{L_\xi^2}\bigl(\epsilon_0^2+\|xh(0)\|_{L_x^1}\bigr)\lesssim\epsilon_0^2.
\end{align*}
Combining the estimates on both regions with Plancherel identity and the triangle inequality, we obtain
\begin{equation*}
\left|\|xu(t)\|_{L_x^2}-\left\|e^{-t|\xi|^2}\nabla_\xi\mathbb P(\xi)\widehat h(0,0)\right\|_{L_\xi^2(|\xi|>t^{-1})}\right|\lesssim\epsilon_0.
\end{equation*}

In polar coordinates, \eqref{eq:leraypro} gives $\partial_r\mathbb P(\xi)=0$ and $(\partial_\theta\mathbb P(\xi))^T\partial_\theta\mathbb P(\xi)=\operatorname{Id}$. Hence
\begin{equation*}
|\nabla_\xi\mathbb P(\xi)\widehat h(0,0)|^2=|\xi|^{-2}|\partial_\theta\mathbb P(\xi)\widehat h(0,0)|^2=|\xi|^{-2}|\widehat h(0,0)|^2.
\end{equation*}
Since
\begin{equation*}
\left|\int_{t^{-1}}^\infty e^{-2tr^2}\frac{\mathrm{d}r}{r}-\frac{1}{2}\log t\right|\lesssim\int_{t^{-1}}^{t^{-\frac{1}{2}}}tr\,\mathrm{d}r+\int_1^\infty e^{-2r^2}\frac{\mathrm{d}r}{r}\lesssim1,
\end{equation*}
we obtain from \eqref{eq:hesti2}
\begin{align*}
\left\|e^{-t|\xi|^2}\nabla_\xi\mathbb P(\xi)\widehat h(0,0)\right\|_{L_\xi^2(|\xi|>t^{-1})}^2&=2\pi|\widehat h(0,0)|^2\int_{t^{-1}}^\infty e^{-2tr^2}\frac{\mathrm{d}r}{r}\\
&=\pi|\widehat h(0,0)|^2\log t+O(\epsilon_0^4).
\end{align*}
Taking square roots, we conclude that
\begin{equation}\label{eq:xulogt}
\left|\|xu(t)\|_{L_x^2}-\sqrt{\pi\log t}\,|\widehat h(0,0)|\right|\lesssim\epsilon_0.
\end{equation}
Substituting \eqref{eq:hesti3} into \eqref{eq:xulogt} proves \eqref{eq:main11} and completes the proof of Corollary~\ref{thm:main2}.

\begin{proof}[Proof of Remark~\ref{rem:logcorr}]
By the $L_x^2$ convergence in \eqref{eq:unormal4}, Plancherel identity and integration in polar coordinates,
\begin{align*}
\lim_{\tau\to\infty}\tau\widehat{u\otimes u}(\tau,0)&=\frac{1}{2\pi}\int_{\mathbb R^2}e^{-2|\xi|^2}\bigl(\mathbb P(\xi)\widehat h(0,0)\bigr)\otimes\bigl(\mathbb P(\xi)\widehat h(0,0)\bigr)\,\mathrm{d}\xi\\
&=\frac{1}{32}\bigl(|\widehat h(0,0)|^2\operatorname{Id}+2\widehat h(0,0)\otimes\widehat h(0,0)\bigr).
\end{align*}
By the mean value theorem, \eqref{eq:main1} and \eqref{eq:main11},
\begin{align*}
&\int_0^{\frac{t}{2}}\left\||\xi|\left(e^{-(t-\tau)|\xi|^2}\widehat{u\otimes u}(\tau,\xi)-e^{-t|\xi|^2}\widehat{u\otimes u}(\tau,0)\right)\right\|_{L_\xi^1}\,\mathrm{d}\tau\\
&\quad\lesssim\int_0^{\frac{t}{2}}\left(t^{-\frac{5}{2}}\tau\|u(\tau)\|_{L_x^2}^2+t^{-2}\|xu(\tau)\|_{L_x^2}\|u(\tau)\|_{L_x^2}\right)\mathrm{d}\tau=o(t^{-\frac{3}{2}}\log t),\qquad t\to\infty.
\end{align*}
Since $\mathbb P(\xi)\xi=0$ and $\||\xi|e^{-t|\xi|^2}\|_{L_\xi^1}\lesssim t^{-\frac{3}{2}}$, we obtain
\begin{align*}
&\int_0^{\frac{t}{2}}e^{(t-\tau)\Delta}\mathbb P\nabla\cdot(u\otimes u)(\tau)\,\mathrm{d}\tau\\
&\quad=\frac{\log t}{16}\mathcal F^{-1}\left[ie^{-t|\xi|^2}(\xi\cdot\widehat h(0,0))\mathbb P(\xi)\widehat h(0,0)\right]+o_{L_x^\infty}(t^{-\frac{3}{2}}\log t).
\end{align*}
By scaling and rotation invariance, the inverse Fourier transform above has $L_x^\infty$ norm comparable to $t^{-\frac{3}{2}}|\widehat h(0,0)|^2$. Applying \eqref{eq:hesti3} and \eqref{eq:hesti4} to the two factors $\widehat h(0,0)$, respectively, with an error of $O_{L_x^\infty}(\epsilon_0^4t^{-2}\log t)$, we obtain \eqref{eq:main12} from \eqref{eq:unormal2}.
\end{proof}

\begin{proof}[Proof of Remark~\ref{rem:xu0l1}]
For $t\leq4$, the estimates follow from \eqref{eq:main1}, \eqref{eq:main4} and Sobolev embedding. Since $\widehat u_0(0)=0$, we have $|\widehat u_0(\xi)|\lesssim|\xi|\|xu_0\|_{L_x^1}\lesssim\epsilon_0|\xi|$. Thus for $t\geq4$ and $(p,q)=(2,2),(\infty,1)$, Hausdorff-Young inequality gives
\begin{equation*}
\|e^{t\Delta}u_0\|_{L_x^p}\lesssim\epsilon_0\||\xi|e^{-t|\xi|^2}\|_{L_\xi^q}\lesssim\epsilon_0t^{-\frac{3}{2}+\frac{1}{p}}.
\end{equation*}
Together with \eqref{eq:unormal2} and \eqref{eq:unormal3}, this proves the first assertion and allows us to omit $e^{t\Delta}u_0$ in \eqref{eq:main12}.

If the momentum of $g_+$ vanishes, \eqref{eq:hesti3} and \eqref{eq:hesti4} give $\|e^{t\Delta}\mathbb P\operatorname{Im}(\overline{g_+}\nabla g_+)\|_{L_x^p}\lesssim\epsilon_0^2t^{-\frac{3}{2}+\frac{1}{p}}$. Hence $\|u(t)\|_{L_x^2}\lesssim\epsilon_0\langle t\rangle^{-1}\log(2+t)$. Substituting this into \eqref{eq:unormal3}, we obtain
\begin{equation*}
\|u(t)\|_{L_x^p}\lesssim t^{-\frac{3}{2}+\frac{1}{p}}\left(\epsilon_0+\int_0^\infty\|u(\tau)\|_{L_x^2}^2\,\mathrm{d}\tau\right)\lesssim\epsilon_0t^{-\frac{3}{2}+\frac{1}{p}}.
\end{equation*}
The converse follows directly from Corollary~\ref{thm:main2}, proving the claimed equivalence.
\end{proof}

\end{document}